\documentclass[12pt]{article}

\usepackage[T1]{fontenc}
\usepackage[utf8]{inputenc}

\usepackage{authblk}

\usepackage{lmodern}
\usepackage[margin=1in]{geometry}
\usepackage{amsmath,amssymb,amsthm,mathtools}
\usepackage{microtype}
\usepackage{enumitem}
\usepackage{extarrows}
\usepackage{xcolor}
\usepackage{mathrsfs}
\usepackage{bm}
\usepackage{hyperref}
\usepackage[capitalize,nameinlink]{cleveref}
\usepackage[title,titletoc]{appendix}
\usepackage{yfonts}
\usepackage[scr=rsfs]{mathalfa}

\DeclareMathAlphabet{\mathpzc}{OT1}{pzc}{m}{it}

\newtheorem{example}{Example}[section]
\newtheorem{remark}{Remark}[section]
\newtheorem{condition}{Condition}

\newtheorem{theorem}{Theorem}[section]
\newtheorem{proposition}[theorem]{Proposition}
\newtheorem{lemma}[theorem]{Lemma}
\newtheorem{corollary}[theorem]{Corollary}

\hypersetup{colorlinks=true,linkcolor=blue,citecolor=blue,
  filecolor=blue,urlcolor=blue}
\allowdisplaybreaks
\numberwithin{equation}{section}
\newcommand{\EE}{\mathbb E}
\newcommand{\NN}{\mathbb N}
\newcommand{\reals}{\mathbb R}
\newcommand{\ZZ}{\mathbb Z}
\newcommand{\PP}{\mathbb P}
\newcommand{\MM}{\mathbb{M}}

\newcommand{\one}{\mathbf 1}

\newcommand{\cP}{\mathcal P}
\newcommand{\cU}{\mathcal{U}}
\newcommand{\sF}{\mathscr F}
\newcommand{\zd}{\mathpzc d}
\newcommand{\zh}{\mathpzc h}

\newcommand{\overshoot}{\mathcal{O}}
\newcommand{\eid}{\xlongequal{\mathrm{d}}}
\newcommand{\dd}{\mathrm d}
\newcommand{\eps}{\varepsilon}
\newcommand{\torus}{\mathbb{T}}
\newcommand{\dyadicset}{R_\mathrm{DYADIC}}
\newcommand{\jointMM}{\mathbb{M}^{\circledast}}

\title{Quenched Scaling Limit of the First Intersection of Two Independent Renewal Processes: the Critical Case}

\author[1]{Zaoli Chen}
\author[2]{Ran Wei}

\affil[1]{Department of Probability and Statistics, University of Science and Technology of China, 96 JinZhai Road, Hefei 230026, China\\
  \texttt{czl1994@mail.ustc.edu.cn}}

\affil[2]{Department of Financial and Actuarial Mathematics,
Xi'an Jiaotong-Liverpool University, 111 Ren'ai Road,
Suzhou 215123, China\\
  \texttt{ran.wei@xjtlu.edu.cn}}

\date{}

\begin{document}

\maketitle

\begin{abstract}
Let $\tau=\{0,\tau_1,\tau_2,\ldots\}$ and $\sigma=\{0,\sigma_1,\sigma_2,\ldots\}$ be two independent renewal processes on $\mathbb{N}_0$ such that their inter-arrival distributions have tail exponents that sum to $1$.  Assuming that the intersection $\rho:=\tau\cap \sigma=\{0,\rho_1,\rho_2,\ldots\}$ is recurrent, we study the quenched scaling limit for the first non-zero intersection
$$
\frac{\mathbb{P}(\rho_1 >n \mid \tau)}{\mathbb{P}(\rho_1 >n)} \xlongrightarrow{\mathbb{P}_\tau\text{-a.s.\ and in }L^1(\mathbb{P}_\tau)} Z. 
$$
Under mild conditions, the limit $Z$ is almost surely positive and has a unit mean. The main tool is the potential theory of renewal overshoots, whose potential kernel yields an auxiliary martingale sequence.
We establish the quenched limit theorem by embedding it into the convergence of the auxiliary martingale. In particular, certain technical aspects of the potential-theoretic results rely on sharp renewal regularity estimates that follow from Fourier analytic methods.
\end{abstract}

\setcounter{tocdepth}{3}
\tableofcontents

\medskip 

\medskip

\noindent 
\textbf{Notation:}  
We use positive constants such as $C$, $C_1$, $c$, $c_1$ $\delta$, and $\delta_1$ throughout. Unless otherwise stated, we leave their exact values and
dependencies unspecified. The same symbol may denote different values in
different contexts. We write $\NN=\{1,2,\dots\}$ for the positive integers and
$\NN_0=\NN\cup\{0\}$ for the nonnegative integers. We use $\mathrm{RV}_\alpha$
for both functions and sequences that are regularly varying with exponent
$\alpha$. %For brevity, we use  $\implies$  for ``implies'' within mathematical expressions.

\newpage
\section{Introduction} \label{sec:introduction}
We study the \emph{quenched scaling limit} of the intersection of two
independent renewal processes in the \emph{critical case}, i.e., when
their tail exponents sum to one. This is a fundamental problem in the
theory of intersecting renewal processes, with connections to random
pinning models and extreme value theory under long-range dependence.

\subsection{Recurrence--Transience dichotomy}
\label{subsec:recurrence-transience-dichotomy}

Let $\tau:=\{\tau_0,\tau_1,\ldots\}$ and
$\sigma:=\{\sigma_0,\sigma_1,\ldots\}$ be two independent
renewal processes on $\NN_0$. Unless otherwise stated, we assume that
$\tau_0=\sigma_0=0$. The joint probability and expectation
for $(\tau,\sigma)$ are denoted by $\PP$ and $\EE$, respectively.
The corresponding marginal probability measures and expectations
are denoted by $\PP_\tau$ and $\EE_\tau$ for $\tau$, and by
$\PP_\sigma$ and $\EE_\sigma$ for $\sigma$.

Let $L_\tau(\cdot):\reals_+\to\reals_+$ and $L_\sigma(\cdot):\reals_+\to\reals_+$ be two slowly varying functions, i.e., for any $a>0$,
\begin{equation*}
\lim\limits_{x\to+\infty}\frac{L_\tau(ax)}{L_\tau(x)}=\lim\limits_{x\to\infty}\frac{L_\sigma(ax)}{L_\sigma(x)}=1.
\end{equation*}
Typical examples include  constant functions and $L(x)=(\log x)^\gamma$ for any $\gamma \in \reals$. We refer to \cite{Bingham:Goldie:Teugels:1987} for a comprehensive treatment of regular and slow variation. 
With tail exponents $0<\alpha,\beta<1$, we assume that inter-arrivals of $\tau$ and $\sigma$ have the following probability mass functions:
    \begin{equation}\label{eq:renewal-pmf}
\begin{split}
&p_\tau (k)=\PP_\tau(\tau_1=k):=\begin{cases}
\displaystyle
\frac{\alpha L_\tau(k)}{k^{1+\alpha}} &\quad\text{for}~k\geq1\\
\displaystyle
0&\quad\text{for}~k=0
\end{cases},\\
&p_\sigma(k)=\PP_\sigma(\sigma_1=k):=\begin{cases}
\displaystyle
\frac{\beta L_\sigma(k)}{k^{1+\beta}}&\quad\text{for}~k\geq1\\
\displaystyle
0&\quad\text{for}~k=0
\end{cases}.
\end{split}
\end{equation}

\emph{Unless otherwise stated, we impose the following two assumptions
throughout this paper.}
\begin{description}\itemsep -2pt
\item[\quad\quad\rm \textbf{\emph{Criticality:}}] $\alpha+\beta=1$.
\item[\quad\quad\rm \textbf{\emph{Positivity:}}] For all $k\in \NN$, $p_\tau(k)>0$ and $p_\sigma(k)>0$. 
\end{description}

We study the first positive intersection location $\rho_1$, where
$\rho:=\sigma\cap\tau=\{\rho_0,\rho_1,\rho_2,\ldots\}$ is the intersection
renewal process. Our goal is to determine the asymptotic behavior of the
quenched tail
\begin{equation}
    \label{eq:quenched-tail-first-intersection}
    \PP(\rho_1>n\mid\tau),
\end{equation}
with $\tau$ playing the role of a random environment. We call the case
$\alpha+\beta=1$ critical because of the recurrence--transience dichotomy
for $\rho$. To explain this, we recall some basic facts about renewal
processes and slowly varying functions.

For an arbitrary renewal process $\varrho$, we denote its renewal mass
function by $u_\varrho(n):=\PP(n\in\varrho)$, $n\in\NN_0$.
Under \eqref{eq:renewal-pmf}, \cite[Theorem B]{Doney:1997} yields the
following asymptotics as $n\to\infty$:
\begin{equation}\label{eq:local_limit_renew}
\begin{split}
u_\tau (n) = \PP_\tau(n \in \tau)\sim\frac{n^{\alpha - 1}}{\Gamma(\alpha) \Gamma(1-\alpha)L_\tau (n)}, \\
u_\sigma (n) = \PP_\sigma(n \in \sigma) \sim  \frac{n^{\beta - 1}}{\Gamma(\beta) \Gamma(1-\beta)L_\sigma (n)}. 
\end{split}
\end{equation}
By the independence of $\sigma$ and $\tau$ and the criticality assumption,
we obtain, as $n\to\infty$, 
\begin{align}
u_\rho(n)=&\PP_\sigma(n\in\sigma)\PP_\tau(n\in\tau)\sim\frac{C_{\alpha,\beta}}{n L_\tau(n)L_\sigma(n)}, \label{eq:local_limit_rho} \\
C_{\alpha,\beta}: =&\frac{1}{\Gamma(\alpha)\Gamma(1-\alpha)\Gamma(\beta)\Gamma(1-\beta)}= \frac{\sin^2(\pi\alpha)}{\pi^2}.
\label{eq:Big-Constant-C-alpha-beta}
\end{align}
We therefore have the following recurrence--transience criterion:
\begin{equation}\label{eq:dichotomy}
    \text{$\rho$ is recurrent} \Longleftrightarrow  
\PP(\rho_1=\infty) = 0
 \Longleftrightarrow 
\sum\limits_{n=0}^\infty u_\rho(n)=\infty 
\Longleftrightarrow  \sum\limits_{n=1}^\infty\frac{1}{nL_\tau(n)L_\sigma(n)}=\infty.
\end{equation}

To establish limit theorems for the quenched tail $\PP(\rho_1>n\mid\tau)$,
we normalize it by the annealed tail $\PP(\rho_1>n)$. Due to
\eqref{eq:local_limit_rho}, the asymptotic behavior of the latter can be
deduced using the Tauberian theorem. Let $U_\rho(n)$ denote the cumulative
renewal function of $\rho$, i.e.,
\begin{equation}\label{eq:rho-cumulative-renewal-function}
U_\rho (n) : = \sum_{k=0}^n u_\rho(k), \quad n\in \NN_0.
\end{equation}
We recall the following known results.
\begin{itemize}\itemsep -2pt
\item[(i)] If $\rho$ is recurrent, then
\cite[Theorem 1.3(ii)]{Alexander:Berger:2016:EJP68} gives that
\begin{equation}
\label{eq:critical-recurrent-annealed-tail}
\PP(\rho_1 > n) \sim   \left(\sum_{k=1}^n  \frac{C_{\alpha,\beta}}{k L_\tau(k) L_\sigma(k)} \right)^{-1} \sim \frac{1}{U_\rho(n)} \to 0,
\end{equation}
where $U_\rho(\cdot)$ is slowly varying.
\item[(ii)] If $\rho$ is transient, then  \cite[(8.7.1)]{Bingham:Goldie:Teugels:1987} implies that
\begin{equation}
\label{eq:critical-transient-annealed-tail}
\lim_{n\to \infty} \PP(\rho_1 > n) = \PP(\rho_1=\infty) = \frac{1}{\sum_{k=0}^\infty u_\rho(k)} = \frac{1}{U_\rho(\infty)} >0.
\end{equation}
\end{itemize}

\subsection{Main theorems} 

The behavior of $\PP(\rho_1>n\mid\tau)$ differs substantially between
the recurrent and transient cases. The transient case is considerably
simpler and admits a short proof.

\begin{theorem}[Transient intersection]\label{thm:quenched-first-intersection-transient}
Suppose that either $\alpha+\beta=1$ and
\eqref{eq:critical-transient-annealed-tail} holds,
or $\alpha+\beta\in(0,1)$, so that $\rho$ is transient. Then,  as $n\to\infty$, 
\begin{equation}
\label{eq:main-theorem-quenched-transient}
\PP(\rho_1 > n \mid \tau) \xlongrightarrow{\PP_\tau\text{-a.s.\ and in }L^1(\PP_\tau)} \PP(\rho_1 = \infty \mid \tau).
\end{equation}
\end{theorem}

\begin{proof}
Since $\{\rho_1>n\}\downarrow\{\rho_1=\infty\}$, the monotone convergence theorem yields the $\PP_\tau$-a.s.\ convergence. Then, by \eqref{eq:critical-transient-annealed-tail}, we note that 
\[
\EE[ \PP(\rho_1 > n \mid \tau )] = \PP(\rho_1 > n) \to \PP(\rho_1=\infty) = \EE [\PP(\rho_1 = \infty \mid \tau)],
\]
which implies the $L^1(\PP_\tau)$-convergence by Scheffé's lemma.
\end{proof}

The recurrent regime is much more involved and requires additional
assumptions on $u_\rho(n)$. Note that by \cite[Proposition 1.5.9(a)]{Bingham:Goldie:Teugels:1987}, as $n\to\infty$,
\begin{equation}
\label{eq:relation-between-u-rho-and-U-rho}
\frac{C_{\alpha,\beta}}{L_\tau(n) L_\sigma(n)} \sim nu_\rho(n) = o\left( U_\rho(n) \right).
\end{equation}
However, the little-$o$ relation above is too coarse to characterize
the growth of $nu_\rho(n)$ relative to $U_\rho(n)$.
Heuristically, $u_\rho(n)$ cannot decay too rapidly in the recurrent
regime, since otherwise $\sum_{n=0}^\infty u_\rho(n)<\infty$.
We therefore introduce Condition~\ref{cond:growth-of-renewal-functions}
below, which quantifies this heuristic by specifying a suitable class
of little-$o$ functions in \eqref{eq:relation-between-u-rho-and-U-rho}.

To this end, let $\psi:[0,\infty)\to[0,\infty)$ be a concave function satisfying
\begin{equation}\label{def:psi}
\begin{split}
&\psi(0)=0\quad\text{and}\quad\psi(x)=o(x),\quad\text{as}~x\to \infty,\\
&\text{$\psi$ is non-decreasing on $[0,\infty)$ and $\lim\limits_{x\to\infty}\psi(x)=\infty$}.
\end{split}
\end{equation}
For $x>0$, define the right-derivative of $\psi$ and a Legendre transformation by
\begin{equation}\label{eq:two-built-up-functions-from-psi}
\psi'_+(x): = \lim_{\delta \downarrow 0} \frac{\psi(x+\delta)-\psi(x)}{\delta}
\quad \text{and} \quad 
\Lambda(x):= \psi(x) - x \psi'_+(x),
\end{equation}
where we set $\Lambda(0):=0$. By the property of the Legendre transformation, it is straightforward to verify that
\begin{equation}\label{eq:Lambda}
\text{$\Lambda(\cdot)$ is non-decreasing on $[0,\infty)$ and $\lim_{x\to \infty} \Lambda(x)=\infty$}.
\end{equation} 
We further assume that $\Lambda(\cdot)$ satisfies a \textit{doubling condition} at infinity. Namely, there exist constants $C,x_0>0$, such that 
\begin{equation}\label{eq:doubling-condition-of-Lambda}
\Lambda(2x) \leq C \Lambda(x), \quad \text{for all } x \geq x_0. 
\end{equation}
By the doubling condition and the monotonicity of
$\Lambda$, we obtain that for any $\delta>0$,
\begin{equation}
\label{eq:doubling-condition-of-Lambda-consequence}
\liminf_{x\to\infty} \frac{\Lambda(\delta x)}{\Lambda(x)} >0.
\end{equation}

We now summarize the extra condition needed for the main result in the recurrent regime.
\begin{condition}[Concave growth condition]
\label{cond:growth-of-renewal-functions}  
In the recurrent regime, we assume that
\begin{equation}\label{eq:growth-condition-of-renewal-functions}
n u_\rho(n) = O\left( \Lambda \left(   U_\rho(n) \right)  \right),\quad\text{as $n\to \infty$},
\end{equation}
for some concave function $\psi(x)$ satisfying \eqref{def:psi}  such that its Legendre transformation $\Lambda(x)$  satisfies \eqref{eq:Lambda} and \eqref{eq:doubling-condition-of-Lambda}.
\end{condition}
\begin{remark}
\normalfont
\begin{itemize}  \itemsep -2pt
    \item[(i)] Although Condition \ref{cond:growth-of-renewal-functions} seems somewhat less straightforward, it indeed covers most commonly used examples. Typical slowly varying functions, such as constant functions and $L(x)=(\log x)^\eta$ with $\eta\leq1$ (note that $U_\rho$ is divergent only if $\eta\leq1$), all satisfy this condition; see Section~\ref{subsec:app:supplement-to-ConditionB-B}. In the sequel, we shall see the natural appearances of the term $\Lambda(U_\rho(n))$ and the concave function $\psi$ in Proposition~\ref{prop:limit-transfer-intermediate-step} and Theorem~\ref{thm:superharmonic-function} respectively.
    \item[(ii)] We conjecture that the main result, i.e., Theorem \ref{thm:quenched-first-intersection-recurrent} below, should still be valid without the Condition~\ref{cond:growth-of-renewal-functions}. However, we do not know how to remove it because our proof involves slowly varying products $L_\sigma L_\tau$, whose form can be quite arbitrary.
\end{itemize} 
\end{remark}

\begin{theorem}[Recurrent intersection]
\label{thm:quenched-first-intersection-recurrent}
Assume Condition~\ref{cond:growth-of-renewal-functions}. Then there exists an $\mathscr{F}_\tau$-measurable random variable $Z$ with $\EE_\tau[Z]=1$ and $\PP_\tau(Z>0)=1$, such that as $n\to \infty$,
\begin{equation}
\label{eq:main-theorem-quenched-recurrent}
Z_n := \frac{\PP(\rho_1 > n \mid \tau)}{\PP(\rho_1 > n)} \xlongrightarrow{\PP_\tau\text{-a.s.\ and in }L^1(\PP_\tau)} Z.  
\end{equation}
\end{theorem}

\begin{remark}
\normalfont
We do not intend to further investigate the distributional properties of the random variable $Z$ in this paper. On the one hand, our paper is already technical and lengthy. On the other hand, for general slowly varying functions, the moment generating function of $Z$ may not be finite in a neighborhood of origin; see  Section~\ref{subsec:infinite-exponential-moments}. Characterizing the distribution of $Z$ therefore require significantly more additional work.
\end{remark}

We shall outline the proof strategy and the paper organization  in Section~\ref{sec:proof-steps}. The proof consists of several systematical ingredients which are of independent interests. We therefore treat them in separate sections  in a self-contained manner.

\subsection{Literature review}
\label{subsec:literature-review}

Beyond their intrinsic interest in probability theory, quenched
intersections of renewal processes have been studied in the context of
random pinning models and extreme value theory. We
briefly review these connections.

Cheliotis, Chino, and Poisat \cite{Cheliotis:Chino:Poisat:2019} studied a disordered pinning model with Hamiltonian $\sum_{k=1}^n\{h\one_{\{k\in\sigma\}}+\lambda\one_{\{k\in\sigma\cap\tau\}}\}$, where $\tau$ serves as a random environment and $\lambda$ is the disorder strength. They studied the critical points and critical exponents of the annealed and quenched free energies. Assuming that
$\sigma$ and $\tau$ satisfy our condition \eqref{eq:renewal-pmf} with
constant slowly varying functions, they identified a phase transition
along the critical line $\alpha+\beta=1$. In particular, their comparison
of the annealed and quenched free energies shows that disorder is
irrelevant when $\alpha+\beta<1$ and relevant when $\alpha+\beta>1$, at
least for $\alpha,\beta\in(0,1)$. Although they considered only
power-law decay of the probability mass functions of $\sigma$ and $\tau$,
we believe their method can also address the critical case
$\alpha+\beta=1$, since the relevance of disorder depends only on whether
$\sigma\cap\tau$ is recurrent. We point out that, for
$\alpha\in(1,2)$ and $\beta>1/\alpha$, the phase diagram of this model
remains open.

Alexander and Berger \cite{Alexander:Berger:2018} studied a related
pinning model in which $\tau$ again serves as the random environment and
the Hamiltonian is proportional to
$\lambda|\sigma\cap\tau\cap\{1,\ldots,\tau_n\}|$. In their notation, the polymer and environment exponents correspond, respectively, to $\beta$ and $\alpha$ here. On one hand, they proved that the annealed and quenched critical points coincide whenever $\alpha+\beta\geq1$. On the other hand, they showed that the critical points differ if
$\frac{3}{2}\alpha+\beta<1$. They conjectured that this latter conclusion
holds throughout the region $\alpha+\beta<1$, and constructed examples
with distinct critical points for every positive exponent pair in this
region. However, whether the critical points differ for all inter-arrival laws in
the  region $\alpha+\beta<1$ and $\frac{3}{2}\alpha+\beta\geq1$ remains open.

Another related model is the \emph{random walk pinning model}, whose Hamiltonian is proportional to $\lambda\sum_{k=1}^n\one_{{S'_k=S_k}}$. Here, $S$ and $S'$ are two i.i.d.\ random walks, one of which serves as the random environment. The collision times can be viewed as a renewal process. This model has been extensively studied; see \cite{Birkner:Sun:2010,Birkner:Sun:2011,Berger:Toninelli:2010,Berger:Lacoin:2011:JSP,Berger:Lacoin:2025a,Berger:Lacoin:2025b,Birkner:Greven:Hollander:2011}.

 A natural and interesting extension is to study simultaneous renewals among more than two independent renewal processes. Related questions have been studied under a continuous setting with respect to the Bessel process. It is known that the zero set of a Bessel process of dimension $\delta\in(0,2)$ started at $0$ is an $\alpha$-stable regenerative set with $\alpha=1-\delta/2\in(0,1)$, and it is a scaling limit of a renewal set with tail exponent $\alpha$; see
 \cite{Fitzsimmons:Fristedt:Maisonneuve:1985},
 \cite[Section~2.1, Comment~2]{Berger:Bthencourt:Tardif:2027} and \cite[Appendix A.4]{caravenna:sun:zygouras:2016}. For the connection between renewal processes and discrete Bessel random walks, we refer to \cite[Remark~1.1 and Section~1.5]{Caravenna:denHollander:2021}. 
In \cite{Berger:Bthencourt:Tardif:2027}, Berger, B{\'e}thencourt, and Tardif studied the first time $H_n$ at which any pair among $n$ independent Bessel processes of common dimension $\delta\in(0,1)$ hits $0$ simultaneously. They showed that $\PP(H_n>t)=t^{-\theta_n+o(1)}$ as $t\to\infty$ and gave bounds on the persistence exponent $\theta_n$. In their discussion of the case for two independent processes, they also estimated the probability that neither process hit $0$ by time $t$, conditional on no joint hit by time $t$. In contrast, we study the tail of the first
intersection conditional on the realization of one renewal process. Profeta \cite{Profeta:2026} characterized the persistence exponent for the first time when at least $n-1$ of $n$ independent Bessel processes, possibly of different dimensions  $\delta_1,\cdots,\delta_n$, hit $0$ simultaneously. In particular, for $n=3$ and equal dimensions, the persistence exponent $\theta_n$ in \cite{Berger:Bthencourt:Tardif:2027} was also identified. These works concerned the unconditional tails of simultaneous hitting times to $0$. A natural counterpart to our results would be to study these tails conditional on the zero set of one of the Bessel processes.

Compared with pinning models, the extremal limit theorems of the partial maxima $M_n:=\max_{0\le k \le n} X_k$ of a stationary infinitely divisible sequence $(X_k)_{k\in \ZZ}$ connect to quenched renewal intersections in a more subtle manner. The link is the long-range dependence generated by the null-recurrent dynamics of infinitely divisible random measures; see \cite{Samorodnitsky:2016}.  In \cite{Samorodnitsky:Wang:2019}, Samorodnitsky and Wang studied a class of stationary sequences $(X_k)_{k\in \ZZ}$ with power-law margins $\PP(X_0>x)\sim c x^{-\alpha} (c,\alpha>0)$ and long-range dependence parameterized by $\beta\in (0,1)$. Whenever $\operatorname{Cov}(X_0,X_n)$ exists, it decays as $n^{\beta-1}$. Fix $m\in \NN$ and let $(m-1)/m < \beta \le m/(m+1)$, then the long memory structure forces an $m$-big-jumps principle in the extremal limit theorem of $M_n$. The underlying mechanism is driven by the annealed intersection of $m$ i.i.d.\ renewal processes.  By contrast, if one studies the same long memory model with sub-exponential margins (see e.g.\ \cite{Foss:Korshunov:Zachary:2013}) in the Gumbel maximum domain of attraction, quenched intersections of renewal processes naturally emerge; see \cite{Chen:Samorodnitsky:2022} for exponentially slowly varying margins and \cite{Chen:Samorodnitsky:2024} for semi-exponential margins.  In particular, if $\beta=m/(m+1)$ with $m\in \NN$, then critical quenched intersections similar to the type studied in this paper occur.

\subsection{Contribution and discussion}

Our main results, Theorems \ref{thm:quenched-first-intersection-transient} and \ref{thm:quenched-first-intersection-recurrent}, identify the quenched scaling limits of the intersection of two independent renewal processes in the critical and subcritical regimes. These results address a fundamental problem in probability theory. Because quenched intersections of renewal processes arise naturally in several other areas of probability, we expect our results to facilitate further research in these related fields; see Section \ref{subsec:literature-review}.

To prove the main theorem, i.e.\ Theorem~\ref{thm:quenched-first-intersection-recurrent}, we embed it into a martingale framework that is built over the potential theory of renewal overshoots. This martingale approach decouples hard-to-track renewal interlacement and guarantees bare-hand computations; see  Section \ref{subsec:aux_martingale}. 
The potential theory for renewal processes underlies the martingale construction. We view it as a counterpart to the classical potential theory of recurrent random walks \cite{Lawler:Limic:2010,Lawler:2012}. In particular, we establish that overshoot potential kernels are non-negative fundamental solutions with respect to certain sub-Markov operators; see Theorem~\ref{thm:fundamental-solution}. To the best of our knowledge, both the martingale approach and the overshoot potential theory are novel. We will extend these methods to the supercritical case in our ongoing work \cite{Chen:Wei:2027+}. We hope that our methodology is sufficiently general and robust to be applied to other quenched models involving two independent regenerative processes, e.g.\ L\'evy subordinators, branching processes, etc.

We also derive sharp renewal estimates for differences of regularly varying sequences; see Theorems \ref{thm:regularities-r.m.f.} and \ref{thm:potential-kernel-unit-increment-regularity}. In particular, the condition in Theorem \ref{thm:regularities-r.m.f.} has been used as a mild assumption in studies of disordered pinning models; see \cite{caravenna:sun:zygouras:2016,Caravenna:Toninelli:Torri:2017}. We now confirm that this condition indeed holds. The proofs rely heavily on Fourier analysis, particularly on the technique of dyadic decompositions. Both the results and the proofs are of independent interest.

%\newpage

\section{A martingale approach to Theorem~\ref{thm:quenched-first-intersection-recurrent}}
\label{sec:proof-steps}

\subsection{Paper organization}
\label{subsec:organization}

The central object of this paper is an auxiliary martingale denoted by $(D_k)_{k\in \NN_0}$. First, we introduce its motivation, construction and   convergence in Section~\ref{subsec:aux_martingale}. Next, we use this martingale framework to give a direct proof of Theorem~\ref{thm:quenched-first-intersection-recurrent} in Section~\ref{subsec:main-proof-recurrent-regime}. 
All a priori results in Section~\ref{subsec:aux_martingale}
 are proved in  Section~\ref{sec:proofs-for-aux-martingale}. We develop certain technical aspects of renewal theory in Section~\ref{sec:overshoot-potential-kernel} and Appendix~\ref{sec:fourier-methods}. These results are both fundamental to proofs elsewhere in the paper and of independent interest.

\subsection{Auxiliary martingale}
\label{subsec:aux_martingale}
In this section, we introduce the auxiliary martingale $(D_k)_{k\in\NN_0}$ and study its convergence.

\subsubsection{Motivations}
\label{subsubsec:auxiliary-martingale-motivation}

A direct analysis of the conditional tail 
$\PP(\rho_1>n\mid\tau)$ is to compute the $\PP_\sigma$-probability that $\sigma$ does not hit the $\tau$-trajectory location $n$. For a rigorous description,  we denote the last renewal index of $\tau$ before location $n$  by
\begin{equation}
    \label{eq:kappa-n}
    \kappa_n : = \max\{ k\in \NN_0: \tau_k \leq n \}, \quad 
    \text{for all }n \in \NN_0.
\end{equation}
By splitting the $\sigma$-trajectory at $\tau_{\kappa_n}$, it follows that, for a realization of $\tau$,
\begin{equation}
    \label{eq:direct-approach-of-quenched-tail}
    \PP(\rho_1>n\mid\tau) = \PP_\sigma\left( \sigma \cap \{\tau_1,\ldots,\tau_{\kappa_n} \} = \varnothing \right).
\end{equation}
This expression depends on the entire $\tau$-trajectory
up to $n$, whose size increases with $n$. Consequently it becomes hard to track as $n\to \infty$.

Instead, we take an indirect approach  by considering 
\begin{equation}\label{def:D_nk}
D_{n,k}:= \frac{\PP[ \rho_1>n \mid\sF_\tau(k)]}{\PP(\rho_1>n)}
\quad \text{and} \quad \sF_\tau(k):=\mathscr{F}(\tau_0,\ldots,\tau_k), \quad \text{for each } k\in \NN_0.
\end{equation}
Our strategy is threefold: (i) pass to the limit $D_k := \lim_{n\to \infty} D_{n,k}$, see \eqref{eq:limit-Dnk=Dk}; (ii) take $D_\infty := \lim_{k\to \infty} D_k$, see \eqref{eq:auxiliary-martingale-limit}; and (iii) show that $\lim_{n\to \infty} Z_n = D_\infty$. Roughly speaking, we decouple the joint asymptotics $\kappa_n \to \infty$ in \eqref{eq:direct-approach-of-quenched-tail} into two sequential limits: $n\to\infty$ first  and $k\to \infty$ next. Heuristically this indirect approach brings martingale theory into practice. Suppose that the limit $Z := \lim_{n\to\infty} Z_n$ in \eqref{eq:main-theorem-quenched-recurrent} exists both $\PP_\tau$-a.s.\ and in $L^1(\PP_\tau)$. Then $D_k = \lim_{n\to\infty} D_{n,k}$ coincides with $\EE [ Z \mid \sF_\tau(k) ]$, which forms a Doob martingale. This additional martingale structure significantly facilitates  subsequent computations with bare hands. Below we first define $D_k$ explicitly in \eqref{def:D_k}, and then verify that $(D_k)_{k\in \NN}$ is indeed a martingale sequence satisfying $\lim_{n\to\infty} D_{n,k}= D_k$; see Theorem~\ref{thm:auxiliary-martingale}~(i).

\subsubsection{Construction and convergence}
\label{subsubsec:auxiliary-martingale-construction-and-convergence}

For each $k \in \NN_0$, we define
\begin{equation}\label{def:D_k}
D_k:=\EE_\sigma[\one_{A_k} \zd(Y_k)\mid\sF_\tau(k)],
\end{equation}
where 
\begin{align}
    &  \overshoot_x : = \min\{ s\in \sigma: s>x\}-x,   && \text{for each } x\in \NN_0; \label{def:Cal-Overshoot} \\ 
    & A_k : = \{ \sigma \cap \{\tau_1,\ldots,\tau_k\} = \varnothing \}
     \quad \text{and}\quad Y_k:=\overshoot_{\tau_k}, &&
    \text{for each } k\in \NN_0; \label{eq:A_k-Y-k} \\
    & \zd(\ell):=\sum\limits_{n\ge0}u_\sigma(n)[u_\tau(n)-u_\tau (n+\ell)],    && \text{for each }  \ell \in \NN_0.  \label{def:d_l} 
\end{align}
The sequence $(Y_k)_{k\in \NN_0}$ denotes the successive overshoots of $\sigma$ with respect to the environmental threshold $(\tau_k)_{k\in \NN_0}$. The sequence  $(\zd(\ell))_{\ell \in \NN_0}$ is an \emph{overshoot potential kernel}; see Section~\ref{sec:overshoot-potential-kernel} for the well-posedness and the probabilistic interpretations. 

The following is our main theorem for the martingale $(D_k)_{k\in\NN_0}$.

\begin{theorem}\label{thm:auxiliary-martingale}
Assume that the intersection $\rho$ is recurrent. 
\begin{itemize} \itemsep -2pt
\item[\rm(i)] The sequence $(D_k)_{k\in \NN_0}$ given by \eqref{def:D_k} is a non-negative unit mean martingale adapted to $(\sF_\tau(k))_{k\in \NN_0}$. Hence, there exists an   $\sF_\tau$-measurable random variable $D_\infty \ge 0$ such that as $k\to\infty$,
\begin{equation}
D_k\xlongrightarrow{\PP_\tau\text{-a.s.}}D_\infty.
\label{eq:auxiliary-martingale-limit}
\end{equation}
Moreover, recall $D_{n,k}$ from \eqref{def:D_nk}, and then for each $k\in \NN_0$, as $n\to \infty$,
\begin{equation}
\label{eq:limit-Dnk=Dk}
D_{n,k}\xlongrightarrow{\PP_\tau\text{-a.s.\ and in }L^1(\PP_\tau)}D_k.
\end{equation}

\item[\rm(ii)] The limit $D_\infty$ in \eqref{eq:auxiliary-martingale-limit} satisfies the zero-one law
\begin{equation}
\PP_\tau(D_\infty=0)\in\{0,1\}.
\label{eq:zero-one-law-D-k-limit}
\end{equation}
\item[\rm(iii)] 
Under the Condition~\ref{cond:growth-of-renewal-functions},
the martingale $(D_k)_{k\in \NN_0}$ 
is $L^2(\PP_\tau)$-bounded, i.e., 
\begin{equation}
    \label{eq:D-k-bounded-second-moments}
    \sup_{k \ge 0} \EE_\tau\big[D_k^2\big] < \infty. 
\end{equation}
Hence, $(D_k)_{k\in \NN_0}$ is uniformly integrable and $D_k\xlongrightarrow{L^1(\PP_\tau)}D_\infty$ with
\begin{equation}
\label{eq:limit-unit-mean-and-strict-positivity}
    \PP_\tau(D_\infty>0)=1
    \quad \text{and} \quad 
    \EE_\tau[D_\infty]=1.
\end{equation}
\end{itemize}
\end{theorem}

 To prove Theorem~\ref{thm:quenched-first-intersection-recurrent}, we need to switch from $\lim_{k\to\infty} D_k$ to $\lim_{n\to\infty} Z_n$. Note that $k$ is the renewal sequence index and  $n$ is the renewal location index.  To connect
these two sets of indices, recall $\kappa_n$ in 
\eqref{eq:kappa-n} and set
\begin{equation}
    \label{eq:transfer-sigma-algebra}
    \mathscr{K}_n := \mathscr{F}(\tau_0,\ldots, \tau_{\kappa_n})=\mathscr{F}_\tau(\one_{\{0\in \tau\}},\ldots,\one_{ \{n\in \tau \} }) \quad \text{and} \quad 
    B_n:=\EE_\tau[D_\infty\mid\mathscr K_n].
\end{equation}

\begin{proposition} 
\label{prop:limit-transfer-intermediate-step}
Under Condition~\ref{cond:growth-of-renewal-functions}, there exists $C>0$ such that, for all $n$ large enough,
\begin{equation}
\label{eq:calendar-martingale-transfer-rate}
    \EE_\tau|B_n-Z_n|
\le
C\frac{\Lambda(U_\rho(n))}{U_\rho(n)}\xrightarrow{n\to \infty} 0.
\end{equation}

\end{proposition}

\subsection{Proof of Theorem \ref{thm:quenched-first-intersection-recurrent}}
\label{subsec:main-proof-recurrent-regime}
In this section, we prove our main result, the convergence \eqref{eq:main-theorem-quenched-recurrent} in Theorem \ref{thm:quenched-first-intersection-recurrent}.

\begin{proof}[Proof of Theorem \ref{thm:quenched-first-intersection-recurrent}]

We first prove the $L^1$-convergence. Since $\mathscr K_n\uparrow\mathscr F_\tau$ and $D_\infty\in L^1(\PP_\tau)$, L\'evy's upward theorem \cite[Section 14.2]{Williams:1991:PwM} therefore gives that
\begin{equation}
\label{eq:transferred-martingale-limit}
B_n
=
\EE_\tau[D_\infty\mid\mathscr K_n]
\xrightarrow{\PP_\tau\text{-a.s.\ and in }L^1(\PP_\tau)} D_\infty.
\end{equation}
By Proposition~\ref{prop:limit-transfer-intermediate-step}, $\lim_{n\to\infty} \EE_\tau|B_n-Z_n|=0$, which yields 
\[
Z_n \xrightarrow{\text{in }L^1(\PP_\tau)} D_\infty
\text{ as } n\to \infty. 
\]

We now turn to the $\PP_\tau$-a.s.\ convergence. Fix any $r>1$ and define  
$$
n_j
:=
\max\left\{
    n\in\NN_0:U_\rho(n)\le r^j
\right\}, \quad\text{for } j\in \NN.
$$
Let us claim and prove later that 
\begin{align}
      & U_\rho(n_j) \sim r^j, \quad\text{as } j\to \infty, \label{eq:main-theorem-proof-a.s.-convergence-intermediate-claim-1} \\
      & \sum_{j\ge j_0}
\EE_\tau|B_{n_j}-Z_{n_j}|
\le
C_r\sum_{j\ge j_0} \frac{\Lambda(r^j)}{r^j}<\infty,
\quad\text{for all sufficiently large } j_0.
\label{eq:main-theorem-proof-a.s.-convergence-intermediate-claim-2}
\end{align}
where $C_r>0$ is a constant depending on $r$. By Markov's inequality and applying the Borel--Cantelli Lemma to \eqref{eq:main-theorem-proof-a.s.-convergence-intermediate-claim-2}, we get
\begin{equation}
    \label{eq:main-theorem-proof-subsequence-a.s.-convergence}
    B_{n_j}-Z_{n_j} \xrightarrow{\PP_\tau\text{-a.s.}}  0,\quad\text{as } j \to \infty. 
\end{equation}

It remains to transit from the subsequence $(n_j)$ to the original sequence $(n)$. Write $q_n:=\PP(\rho_1>n)$. Note that 
$q_nZ_n = \PP(\rho_1>n\mid\tau)$ 
is non-increasing in $n$, thus 
\[
 q_{n_{j+1}}Z_{n_{j+1}} \le q_nZ_n \le q_{n_j}Z_{n_j},\quad\text{for any } n_j\le n\le n_{j+1}.
\]
Since \(q_n\) is also non-increasing, we get 
\begin{equation}
\label{eq:subsequence-sandwich}
\frac{q_{n_{j+1}}}{q_{n_j}}Z_{n_{j+1}}
\le
Z_n
\le
\frac{q_{n_j}}{q_{n_{j+1}}}Z_{n_j}.
\end{equation}
By \eqref{eq:critical-recurrent-annealed-tail} and
\eqref{eq:main-theorem-proof-a.s.-convergence-intermediate-claim-1}, as $j\to \infty$,
\[
\frac{q_{n_j}}{q_{n_{j+1}}}
\sim
\frac{U_\rho(n_{j+1})}{U_\rho(n_j)}
\longrightarrow r.
\]
Combining it with \eqref{eq:transferred-martingale-limit}, \eqref{eq:main-theorem-proof-subsequence-a.s.-convergence} and \eqref{eq:subsequence-sandwich}, we obtain that, almost surely,
$$
r^{-1}D_\infty
\le
\liminf_{n\to\infty}Z_n
\le
\limsup_{n\to\infty}Z_n
\le
rD_\infty 
\implies
\lim_{n\to\infty}Z_n=D_\infty=:Z. 
$$
The above deduction is valid by letting $r\downarrow 1$ through a countable sequence. Finally, by Theorem~\ref{thm:auxiliary-martingale}~(iii), the limit $Z$ is
\(\mathscr F_\tau\)-measurable with 
$\EE_\tau[Z]=1$ and $\PP_\tau(Z>0)=1$.

To prove \eqref{eq:main-theorem-proof-a.s.-convergence-intermediate-claim-1}, we recall that $U_\rho(n) \xrightarrow{n\to \infty} \infty$ since $\rho$ is recurrent. Hence, $n_j$ is well-defined  and $U_\rho(n_j)\le r^j<U_\rho(n_j+1) $
for all $j\in\NN$.
Since $U_\rho(n_j+1)-U_\rho(n_j) = u_\rho(n_j+1)\le1$, we have that for all $j$, $r^j-1<U_\rho(n_j)\le r^j$, which implies $U_\rho(n_j) \sim r^j$ as $j\to\infty$.

Finally, let us show \eqref{eq:main-theorem-proof-a.s.-convergence-intermediate-claim-2}. By Proposition~\ref{prop:limit-transfer-intermediate-step}, we have 
$$
\sum_j
\EE_\tau|B_{n_j}-Z_{n_j}|
\le
C
\sum_{j}  \frac{\Lambda(U_\rho(n_j))}{U_\rho(n_j)}
\leq 
C_r\sum_j\frac{\Lambda(r^j)}{r^j},
$$
where the last inequality is due to the monotonicity and the doubling condition of $\Lambda$ and the asymptotics \eqref{eq:main-theorem-proof-a.s.-convergence-intermediate-claim-1}. 
 For sufficiently large $j_0$ and each $j\ge j_0$, the monotonicity of $\Lambda$ gives 
 \begin{equation}
     \label{eq:Lambda-integrability;1}
      \frac{r-1}{r^2} \cdot 
\frac{\Lambda(r^j)}{r^j}
\le
\int_{r^j}^{r^{j+1}}
\frac{\Lambda(t)}{t^2}\,\dd t.
 \end{equation}
Recall that 
$\psi$ is
concave. Hence it is locally absolutely continuous on $(0,\infty)$ with
$\psi'_+=\psi'$  a.e.\ and hence,
\[
-\frac{\dd}{\dd t}
\left(\frac{\psi(t)}{t}\right)
=
\frac{\psi(t)-t\psi'(t)}{t^2}
=
\frac{\Lambda(t)}{t^2},
\quad\text{for }t>0~\text{a.e.}
\]
Using \(\psi(t)/t\to0\), we obtain
\begin{equation}
\label{eq:Lambda-integrability;2}
\frac{\psi(a)}{a}
=
\int_a^\infty
\frac{\Lambda(t)}{t^2}\,\dd t
<\infty,\quad\text{for any } a>0.
\end{equation}
Putting together \eqref{eq:Lambda-integrability;1}
and \eqref{eq:Lambda-integrability;2} gives the finiteness in \eqref{eq:main-theorem-proof-a.s.-convergence-intermediate-claim-2}, i.e., 
$$
\sum_{j\ge j_0} \frac{\Lambda(r^j)}{r^j} 
\leq \frac{r^2}{r-1} \int_{r^{j_0}} ^ \infty \frac{\Lambda(t)}{t^2} \,\dd t < \infty. 
$$

\end{proof}

%\newpage 

\section{Overshoot potential kernels}
\label{sec:overshoot-potential-kernel}

Throughout this section, we assume that \eqref{eq:renewal-pmf} holds under the critical and positive assumptions, and that the intersection $\rho = \tau \cap \sigma$ is recurrent. 

\subsection{Potential kernels}
\label{subsec:potential-kernels}

 We recall that $\zd(\ell)=\sum_{n\geq0}u_\sigma(n)
[ u_\tau(n)-u_\tau(n+\ell)]$  in \eqref{def:d_l}. By switching the role of $\tau$ and $\sigma$, we get analogously
 \begin{equation}
     \label{def:h_l}
     \mathpzc h(\ell):=\sum_{n\geq0}u_\tau(n)
[ u_\sigma(n)-u_\sigma(n+\ell) ] \text{ for each } \ell \in \NN_0.
 \end{equation}
 In particular, $\zd(0)=\zh(0)=0$.
 We call $(\zd(\ell))_{\ell\in \NN_0}$ and $(\zh(\ell))_{\ell\in \NN_0}$ \emph{overshoot potential kernels}. The first connection to potential kernels of recurrent random walks is explained  in Remark~\ref{rmk:explanation-potential-kernel}. The other connection to overshoot probabilities will be given in  Theorem~\ref{thm:fundamental-solution}.

\subsubsection{Well-definedness}
\label{subsubsec:potential-kernel-well-defined}

The following regularity theorem for renewal masses guarantees that $(\zd(\ell))_{\ell\in \NN}$ is well-defined. Its long proof is of independent interest because of an extensive yet tricky use of Fourier analysis; see Section~\ref{subsec:rmf-regularity}.  In the special case that the renewal process is constructed from return times of a nearest-neighbor Markov chain on $\NN_0$, we refer to \cite[Lemma B.2]{caravenna:sun:zygouras:2016} for an illuminating and direct proof.

\begin{theorem}[First-order regularities]
 \label{thm:regularities-r.m.f.}
Let $\tau$ be the renewal process whose inter-arrival distribution satisfies \eqref{eq:renewal-pmf}. Then for every $\delta\in(0, \alpha)$, there exists 
$C>0$ such that 
\begin{equation}
    \label{eq:rmf-increment-estimate}
    \left|u_\tau(n+k)-u_\tau(n)\right|
    \le
    C u_\tau(n)
    \left(\frac{k}{n}\right)^\delta  \text{ for all } n\in 
    \NN \text{ and }  k\in \NN_0.
\end{equation}   
\end{theorem}

\begin{corollary}[Well-definedness] 
\label{cor:potential-kernel-well-defined}    
 The series \eqref{def:d_l} and \eqref{def:h_l} are absolutely convergent, hence they are well-defined. Moreover, 
 for any $\delta>0$, there exists $C>0$ such that, for all $\ell\in \NN$,
\begin{equation}
    \label{eq:rough-bound-on-potential-kernels}
    \begin{aligned}
       & \max\{\zd(\ell), \zh (\ell)  \} \\
       & \leq \max \left \{ \sum_{n=0}^{\infty} u_\sigma(n)\left| u_\tau(n)-u_\tau(n+\ell) \right|,  \sum_{n=0}^{\infty} u_\tau(n)\left| u_\sigma(n)-u_\sigma(n+\ell) \right| \right\} \le C |\ell|^\delta.
    \end{aligned}
\end{equation} 
\end{corollary}

\begin{remark} 
\label{rmk:explanation-potential-kernel}
\normalfont
\begin{itemize} \itemsep -2pt
    \item[(i)] We recall the cumulative renewal function in  \eqref{eq:rho-cumulative-renewal-function}. Then absolute convergence implies  
\begin{equation}
    \label{eq:zd-is-potential-sequence}
    \zd(\ell) = \lim_{n\to \infty} \left[ \sum_{k=0}^n u_{\tau\cap\sigma}(k) - \sum_{k=0}^n u_{\tau\cap(\ell+\sigma)}(k) \right] = \lim_{n\to\infty}
\left[
U_{\tau \cap \sigma}(n)-U_{\tau\cap(\ell+\sigma)}(n)
\right]. 
\end{equation}
 Hence \(\zd(\ell)\) is the limiting difference of the expected numbers of joint renewals between  $\tau \cap \sigma$ and $\tau \cap (\ell+\sigma)$.
 While $ \lim_{n\to\infty}
\left[
U_{\tau \cap \sigma}(n)-U_{\tau\cap(\ell+\sigma)}(n)
\right]$ is finite, the  recurrence of $\rho$ forces $\lim_{n\to\infty}U_{\tau\cap \sigma}(n)=\lim_{n\to \infty}U_{\tau\cap(\ell+\sigma)}(n)=\infty$. If we replace the cumulative renewal function by a Green function, then we recover 
 the potential kernel of a recurrent random walk; see  \cite[Section 4.4]{Lawler:Limic:2010}.
 Heuristically this analogy has a renewal
interpretation: successive visits of a random walk to a fixed state form a renewal process.
    \item[(ii)]  A much sharper asymptotic relation is $\zd(\ell)\sim\zh(\ell)\sim U_\rho(\ell),\ell\to \infty$; see Proposition~\ref{prop:potentials-growth-envelope-estimates}. Nevertheless, we still need the weaker bound \eqref{eq:rough-bound-on-potential-kernels} in the sequel.
\end{itemize}
 
\end{remark}

\begin{proof}
    By the symmetry of $\tau$ and $\sigma$, it suffices to prove only for  $(\zd(\ell))_{\ell\in \NN_0}$. 
 By \eqref{eq:local_limit_renew} and  \eqref{eq:rmf-increment-estimate},   there exist constants $\delta\in (0,\alpha)$ and $C>0$  such that
\begin{equation}
\label{eq:local-error}
u_\sigma(n) \left|u_\tau(n)-u_\tau(n+\ell)\right|\leq \frac{C}{nL_\tau(n)L_\sigma(n)}\Big(\frac{\ell}{n}\Big)^\delta, \quad \text{for all } n\in \NN \text{ and } \ell \in  \NN_0.
\end{equation}
Potter's bound thus implies \eqref{eq:local-error} is summable over $n\in\NN_0$ and hence the defining series \eqref{def:d_l} is absolutely convergent.
Because the $\delta>0$ in \eqref{eq:local-error} can be arbitrarily small, Potter's bound and Karamata's theorem together imply \eqref{eq:rough-bound-on-potential-kernels}.

\end{proof}

\subsubsection{Properties}
\label{subsubsec:properties-of-potential-kernel}

We establish three fundamental properties of the potential kernels in Propositions~\ref{prop:limit-ratio-of-tails}--\ref{prop:harmonic_dh}. The latter two underpin the verification of the martingale property of $(D_k)_{k\in \NN_0}$ and admit operator-theoretic formulations in Section~\ref{subsubsec:killed-subMarkov-operators-and-fundamental-solution}. All three proofs rely on the \emph{joint renewal generating functions}. For $0<z<1$, $N \in \NN_0 \cup \{\infty\}$, $\ell\in \NN_0$, and $\varrho_1, \varrho_2\in \{\tau,\sigma\}$ , we define  
\begin{equation}
\label{eq:joint-renewal-generating-functions}
  \cU^{(N)}_{\varrho_1,\varrho_2} (z):=\sum\limits_{n=0}^N u_{\varrho_1}(n)u_{\varrho_2}(n)z^{n} \quad \text{and} \quad   \cU^{(N,\ell)}_{\varrho_1,\varrho_2}(z) :=\sum\limits_{n=0}^N u_{\varrho_1}(n)u_{\varrho_2}(n+\ell)z^{n+\ell}.
\end{equation}
When $N<\infty$, we also allow $z=1$.
Note that $\cU^{(N)}_{\varrho_1,\varrho_2}(z)=\cU^{(N)}_{\varrho_2,\varrho_1}(z)$ is symmetric in $\varrho_1$ and $\varrho_2$,  whereas
$\cU^{(N,\ell)}_{\varrho_1,\varrho_2}(z) \neq \cU^{(N,\ell)}_{\varrho_2,\varrho_1}(z)$ for $\ell\ge 1$ in general.

\begin{proposition}[Ratio limits] 
\label{prop:limit-ratio-of-tails}
 Define $\mathpzc S(\ell) := \inf ( \tau \cap (\ell+\sigma) )$ and $\mathpzc T(\ell) := \inf ( (\ell+\tau) \cap \sigma )$ for each $\ell\in \NN_0$, then
   \begin{equation}
   \label{eq:potential-kernel-as-ratio-limits}
        \lim_{n\to \infty} \frac{\PP(\mathpzc S(\ell) > n)}{\PP(\rho_1 > n)} = \mathpzc d(\ell)
        \quad \text{and} \quad 
        \lim_{n\to \infty} \frac{\PP(\mathpzc T(\ell) > n)}{\PP(\rho_1 > n)} = \mathpzc h(\ell).
    \end{equation}
\end{proposition}

We first establish the strict positivity of the potential
kernels, which will be needed in the Tauberian argument
for the ratio limits in Proposition~\ref{prop:limit-ratio-of-tails}. Positivity can also be derived independently from the joint harmonicity; see Remark~\ref{rmk:joint-harmonicity-implies-positivity}.

\begin{lemma}[Positivity]
\label{lem:potential-kernel-strict-positive}
For every $\ell\in\NN$, we have
\begin{equation}
\label{eq:potential-kernel-strict-positive}
\zd(\ell)
\ge \inf_{k\ge1}\frac{p_\tau(k+\ell)}{p_\tau(k)}>0
\quad\text{and}\quad
\zh(\ell)
\ge \inf_{k\ge1}\frac{p_\sigma(k+\ell)}{p_\sigma(k)}>0.
\end{equation}
\end{lemma}

\begin{proof}
By symmetry, it suffices to prove the positivity of $\zd$.
Fix $\ell\in\NN$, we claim that 
$$
c_\ell:=\inf_{k\ge1}\frac{p_\tau(k+\ell)}{p_\tau(k)}>0.
$$
Indeed, due to the regular variation \eqref{eq:renewal-pmf}, we have $p_\tau(k+\ell)/p_\tau(k)\to 1$ 
as $k\to\infty$. Hence, the positivity of $p_\tau$ implies $c_\ell>0$, and we immediately have
\begin{align*}
\PP(\mathpzc S(\ell)>n) 
\ge &  \sum_{k\ge 1} p_\tau(k+\ell) \PP( \mathpzc S (\ell) > n \mid \tau_1 = k+\ell  ) \\
= &  
\sum_{k\ge1}p_\tau(k+\ell)
\PP(\rho_1+\ell>n\mid\tau_1=k)\\
\ge &  
c_\ell \sum_{k\ge1} p_\tau(k)
\PP(\rho_1+\ell>n\mid\tau_1=k)
\ge  c_\ell\PP(\rho_1>n).
\end{align*}
To see $\zd(\ell)\ge c_\ell$, note that
\begin{align*}
U_{\tau\cap \sigma}(n)-U_{\tau\cap(\ell+\sigma)}(n)
= & 
U_{\rho}(n)-
\EE\left[
\one_{\{\mathpzc S(\ell)\le n\}}
U_{\rho}(n-\mathpzc S(\ell))
\right]\\
=&
\sum_{j=0}^n u_\rho(j)
\PP(\mathpzc S(\ell)>n-j)\\
\ge &
c_\ell\sum_{j=0}^n u_\rho(j)\PP(\rho_1>n-j) \\
= & c_\ell \PP \bigl(\rho \cap (n,\infty) \neq \varnothing \bigr) =c_\ell>0.
\end{align*}
Letting $n\to\infty$ and recalling
\eqref{eq:zd-is-potential-sequence} yield
$\zd(\ell)\ge c_\ell>0$.
\end{proof}

\begin{proof}[Proof of Proposition~\ref{prop:limit-ratio-of-tails}]
By symmetry, we only prove  for  $(\zd(\ell))_{\ell\in \NN_0}$. 
The case $\ell=0$ is immediate, so we fix $\ell\ge1$.
The strategy is to determine the asymptotic behavior of the generating function $\sum_{n\ge 0} \PP(\mathpzc{S}(\ell)>n)z^n$ as $z \uparrow 1$, and then apply a Tauberian theorem to obtain the tail asymptotics of $\PP(\mathpzc{S}(\ell)>n)$ as $n \to \infty$.

For all $n\ge \ell \ge 1$, the regeneration after the first intersection  gives that 
\begin{equation*} %\label{eq:MGF_S_l}
\begin{split}
&\PP(n\in\tau\cap(\ell+\sigma))=\sum\limits_{k=\ell}^n\PP(\mathpzc{S}(\ell)=k)\PP(n-k\in\tau)\PP(n-k\in\sigma)\\
 & \implies  \sum\limits_{n\geq\ell} u_\sigma(n-\ell)  u_\tau(n) z^n=\sum\limits_{n\geq\ell}\sum\limits_{k=\ell}^n\PP(\mathpzc{S}(\ell)=k)z^k \cdot u_\tau(n-k)u_\sigma(n-k)z^{n-k}\\
 & \implies  \sum\limits_{n\geq\ell} u_\sigma(n-\ell)  u_\tau(n) z^n=
 \sum\limits_{k \geq\ell}  \PP(\mathpzc{S}(\ell)=k)z^k  \sum\limits_{n \ge k}  u_\tau(n-k)u_\sigma(n-k)z^{n-k} \\
 & \implies  \cU_{\sigma,\tau}^{(\infty,\ell)}(z)=\EE[z^{\mathpzc{S(\ell)}}] \, \cU_{\sigma,\tau}^\infty(z) 
 \implies \EE[z^{\mathpzc{S(\ell)}}] = \frac{  \cU_{\sigma,\tau}^{(\infty,\ell)}(z) }{ \cU_{\sigma,\tau}^\infty(z)}.
\end{split}
\end{equation*}
By the layer-cake formula,  
$(1-z)\sum\limits_{n\geq0}\PP(\mathpzc{S}(\ell)>n)z^n = 1- \EE[z^{\mathpzc{S}(\ell)} ]$. Hence we have
\begin{equation}\label{eq:will_use_Tauberian}
\sum\limits_{n\geq0}\PP(\mathpzc{S}(\ell)>n)z^n = \frac{\cU_{\sigma,\tau}^{(\infty)}(z)-\cU_{\sigma,\tau}^{(\infty,\ell)}(z)}{(1-z)\, \cU_{\sigma,\tau}^{(\infty)}(z)}.
\end{equation}

 Let us analyze the behavior of quotient in \eqref{eq:will_use_Tauberian} to derive \eqref{eq:potential-kernel-as-ratio-limits}. Let  $U_\rho$ be the cumulative renewal function in  \eqref{eq:rho-cumulative-renewal-function}. Note that 
 $\sum_{k=0}^n u_\tau(k) u_\sigma(k) = U_\rho(n)$ and $U_\rho\in \mathrm{RV}_0$, 
thus applying the Tauberian theorem  \cite[Corollary 1.7.3]{Bingham:Goldie:Teugels:1987} to the ‌denominator gives 
\begin{equation}\label{eq:asymp_deno}
(1-z)\cU_{\sigma,\tau}^\infty(z)  \sim  (1-z)U_{\rho}\Big(\frac{1}{1-z}\Big) \text{ as } z\uparrow 1,
\end{equation}
 For the numerator, we claim and prove later that
\begin{equation}\label{eq:Uz_to_d} 
\lim\limits_{z\uparrow1}\left[\cU_{\sigma,\tau}^{(\infty)}(z)-\cU_{\sigma,\tau}^{(\infty,\ell)}(z)\right]=\zd(\ell). 
\end{equation}
By \eqref{eq:will_use_Tauberian}--\eqref{eq:Uz_to_d}, it follows that, as $z\uparrow 1$,
 \begin{equation*}
\sum\limits_{n\geq0}\PP(\mathpzc{S}(\ell)>n)z^n\sim\frac{\zd(\ell)}{(1-z)U_\rho(\frac{1}{1-z})}.
\end{equation*}
Since $\PP(\mathpzc{S}(\ell)>n)$ is monotone in $n$ and $\zd(\ell)>0$ by \eqref{eq:potential-kernel-strict-positive},  we use again the Tauberian theorem \cite[Corollary 1.7.3]{Bingham:Goldie:Teugels:1987}  
to conclude \eqref{eq:potential-kernel-as-ratio-limits}, i.e., 
\begin{equation*}
\PP(\mathpzc{S}(\ell)>n)\sim\frac{\zd(\ell)}{U_\rho(n)} \sim \zd(\ell) \PP(\rho_1>n) \text{ as } n\to\infty.
\end{equation*}

It remains to prove \eqref{eq:Uz_to_d}. We begin with the decomposition
\begin{equation}
\label{eq:decomposition-numerator-d-ell}
 \begin{aligned}
   \cU_{\sigma,\tau}^{(\infty)}(z)-\cU_{\sigma,\tau}^{(\infty,\ell)}(z) 
  = &  \sum\limits_{n\geq0} u_\sigma(n)[u_\tau(n)-u_\tau(n+\ell)]z^n\\
  & +(1-z^\ell)\sum\limits_{n\geq0}u_\sigma(n)u_{\tau}(n+\ell)z^n 
  =:
  \mathrm{TERM}_\mathrm{I} + \mathrm{TERM}_\mathrm{II}. 
\end{aligned}   
\end{equation}
Corollary~\ref{cor:potential-kernel-well-defined} gives $\sum_{n\ge 0} u_\sigma(n)|u_\tau(n)-u_\tau(n+\ell)|<\infty$,  the dominated convergence theorem proceeds to give  
\begin{equation}
\label{eq:decomposition-numerator-d-ell;term-1}
\lim_{z\uparrow 1}  \mathrm{TERM}_\mathrm{I}=\zd(\ell).
\end{equation}
To deal with $\mathrm{TERM}_\mathrm{II}$, we fix $0<\delta<\min\{\alpha,\beta\} \le 1/2$. Then Potter's bound and $\alpha+\beta=1$ implies
\begin{equation}
     \label{eq:renewal-mass-joint-bound}
     \begin{aligned}
         & u_\sigma(n)\le C_1(1+n)^{-\alpha+\delta} \\
         & u_\tau(n+\ell)\le C_1(1+n+\ell)^{-\beta+\delta} 
     \end{aligned}
     \quad  
    \text{for all } n, \ell \in \NN.
\end{equation}
Therefore, by the Tauberian theorem \cite[Corollary 1.7.3]{Bingham:Goldie:Teugels:1987}, we obtain
\begin{align}
    & \mathrm{TERM}_\mathrm{II} \leq  C_2(1-z^\ell)\sum\limits_{n\geq1}\frac{z^n}{n^{1-2\delta}}  
    \le  C_3 \frac{1-z^\ell}{(1-z)^{2\delta}}
    \le C_4\ell(1-z)^{1-2\delta} 
    \text{ as } z\uparrow 1 \notag \\
    & \implies \lim_{z\uparrow 1}  \mathrm{TERM}_\mathrm{II} = 0.
    \label{eq:decomposition-numerator-d-ell;term-2}
\end{align}
Thus \eqref{eq:Uz_to_d} follows from \eqref{eq:decomposition-numerator-d-ell},  \eqref{eq:decomposition-numerator-d-ell;term-1} and  \eqref{eq:decomposition-numerator-d-ell;term-2}.
\end{proof}

\begin{proposition}[Moments]
\label{prop:first_second_moments}
Random variables $\zd(\sigma_1)$ and $\zh(\tau_1)$ both have unit mean and finite second moments, i.e.,
\begin{equation}
    \label{eq:unit-mean-finite-second-mmts}
    \EE_{\sigma}[\zd(\sigma_1)]=\EE_\tau[\zh(\tau_1)]=1
    \quad \text{and} \quad 
     \max \left\{  \EE_\sigma\left[\zd(\sigma_1)^2\right], \EE_\tau \left[\zh(\tau_1)^2\right] \right\} < \infty.
\end{equation}
\end{proposition}

\begin{proof}
We only prove with respect to $\zd(\sigma_1)$. The finiteness of the second moment is direct from Potter's bound. Indeed, fix $\delta_1\in (0,\beta/2)$. Then,  by \eqref{eq:rough-bound-on-potential-kernels}, we have $\zd(x)\le C_1  x^{\delta_1}$ for all $x\in \NN$. Hence Potter's bound gives
\begin{equation*}
\EE_\sigma\big[\zd(\sigma_1)^2\big]=\sum\limits_{x\geq1}p_\sigma(x)\zd(x)^2\leq C_2\sum\limits_{x\geq1}\frac{L_\sigma(x)}{x^{1+\beta-2\delta_1}}<\infty.
\end{equation*}

We shall make a detour to get $\EE_\sigma[\zd(\sigma_1)]=1$ by passing to the limit $z \uparrow 1$ in suitably chosen generating functions. First, the renewal equation $u_\sigma(n)=\sum_{x=1}^n p_\sigma(x)u_\sigma(n-x)$ implies 
\begin{align}
&\sum\limits_{n\geq1}u_\tau(n)u_\sigma(n)z^n=\sum\limits_{n\geq1} u_\tau(n) \sum\limits_{x=1}^n p_\sigma(x) u_\sigma(n-x)z^n \notag \\
  & \implies   \cU_{\sigma,\tau}^{(\infty)}(z)-1=\sum\limits_{x\geq1}p_\sigma(x)\sum\limits_{n\geq x}u_\tau(n)u_\sigma(n-x)z^n \notag \\
  & \implies   \cU_{\sigma,\tau}^{(\infty)}(z)-1=\sum\limits_{x\geq1} p_\sigma(x)\, \cU_{\sigma,\tau}^{(\infty,x)}(z) \notag \\
  & \implies   \sum\limits_{x\geq 1}p_\sigma(x)\big[\cU_{\sigma,\tau}^{(\infty)}(z)-\cU_{\sigma,\tau}^{(\infty,x)}(z)\big]=1.  
  \label{eq:unit-mean-zd;indirect-1}
\end{align}
Second, from  \eqref{eq:Uz_to_d} and the definition of $\EE_\sigma(\cdot)$, we respectively note that   
\begin{equation}
     \label{eq:unit-mean-zd;indirect-2}
     \lim_{z\uparrow1}\left[\cU_{\sigma,\tau}^{(\infty)}(z)-\cU_{\sigma,\tau}^{(\infty,x)}(z) \right]=\zd(x)
\quad \text{and} \quad 
\EE_\sigma[\zd(\sigma_1)]=\sum_{x\geq1} p_\sigma(x)\zd(x).
\end{equation}
Third,  we fix $0<\delta_2<\min\{\alpha,\beta\} \le 1/2$ and claim that, as $z\uparrow 1$,
\begin{equation}
\label{eq:difference-bound-cU-in-moment-properties}
   \left|\cU_{\sigma,\tau}^{(\infty)}(z)-\cU_{\sigma,\tau}^{(\infty,x)}(z) \right|\leq C_3 x^{\delta_2}, \quad   \text{for all }  x\ge 1. 
\end{equation}
Thus  $\EE_\sigma[\zd(\sigma_1)]=1$ follows immediately from \eqref{eq:unit-mean-zd;indirect-1}, \eqref{eq:unit-mean-zd;indirect-1}, and  \eqref{eq:difference-bound-cU-in-moment-properties} through the dominated convergence theorem.

To show \eqref{eq:difference-bound-cU-in-moment-properties}, we further split \eqref{eq:decomposition-numerator-d-ell} into 
\begin{align*}
   \cU_{\sigma,\tau}^{\infty}(z)-\cU_{\sigma,\tau}^{\infty,x}(z)
  & = \sum\limits_{n\geq0}u_\sigma(n)[u_\tau(n)-u_\tau(n+x)]z^n \\
  & \phantom{=}+ \left(\sum_{n\le x} + \sum_{n>x} \right)(1-z^x)u_\sigma(n)u_\tau(n+x)z^n  \\
  &  =:  \mathrm{TERM}_\mathrm{I} + \left( \mathrm{TERM}_\mathrm{II.1} + \mathrm{TERM}_\mathrm{II.2} \right).
\end{align*}
By \eqref{eq:local-error} and Potter's bound,  we have
  $$
 \mathrm{TERM}_\mathrm{I} \leq   \sum_{n\ge 0}  u_\sigma(n) \left|u_\tau(n)-u_\tau(n+x)\right|  \le  C_4 x^{\delta_2},
 \quad 
 \text{for all }  x\in \NN_0. 
  $$
 Note that $(1-z^x) u_\sigma(n)u_\tau(n+x)z^n \le u_\sigma(n)u_\tau(n+x)$, hence \eqref{eq:renewal-mass-joint-bound} gives 
$$
   \mathrm{TERM}_{\mathrm{II.1}}
\le \sum_{n=0}^x u_\sigma(n)u_\tau(n+x)
\le \frac{C_5}{x^{\beta-\delta_2/2}}
\sum_{n=0}^x
\frac{1}{(1+n)^{\alpha-\delta_2/2}}
\leq C_6 x^{\delta_2},
\quad \text{for all } x\in\NN.
$$
A final application of \eqref{eq:renewal-mass-joint-bound} yields
\begin{align*}
    \mathrm{TERM}_\mathrm{II.2} \leq  C_7(1-z^x)\sum\limits_{n>x}\frac{z^n}{n^{1-\delta_2}} \le & C_7 \frac{1-z^x}{x^{1-\delta_2}} \sum\limits_{n\ge 0} z^n \\
    = &  C_7\frac{ (1-z^x) x^{\delta_2}}{(1-z) x}  \le C_8   x^{\delta_2}, \quad \text{for all } x\in \NN.
\end{align*}
The bounds on $ \mathrm{TERM}_\mathrm{I}$, $\mathrm{TERM}_\mathrm{II.1}$ and $\mathrm{TERM}_\mathrm{II.2}$
together give \eqref{eq:difference-bound-cU-in-moment-properties}.

\end{proof}

\begin{proposition}[Joint harmonicity]
\label{prop:harmonic_dh}
 For all $y\in \NN$, the overshoot potential kernels satisfy 
\begin{equation}\label{eq:harmonic_d}
\begin{split}
\zd(y)&=\sum\limits_{x=1}^{y-1}p_\tau(x)\zd(y-x)+\sum\limits_{x=y+1}^\infty p_\tau(x)\zh(x-y),\\
\zh(y)&=\sum\limits_{x=1}^{y-1} p_\sigma(x)\zh(y-x)+\sum\limits_{x=y+1}^\infty p_\sigma(x)\zd(x-y).
\end{split}
\end{equation}
\end{proposition}
\begin{proof}
We only prove the first identity in \eqref{eq:harmonic_d}; the argument is again indirect by involving limits of suitable generating functions.

For any $y\in \NN$ and $N\in \NN$, we define the truncated potential kernels
\begin{equation}\label{eq:truncated-potential-kernels}
\begin{aligned}
    & \zd_N(y):=\sum_{n=0}^N u_\sigma(n)[ u_\tau(n)- u_\tau(n+y) ] =\cU_{\sigma,\tau}^{(N)}(1)-\cU_{\sigma,\tau}^{(N,y)}(1)  \xrightarrow{N\to \infty}  \zd(y),\\
    &\zh_N(y):=\sum_{n=0}^N u_\tau(n)[ u_\sigma(n)- u_\sigma(n+y) ] =\cU_{\tau,\sigma}^{(N)}(1)-\cU_{\tau,\sigma}^{(N,y)}(1)\xrightarrow{N\to \infty}  \zh(y),
\end{aligned}
\end{equation}
where limits are guaranteed by \eqref{eq:zd-is-potential-sequence}. We fix $y\in \NN$ for the remainder of the proof.
We claim and prove later that 
\begin{equation}
    \label{eq:joint-harmonicity-truncation-strategy}
     \lim\limits_{N\to\infty}  \left[\zd_N(y)-\sum\limits_{x=1}^{y-1}p_\tau(x)\zd_N(y-x)-\sum\limits_{x=y+1}^\infty p_\tau(x)\zh_N(x-y) \right] = 0.
\end{equation}
Choose any $\delta_1\in (0,\alpha)$. Note that \eqref{eq:rough-bound-on-potential-kernels} and Potter's bound imply
\begin{align*}
& |\zh_{N} (x-y)| \le C_1 |x-y|^{\delta_1} \text{ for all } x>y  \\
& \implies \sum\limits_{x>y}p_\tau(x)\zh(x-y)\leq C_2 \sum\limits_{x>y}\frac{L_\tau(x)}{x^{1+\alpha}}(x-y)^{\delta_1}\leq C_2\sum\limits_{x>y}\frac{L_\tau(x)}{x^{1+\alpha-\delta_1}}< \infty,
\end{align*}
which allows us to apply the dominated convergence theorem to \eqref{eq:joint-harmonicity-truncation-strategy}. Thus  \eqref{eq:truncated-potential-kernels} immediately gives \eqref{eq:harmonic_d} because
\begin{align*}
0=&\lim\limits_{N\to\infty} \left[ \zd_N(y)-\sum\limits_{x<y}p_\tau(x)\zd_N(y-x)-\sum\limits_{x>y}p_\tau(x)\zh_N(x-y)\right]\\
=&\zd(y)-\sum\limits_{x=1}^{y-1}p_\tau(x)\zd(y-x)-\sum\limits_{x=y+1}^\infty p_\tau(x)\zh(x-y).
\end{align*}

We now turn to \eqref{eq:joint-harmonicity-truncation-strategy}.
Let us first derive an algebraic manipulation \eqref{eq:compare_xy} of $\cU_{\sigma,\tau}^{(N,y)}$ and then rearrange the pre-limit in \eqref{eq:joint-harmonicity-truncation-strategy} as \eqref{eq:error_term}.
By conditioning on $\tau_1=x$,  we have
\begin{align*}
 \cU_{\sigma,\tau}^{(N,y)}(1)
 = & \sum\limits_{n=0}^N u_\sigma(n)u_\tau(n+y) \\ 
 =& \sum\limits_{n=0}^N u_\sigma(n)\sum\limits_{x=0}^{n+y}p_\tau(x)u_\tau(n+y-x) \\
 = & \sum\limits_{x=1}^{N+y}p_\tau(x)\sum\limits_{n=(x-y)_+}^Nu_\sigma(n)u_\tau(n+y-x). 
\end{align*}
The summation starts from $x=1$ because $p_\tau(0)=0$.
\begin{itemize}   \itemsep -2pt
    \item If $x\leq y$, then $(x-y)_+=0$ and 
$$
\sum\limits_{n=0}^Nu_\sigma(n)u_\tau(n+y-x)=\cU_{\sigma,\tau}^{(N,y-x)}(1).
$$
\item If $x>y$, then $(x-y)_+=x-y$ and
\begin{equation*}
\sum\limits_{n=x-y}^N u_\sigma(n)u_\tau(n+y-x)=\sum\limits_{n=0}^{N-(x-y)}u_\tau(n)u_\sigma(n+x-y)= \cU_{\tau,\sigma}^{(N-(x-y),x-y)}(1).
\end{equation*}
\end{itemize}
Hence we obtain
\begin{equation}\label{eq:compare_xy}
\cU_{\sigma,\tau}^{(N,y)}(1)=\sum\limits_{x=1}^y p_\tau(x) \,\cU_{\sigma,\tau}^{(N,y-x)}(1)+\sum\limits_{x=y+1}^{N+y}p_\tau(x) \, \cU_{\tau,\sigma}^{(N-(x-y),x-y)}(1).    
\end{equation}
 Using $\cU_{\tau,\sigma}^{(N)}(1)=\cU_{\tau,\sigma}^{(N)}(1)$,   \eqref{eq:truncated-potential-kernels},  and  \eqref{eq:compare_xy}, 
 we can rewrite the pre-limit in \eqref{eq:joint-harmonicity-truncation-strategy} as 
\begin{align}
&\phantom{=}\zd_N(y)-\sum\limits_{x<y}p_\tau(x)\zd_N(y-x)-\sum\limits_{x>y}p_\tau(x)\zh_N(x-y) \notag \\
&=  \cU_{\sigma,\tau}^{(N)}(1) - \cU_{\sigma,\tau}^{(N,y)}(1) \notag \\
& \phantom{=} -\sum\limits_{x=1}^{y-1}p_{\tau}(x) \left[\cU_{\sigma,\tau}^{(N)}(1)-\cU_{\sigma,\tau}^{(N,y-x)}(1) \right] 
 -\sum\limits_{x=y+1}^\infty p_\tau(x) \left[\cU_{\sigma,\tau}^{(N)}(1)-U_{\tau,\sigma}^{(N,x-y)}(1)\right] \notag \\
& = p_\tau(y)  \cU_{\sigma,\tau}^{(N)}(1)-\cU_{\sigma,\tau}^{(N,y)}(1)+\sum\limits_{x=1}^{y-1} p_\tau(x)   \cU_{\sigma,\tau}^{(N,y-x)}(1)+\sum\limits_{x=y+1}^\infty p_\tau(x)   \cU_{\tau,\sigma}^{(N,x-y)}(1) \notag \\
& =\left(\sum\limits_{x=y+1}^{\lfloor N/2+y \rfloor} + \sum\limits_{x=\lfloor N/2+y \rfloor+1}^{N+y}\right)p_\tau(x)\big[\cU_{\tau,\sigma}^{(N,x-y)}(1)-\cU_{\tau,\sigma}^{(N-(x-y),x-y)}(1)\big] \notag \\
& \phantom{=} +\sum\limits_{x=N+y+1}^\infty p_\tau(x)  \cU_{\tau,\sigma}^{(N,x-y)}(1)   =: \mathrm{TERM}_\mathrm{I.1}+\mathrm{TERM}_\mathrm{I.2} + \mathrm{TERM}_\mathrm{II}. 
\label{eq:error_term}
\end{align}
Consequently, to establish \eqref{eq:joint-harmonicity-truncation-strategy}, it suffices to show that
\begin{equation}
    \label{eq:joint-harmonicity-three-terms-all-vanish}
    \lim_{N\to \infty} \mathrm{TERM}_\mathrm{I.1} =  \lim_{N\to \infty} \mathrm{TERM}_\mathrm{I.2} =  \lim_{N\to \infty} \mathrm{TERM}_\mathrm{II} = 0.
\end{equation}

To this end, fix
$0<\delta_2<\min\{\alpha/2,\beta/2\}$.
We first consider $\mathrm{TERM}_{\mathrm{II}}$.
By \eqref{eq:local_limit_renew} and Potter's bound,
for all $x>y$ and $n\in\NN_0$,
$$
u_\tau(n)u_\sigma(n+x-y)
\leq
\frac{C_3}
     {(1+n)^{1-\alpha-\delta_2}
      (1+n+x-y)^{1-\beta-\delta_2}}
\leq
\frac{C_3}{(1+n)^{1-2\delta_2}}.
$$
Hence, by Karamata's theorem,
\begin{equation}
\label{eq:second_error}
\begin{aligned}
    \mathrm{TERM}_{\mathrm{II}}
\leq
C_4\sum_{x>N+y}p_\tau(x)
\sum_{n=0}^N
\frac{1}{(1+n)^{1-2\delta_2}}
 \leq & 
C_5 N^{2\delta_2}\PP_\tau(\tau_1>N) \\
\leq &
C_6\frac{L_\tau(N)}{N^{\alpha-2\delta_2}}
\xrightarrow{N\to\infty}0.
\end{aligned}
\end{equation}

Next we analyze $\mathrm{TERM}_\mathrm{I.1}$ and $\mathrm{TERM}_\mathrm{I.2}$. 
With the same $0<\delta_2<\min\{ \alpha/2, \beta/2\}$, we again use Potter's bound to note that  
\begin{align*} 
& \cU_{\tau,\sigma}^{(N,x-y)}(1)-\cU_{\tau,\sigma}^{(N-(x-y),x-y)}(1) \\
= & \sum\limits_{n=N-(x-y)+1}^N u_\tau(n)u_\sigma(n+x-y) 
\leq C_7\sum\limits_{n=N-(x-y)+1}^N\frac{1}{n^{1-\alpha-\delta_2} (n+x-y)^{1-\beta-\delta_2}}.
\end{align*} 
\begin{itemize}\itemsep -2pt
    \item If $x-y\leq N/2$, then $n=N-(x-y)+1\geq N/2$. Hence we have
    \begin{align}
        \mathrm{TERM}_\mathrm{I.1} \leq &  C_7 \sum\limits_{x=y+1}^{\lfloor y+N/2 \rfloor}p_\tau(x)\sum\limits_{n=N-(x-y)+1}^N\frac{1}{n^{1-\alpha-\delta_2} (n+x-y)^{1-\beta-\delta_2}} \notag  \\
\leq & C_8 \sum\limits_{x=y+1}^{\lfloor y+N/2 \rfloor}\frac{L_\tau(x)}{x^{1+\alpha}} \cdot \frac{x-y}{N^{1-2\delta_2}}  \notag \\
\leq   & \frac{C_9}{N^{1-2\delta_2}}\sum\limits_{x=y+1}^{\lfloor y+N/2 \rfloor}\frac{L_\tau(x-y)}{(x-y)^{\alpha}} 
\leq   \frac{  C_9 }{N^{1-2\delta_2}}  \sum\limits_{x=1}^{N}\frac{L_\tau(x)}{x^{\alpha}}\leq C_{10}\frac{L_\tau(N)}{N^{\alpha-2\delta_2}} \xrightarrow{N\to\infty} 0.  \label{eq:first_error_1}  
    \end{align}
    where $C_9$ and $C_{10}$ are respectively due to Potter's bound and Karamata's theorem.

 \item If $N/2\le  x-y\leq N$, then 
 \begin{align}
   \mathrm{TERM}_\mathrm{I.2} \leq & C_7  \sum\limits_{x= \lfloor y+\frac{N}{2} \rfloor}^{N+y}p_\tau(x)\sum\limits_{n=N-(x-y)+1}^N\frac{1}{n^{1-\alpha-\delta_2} (n+x-y)^{1-\beta-\delta_2}} \notag \\ 
   \leq& C_{11}\sum\limits_{x=\lfloor y+\frac{N}{2} \rfloor}^{N+y}\frac{L_\tau(x)}{x^{1+\alpha}}\sum\limits_{n=1}^N\frac{1}{n^{1-2\delta_2}} \notag \\
\leq& C_{12} N^{2\delta_2}\sum\limits_{x>N/2}\frac{L_\tau(x)}{x^{1+\alpha}}\leq C_{13} \frac{L_\tau(N)}{N^{\alpha-2\delta_2}} 
\xrightarrow{N\to \infty} 0,
\label{eq:first_error_2}
 \end{align}
 where $C_{12}$ and $C_{13}$ are both due to Karamata's theorem.
\end{itemize}
Bounds \eqref{eq:first_error_1}, \eqref{eq:first_error_2}, and \eqref{eq:second_error} obviously give \eqref{eq:joint-harmonicity-three-terms-all-vanish}. So we complete the proof.
\end{proof}

\subsubsection{Regularities}
\label{subsubsec:regularities-of-potential-kernel}

First-order regularities for the potential kernels
$(\zd(\ell))_{\ell \in \NN_0}$ and $(\zh(\ell))_{\ell \in \NN_0}$
are essential for the $L^2$-bounded martingale analysis in
Section~\ref{subsec:bounded-square-integrability}. We begin with sharp unit increment asymptotics. The proof uses a
Fourier-analytic argument which is parallel to the proof of
Theorem~\ref{thm:regularities-r.m.f.}; see  Section~\ref{subsec:potential-kernel-asymptotics}.

\begin{theorem}[Unit increment]
\label{thm:potential-kernel-unit-increment-regularity}
Let $C_{\alpha,\beta}$ be given by \eqref{eq:Big-Constant-C-alpha-beta}.
Then, as \(m\to\infty\),
\begin{equation}
\label{eq:potential-kernel-increment-regularity}
\mathpzc d(m+1)-\mathpzc d(m)
\sim \mathpzc h(m+1)-\mathpzc h(m) \sim 
\frac{C_{\alpha,\beta}}
     {mL_\tau(m)L_\sigma(m)}
\end{equation}
Hence, both $\zd$ and $\zh$ are eventually strictly increasing. 
\end{theorem}

\begin{corollary}[General increment]
\label{cor:potential-kernel-first-order-regularities}

\begin{itemize}\itemsep -2pt
    \item[\rm (i)] Fix $R>2$, then, as $m\to \infty$,
\begin{equation}
\label{eq:shift-potential-separation}
\mathpzc d(\lfloor Rm\rfloor)-\mathpzc d(2m)
\sim \mathpzc h(\lfloor Rm\rfloor)-\mathpzc h(2m)
\sim \frac{C_{\alpha,\beta} \log(R/2)}{L_\tau(m) L_\sigma(m)}.
\end{equation}
\item[\rm (ii)] Fix $\delta>0$. Then there exists 
$C>0$ such that all the following statements hold for all $m\in \NN$.
\begin{itemize} 
    \item[\rm(ii.1)]  If $0\leq n\leq 2m$, then
\begin{equation}\label{eq:shift-potential-regularity-near}
\max\left \{\left|\mathpzc d(n)-\mathpzc d(m)\right|,\left|\mathpzc h(n)-\mathpzc h(m)\right| \right\}
 \le  \frac{C}{L_\tau(m) L_\sigma(m)}
       \left(\frac{m}{n+1}\right)^\delta.
\end{equation}
\item[\rm(ii.2)] If $x\geq 2m$ and $1\leq w\leq m$, then
\begin{equation}\label{eq:shift-potential-regularity-far}
\max\left\{ \left|\mathpzc d(x-w)-\mathpzc d(m)\right|
 , \left|\mathpzc h(x-w)-\mathpzc h(m)\right| \right\}
 \le  \frac{C}{L_\tau(m) L_\sigma(m)}
       \left(\frac{x}{m}\right)^\delta.
\end{equation}
\item[\rm (ii.3)] If $0\leq x\leq m/2$, then
\begin{equation}\label{eq:shift-potential-local}
\max \left\{\left|\mathpzc d(m-x)-\mathpzc d(m)\right|, 
\left|\mathpzc h(m-x)-\mathpzc h(m)\right|
\right\}
 \le   \frac{C}{L_\tau(m) L_\sigma(m)} \frac{x}{m}.
\end{equation}
\end{itemize}
\end{itemize}

\end{corollary}

\begin{proof}
We establish the estimates only for $\zd$; analogous arguments apply directly to $\zh$. For brevity, set $L_\rho(j) := L_\tau(j) L_\sigma(j) \in \mathrm{RV}_0$. By \eqref{eq:potential-kernel-increment-regularity}, there exists a constant $C_0 > 0$ such that
\begin{equation}
\label{eq:potential-increment-upper-bound}
\left|\mathpzc d(j+1)-\mathpzc d(j)\right| 
\leq \frac{C_0}{j L_\rho(j)} \text{ for all } j \ge 1.
\end{equation}

  \textit{Part (i).}
By \eqref{eq:potential-kernel-increment-regularity} and the local uniformity of $\mathrm{RV}_0$-functions \cite[Theorem 1.2.1]{Bingham:Goldie:Teugels:1987}, it follows that 
\begin{align*}
& \mathpzc d(\lfloor Rm\rfloor)-\mathpzc d(2m)
=
\sum_{j=2m}^{\lfloor Rm\rfloor-1}
 \bigl[\mathpzc d(j+1)-\mathpzc d(j)\bigr]
\sim 
\sum_{j=2m}^{\lfloor Rm\rfloor-1}\frac{C_{\alpha,\beta}}{jL_\rho(j)} 
\sim \frac{C_{\alpha,\beta}}{L_\rho(m)} \sum_{j=2m}^{\lfloor Rm\rfloor-1} \frac{1}{j} \\
& \implies \mathpzc d(\lfloor Rm\rfloor)-\mathpzc d(2m) \sim  \frac{C_{\alpha,\beta}}{L_\rho(m)} \int_2^R\frac{\dd t}{t} = \frac{C_{\alpha,\beta} \log(R/2)}
     {L_\tau(m)L_\sigma(m)},
\end{align*}
which implies \eqref{eq:shift-potential-separation}.

\textit{Part (ii.1).}
If $n=0$, then  \eqref{eq:shift-potential-regularity-near} follows from \eqref{eq:rough-bound-on-potential-kernels} and Potter's bound. If $1\le n \le m$,  then Potter's bound and \eqref{eq:potential-increment-upper-bound} give
\begin{align*}
     & \frac{1}{L_\rho(j)}  \leq    \frac{C_1}{L_\rho(k)} \left(\frac{k}{j}\right)^\delta \text{ for all }
      1\le j\le k \\
      & \implies \left|\mathpzc d(m)-\mathpzc d(n)\right|
 \leq    \sum_{j=n}^{m-1}\frac{C_2}{j L_\rho(j)} 
 \le \frac{C_3 m^\delta}{L_\rho(m)}
 \sum_{j=n}^{m-1}\frac{1}{j^{1+\delta}}
 \leq
\frac{C_4}{L_\rho(m)}
 \left(\frac{m}{n+1}\right)^\delta.
\end{align*}
 If $m<n\le 2m$,  
 then we apply local uniformity of slow variations to get
 \begin{align*}
    & L_\rho(j) \ge C_5 L_\rho(m) \text{ for all } m\ge 1 \text{ and } m\le j \le 2m \\
    & \implies  \left|\mathpzc d(n)-\mathpzc d(m)\right| 
 \le 
  \frac{C_6}{L_\rho(m)}  \sum_{j=m}^{n-1} \frac{1}{j}
 \leq    \frac{C_7}{L_\rho(m)}  \left(\frac{m}{n+1}\right)^\delta.
 \end{align*}
 Thus \eqref{eq:shift-potential-regularity-near} holds for all $0\leq n \leq 2m$.

 \textit{Part (ii.2).}
In the given ranges of $x$ and $w$, we have $x-w\ge m$. Thus Potter's bound and \eqref{eq:potential-increment-upper-bound} give \eqref{eq:shift-potential-regularity-far}, i.e., 
\begin{align*}
  & \frac{1}{L_\rho(j)} \leq \frac{C_8}{L_\rho(m)}  \left(\frac{j}{m}\right)^\delta \text{ for all }  m \le j \le x-w   \\
  & \implies 
  \left|\mathpzc d(x-w)-\mathpzc d(m)\right|
\leq
 \sum_{j=m}^{x-w}\frac{C_0}{j{L_\rho(j)}}
\leq
  \sum_{j=m}^{x} \frac{C_9  j^{\delta-1} }{L_\rho(m) m^\delta}
  \leq 
 \frac{C_{10}}{L_\rho(m)}  \left(\frac{x}{m}\right)^\delta.
\end{align*}

\textit{Part (ii.3).}
For any $0\le x\le m/2$,
we have $m\ge m-x \ge m/2$. Thus the local uniformity of slow variations $C_{11} L_\rho(m) \le L_\rho(j)$ for all $j \in [m/2,m]$. Consequently   \eqref{eq:shift-potential-local} follows from
\begin{equation}
    \left|\mathpzc d(m-x)-\mathpzc d(m)\right|
   \leq
 C_0\sum_{j=m-x}^{m-1}\frac{1}{jL_\rho(j)} 
 \leq
 \frac{C_{12} x}{m L_\rho(m)}.
\end{equation}
\end{proof}

\begin{proposition}[$\mathrm{RV}_0$-growth and envelope estimates] 
\label{prop:potentials-growth-envelope-estimates}
\begin{itemize}\itemsep -2pt
    \item[\rm(i)] As $m\to\infty$,  the potential kernel $\zd$ has a slowly varying growth
\begin{equation}\label{eq:shift-potential-growth}
\begin{aligned}
    & \zd(m)=U_\rho(m)+O\left( \frac{1}{L_\tau(m) L_\sigma(m)} \right),\\
    & \zh(m)=U_\rho(m)+O\left( \frac{1}{L_\tau(m) L_\sigma(m)} \right).
\end{aligned} 
\end{equation}
Consequently, the following asymptotics hold
\begin{align}\label{eq:shift-potential-comparison}
\mathpzc d(m)\sim\mathpzc h(m)\sim U_\rho(m) 
\quad\text{and}\quad
|\mathpzc d(m)-\mathpzc h(m)| = O\left( \frac{1}{L_\tau(m) L_\sigma(m)} \right). 
\end{align}
    \item[\rm (ii)] For every $\delta>0$, there exist $C>0$ and $n_0\in\NN$ such that
\begin{equation}
\label{eq:potential-kernel-envelope-estimates}
\max\{\zd(m),\zh(m)\}
\le
U_\rho(n)
+
Cnu_\rho(n)
\left(1\vee\frac m n\right)^\delta \text{ for all } m\in\NN \text{ and } n\ge n_0.
\end{equation}
\end{itemize}

\end{proposition}

 \begin{remark}
 \label{rmk:joint-harmonicity-implies-positivity}
 \normalfont
     For all sufficiently large $\ell$, we have  $\zd(\ell), \zh(\ell)>0$  by \eqref{eq:shift-potential-comparison}. 
     In addition we recall that probability masses $p_\tau(\cdot)$ and $p_\sigma(\cdot)$ are all positive. Thus the joint harmonicity \eqref{eq:harmonic_d} forces $\zd(\ell),\zh(\ell)>0$ for all $\ell\in \NN$. 
 \end{remark}

\begin{proof}
Again we only need to prove with respect to $\zd(m)$. 

\textit{Part (i).}
By definition of $\zd(m)$, we get  
\begin{equation*}
\begin{split}
\zd(m)&=\sum\limits_{r\geq0}u_\sigma(r)[u_\tau(r)-u_\tau(r+m)]\\
&=U_\rho(m)-\sum\limits_{r=0}^m u_\sigma(r)u_\tau(r+m)+\sum\limits_{r>m}u_\sigma(r)[u_\tau(r)-u_\tau(r+m)].
\end{split}
\end{equation*}
\begin{itemize} \itemsep -2pt
    \item If $0\le r \le m$, then $m\leq r+m\leq 2m$.By $\alpha+\beta=1$ and Karamata's theorem, 
\begin{equation*}
\sum\limits_{r=0}^{m}u_\sigma(r)u_\tau(r+m)\leq\frac{C_1}{m^{1-\alpha}L_\tau(m)}\sum\limits_{r=1}^m\frac{1}{r^{1-\beta}L_\sigma(r)}\leq\frac{C_2}{L_\tau(m)L_\sigma(m)}.
\end{equation*}
    \item If $r>m$, then Theorem \ref{thm:regularities-r.m.f.} and Karamata's theorem give
\begin{align*}
 \sum\limits_{r>m} u_\sigma(r)|u_\tau(r)-u_\tau(r+m)|  
 \leq & C_3\sum\limits_{r>m}u_\sigma(r)u_\tau(r)\Big(\frac{m}{r}\Big)^\delta \\
 \le &
  C_4 m^\delta\sum\limits_{r>m}\frac{1}{r^{1+\delta}L_\sigma(r)L_\tau(r)} 
\leq\frac{C_5}{L_\sigma(m)L_\tau(m)}.
\end{align*}
\end{itemize}
Combining the two bounds together yields  \eqref{eq:shift-potential-growth}, which immediately implies  \eqref{eq:shift-potential-comparison}.

\textit{Part (ii).}
By Theorem~\ref{thm:potential-kernel-unit-increment-regularity},  $\zd$ is eventually non-decreasing. And  by part~(i) and recurrence, $\zd(n)\sim U_\rho(n) \to \infty$ as $n\to \infty$.  Hence, for all sufficiently large $n$ and all $m\le n$,  
\begin{equation}
    \label{eq:potential-kernel-envelope-estimates;small-m}
    \max_{1\le m\le n} \zd(m)
\le \zd(n)
\le U_\rho(n) + \frac{C_6}{L_\tau(n) L_\sigma(n)} \le  U_\rho(n) + C_7 nu_\rho(n).
\end{equation}
It remains to consider the case $m>n$. First we note that \eqref{eq:potential-kernel-envelope-estimates;small-m} gives $ \zd(m)
\le U_\rho(m)+ C_7 m u_\rho(m)$ by taking $n$ large enough.  Next we note that $U_\rho(m)=U_\rho(n)+\sum_{j=n+1}^m u_\rho(j)$. Therefore, 
by applying  Potter's bound to the slowly varying sequence $(mu_\rho(m))_{m\in \NN}$, it follows that  
\begin{align}
  \zd(m)
\le & U_\rho(m)+ C_7 m u_\rho(m)  \notag \\
 = & U_\rho(n)
  +  n u_\rho(n) \sum_{j=n+1}^{m}\frac{j u_\rho(j)}{n u_\rho(n)} \frac{1}{j} + C_7 m u_\rho(m) 
  \notag \\
 \le & U_\rho(n)
  + C_8 n u_\rho(n) \sum_{j=n+1}^{m} \left( \frac{j}{n }\right)^\delta \frac{1}{j} + C_7 m u_\rho(m)  
\le U_\rho(n) 
  +C_9 n u_\rho(n) \left(\frac m n\right)^\delta.
  \label{eq:potential-kernel-envelope-estimates;big-m}
\end{align}
Putting together  \eqref{eq:potential-kernel-envelope-estimates;small-m} and \eqref{eq:potential-kernel-envelope-estimates;big-m} gives \eqref{eq:potential-kernel-envelope-estimates}.

\end{proof}

\subsection{Overshoots}
\label{subsec:overshoots}

\subsubsection{Sub-Markov operators and fundamental solution}
\label{subsubsec:killed-subMarkov-operators-and-fundamental-solution}
Recall that $\overshoot_x = \min\{ s\in \sigma: s > x \} - x$ is the overshoot of $\sigma$ with respect to the threshold $x \in \NN_0$.
Hence the last renewal decomposition yields the   overshoot probability masses  
\begin{equation}
     \label{eq:sigma-overshoot-x-killed-pmf;1}
     Q_x(v) := \PP(x \notin \sigma, \overshoot_x  =v) = \sum_{r=0}^{x-1} u_\sigma(r) p_\sigma(x+v-r), \quad \text{for all } v\in \NN.
\end{equation}
The requirement $\{x\notin\sigma\}$ gives a killing on $\{x\in \sigma\}$ i.e.\ 
$$
\sum_{v=1}^\infty Q_x(v) = 1 - \PP(x\in \sigma) = 1-u_\sigma(x) < 1.
$$
By allowing a delay $\sigma_0 = y \in \NN_0$, we extend \eqref{eq:sigma-overshoot-x-killed-pmf;1} by letting 
\begin{equation}
 \label{eq:sigma-overshoot-x-killed-pmf;2}
    \begin{aligned}
        Q_x(y,v) 
       := &  \PP( x \notin \sigma, \overshoot_x=v \mid \sigma_0=y) \\
        = & 
 \begin{cases}
  \one_{\{v=y-x \}} \quad & \text{if } x<y \\
  0 &\text{if }  x=y \\
   Q_{x-y}(0,v) = Q_{x-y}(v) & \text{if }  x>y 
 \end{cases},   
 \quad \text{for all } x \in \NN_0 \text{ and } v\in \NN.
    \end{aligned}
\end{equation}
Thus  $Q_x(y,\cdot)$ denotes a \emph{defective probability mass function}  on $\NN$. Correspondingly, we have  a \emph{sub-Markov operator} $ \MM_x: L^0_+(\NN) \to L^0_+(\NN)$ given by 
    \begin{equation}
    \label{eq:sub-Markov-operator-M-x}
    \begin{aligned}
        & f\in  L^0_+(\NN) \quad \text{iff} \quad f:\NN\to [0,\infty], \\
        &(\MM_x f)(y) := \sum_{v\ge 1} Q_x(y,v) f(v), \quad \text{for all } y \in \NN_0. 
    \end{aligned}
\end{equation}
It is well-defined because $\MM_x \one \le \one$ and $\Vert \MM_x f \Vert_\infty \leq \Vert f \Vert_\infty$.
By taking weighed averages of \eqref{eq:sigma-overshoot-x-killed-pmf;2} and \eqref{eq:sub-Markov-operator-M-x}, we get the expected defective p.m.f.\ $Q(\cdot,\cdot)=\EE \,Q_X(\cdot,\cdot)$ and  the expected sub-Markov operator $\MM:=\EE \, \MM_X$ with respect to the random threshold $X=\tau_1$, i.e., 
\begin{equation}
    \label{eq:weighed-averages-pmf-subMarkov}
     Q(y,v):=\sum_{x=0}^\infty p_\tau(x) Q_x(y,v) 
     \quad \text{and} \quad 
         \MM:= \sum_{x=0}^\infty p_\tau(x) \MM_x,
\end{equation}
Under this operator-theoretic framework, 
the potential kernel $(\zd(\ell))_{\ell\in \NN_0}$ turns into a \emph{fundamental solution}; see  \eqref{eq:fundamental-solution-property}. Hence, we derive the renewal overshoot counterpart of 
\cite[Proposition 4.4.2]{Lawler:Limic:2010}.

\begin{theorem} 
\label{thm:fundamental-solution}
 Let $\operatorname{id}:L^0(\NN_0) \to L^0(\NN_0)$ be the identity map. Then  the potential kernel $(\zd(\ell))_{\ell \in \NN_0}$ is a positive fundamental solution except that $\zd(0)=0$, i.e., 
 \begin{equation}
 \label{eq:fundamental-solution-property}
 [ (-\operatorname{id} + \MM) \zd ] (\ell) = \delta_0(\ell) \text{ for all }\ell \in \NN_0.
\end{equation}
\end{theorem}

\begin{proposition}[Operator-theoretic aspect of joint harmonicity]
\label{prop:operator-aspects-of-joint-harmonicity}

 Fix any $x\in\NN$. Then 
  \begin{equation}
     (\MM_x\zd)(0) = \sum_{v\ge 1} Q_x(0, v) \zd(v)  = \zh(x). 
         \label{eq:operator-reciprocity;1}   
    \end{equation}
 More generally,  for all $y\in\NN_0$, we have
    \begin{equation}
        \label{eq:operator-reciprocity;2}
        (\MM_x\zd)(y)
        =
        \begin{cases}
            \zd(y-x), & x<y.\\
            0,        & x=y.\\
            \zh(x-y), & x>y.
        \end{cases}
    \end{equation}
\end{proposition}

\begin{proof}[Proof of Theorem~\ref{thm:fundamental-solution}]
For each $y\in \NN_0$, we average \eqref{eq:operator-reciprocity;2}
with respect to $p_\tau(x)$ to get  
\begin{align*}
    (\MM\zd)(y)
    &=
    \sum_{x\ge1}p_\tau(x)(\MM_x\zd)(y)\\
    &=
    \sum_{x<y}p_\tau(x)\zd(y-x)
    +
    \sum_{x>y}p_\tau(x)\zh(x-y).
\end{align*}
If $y\ge 1$, then $(\MM \zd)(y)=\zd(y)$
by \eqref{eq:harmonic_d}. If $y=0$, then by \eqref{eq:operator-reciprocity;2} and \eqref{eq:unit-mean-finite-second-mmts},
$$
(\MM \zd)(0) = \sum_{x=1}^\infty p_\tau(x) \zh(x) = 1.
$$
Because $\zd(0)=0$, so $[(\MM-\operatorname{id})\zd](0)=1$. We thus  prove \eqref{eq:fundamental-solution-property}.
\end{proof}

\begin{proof}[Proof of Proposition~\ref{prop:operator-aspects-of-joint-harmonicity}]
With a substitution in the second identity of  \eqref{eq:harmonic_d}, we get  
   \begin{equation}
       \label{eq:operator-harmonicity;plug-in;1}
        \sum_{v\ge 1} p_\sigma(x-r+v) \zd(v)  = \zh(x-r) - \sum_{a=1}^{x-r-1} p_\sigma(a) \zh(x-r-a), \quad \forall \, r<x.
   \end{equation}
We then expand  $Q_x(0,v)=Q_x(v)$ according to  decomposition \eqref{eq:sigma-overshoot-x-killed-pmf;1} and  plug  in \eqref{eq:operator-harmonicity;plug-in;1} i.e.\   
 \begin{align*}
   (\MM_x \zd )(0)=&\sum\limits_{v\geq1}Q_x(v)\zd(v)\\
   =& \sum\limits_{r=0}^{x-1}u_\sigma(r)\sum\limits_{v\geq1}p_\sigma(v+x-r)\zd(v) \\ 
   = & \sum\limits_{r=0}^{x-1}u_\sigma(r)\left[\zh(x-r)-\sum\limits_{a=1}^{x-r-1}p_\sigma(a)\zh(x-r-a)\right].  
 \end{align*}
 With another substitution $s:=r+a$, it follows that 
\begin{align*}
(\MM_x\zd)(0)
 = & \sum_{r=0}^{x-1}
u_\sigma(r)\zh(x-r) - \sum_{s=1}^{x-1}
\zh(x-s)
\sum_{r=0}^{s-1}
u_\sigma(r)p_\sigma(s-r) \\
= & \sum_{r=0}^{x-1}
u_\sigma(r)\zh(x-r) - \sum_{s=1}^{x-1}
\zh(x-s) u_\sigma(s) = u_\sigma(0) \zh(x)=\zh(x).
\end{align*}
 This proves  \eqref{eq:operator-reciprocity;1}. We proceed to combine 
   \eqref{eq:operator-reciprocity;1} with  \eqref{eq:sigma-overshoot-x-killed-pmf;2} and hence we get \eqref{eq:operator-reciprocity;2} as
     \begin{equation*}
\begin{split}
(\MM_x\mathpzc d)(y)=\sum\limits_{v=1}^\infty Q_x(y,v)\zd(v)=
\begin{cases}
\displaystyle
\sum\limits_{v=1}^\infty\one_{\{v=y-x\}}\zd(v)=\zd(y-x),\quad&\text{if}~x<y.\\[5pt]
0,\quad&\text{if}~x=y.\\[5pt]
\displaystyle
\sum\limits_{v=1}^\infty Q_{x-y}(0,v)\zd(v)=\zh(x-y),\quad&\text{if}~x>y.
\end{cases}
\end{split}
\end{equation*}
\end{proof}

\subsubsection{An overshoot estimate}
\label{subsubsec:overshoot-estimates}

 The following lemma states that 
 a renewal process overshoots a large level
by a comparable amount with probability bounded away
from zero. Roughly it is a discrete reminiscent of the
scaling property of overshoots for stable subordinators, see 
\cite[Exercise~5.8(iii)]{Kyprianou:2014:Levy-Fluctuations}.

\begin{lemma}
\label{lem:overshoot-probab-uniform-lower-bound}
Fix $0<c_1<c_2<\infty$ and let
$I_m=[c_1m,c_2m]\cap\mathbb N$. Then
\begin{equation}
\label{eq:ui-overshoot-interval-mass}
\liminf_{m\to \infty} \, 
\inf_{x\in[m,4m]\cap\mathbb N} \PP_\sigma(x\notin\sigma, \overshoot_x \in I_m)
  > 0.
\end{equation}
\end{lemma}

\begin{proof}
Fix $x\in[m,4m]\cap\mathbb N$ and set
$J_x=[x/4,x/2]\cap\mathbb N$.  Denote by $r$ the last renewal point  before $\sigma$ overshoots $x$. By restricting $r\in J_x$,  the last renewal decomposition gives
$$ 
\PP_\sigma(x\notin\sigma, \overshoot_x \in I_m) =
\sum_{v\in I_m}Q_x(v)
\ge
\sum_{r\in J_x}\sum_{v\in I_m}
u_\sigma(r)p_\sigma(x+v-r).
$$
If $r\in J_x$ and
$v\in I_m$, then
\[
\frac{r}{m}\in \left[\frac14, 2 \right]
\quad \text{and} \quad 
\frac{x+v-r}{m}\in\Big[\frac12+c_1,\frac{15}{4}+c_2\Big].
\]
By the local uniformity of slow variations  \cite[Theorem 1.2.1]{Bingham:Goldie:Teugels:1987}, there exists $m_0 \in \NN$ and constants $c_3,c_4$  such that for all $m \ge m_0, x \in [m,4m]\cap \NN, r\in J_x$ and $v\in I_m$,  
\[ 
u_\sigma(r)\ge
c_3\frac{m^{\beta-1}}{L_\sigma(m)} 
\quad \text{and} \quad 
p_\sigma(x+v-r)\ge
c_4\frac{L_\sigma(m)}{m^{1+\beta}}.
\]
By increasing $m_0$, we assume that $|J_x| \ge m/8$   and  $|I_m| \ge  (c_2-c_1)m/2$ for all $ x \ge m\ge m_0$. Hence, we obtain \eqref{eq:ui-overshoot-interval-mass} because 
$$
\sum_{v\in I_m}Q_x(v) \ge \frac{c_3c_4}{m^2}|J_x|\,|I_m|
\ge \frac{c_3c_4(c_2-c_1)}{16}>0, \quad \text{for all }    4m \ge x \ge  m\ge m_0.
$$
\end{proof}

%\newpage 

\section{Convergence of auxiliary martingale}
\label{sec:proofs-for-aux-martingale}

For  convenience, we recall the following frequently used notations from \eqref{def:D_k}--\eqref{def:d_l}:
\begin{align*}
&D_k=\EE_{\sigma}\left[\one_{A_k}\zd(Y_k)\mid\sF_\tau(k) \right] =\EE\left[\one_{A_k}\zd(Y_k)\mid\sF_\tau(k) \right], && \text{for all }  k \in \NN_0; \\ 
& A_k = \{ \sigma\cap \{\tau_1,\ldots,\tau_k\} = \varnothing \},  &&  \text{for all }  k \in \NN_0;\\
& Y_k = \overshoot_{\tau_k} \text{ and } \overshoot_x : = \min\{ s\in \sigma: s>x\}-x, &&  \text{for all } k\in \NN_0 \text{ and } x\in \NN_0; \\ 
& \zd(\ell)= \sum\limits_{r\ge0}u_\sigma(r)[u_\tau(r)-u_\tau(r+\ell)], &&  \text{for all } \ell \in \NN_0.
\end{align*}
In the sequel, we respectively prove the martingale property, zero-one law and $L^2(\PP_\tau)$-boundedness in 
Section~\ref{subsec:auxiliary-martingale-basic-convergence}, Section \ref{subsec:zero-one-law} and Section \ref{subsec:bounded-square-integrability} respectively.  Finally, in Section~\ref{subsec:limits-transfer-estimates}, we prove Proposition~\ref{prop:limit-transfer-intermediate-step} which helps to recover $\lim_{n\to\infty} Z_n$  from $\lim_{k\to\infty} D_k$.

\subsection{Proof of Theorem~\ref{thm:auxiliary-martingale}~(i)}
\label{subsec:auxiliary-martingale-basic-convergence}

\begin{proof}[Proof of \eqref{eq:auxiliary-martingale-limit} in Theorem~\ref{thm:auxiliary-martingale}~(i)]
By definition, \(D_k\) is non-negative and
\(\mathscr F_\tau(k)\)-measurable. With respect to the initial index $k=0$,
\eqref{eq:unit-mean-finite-second-mmts} gives
\[
D_0=\EE_\sigma[\mathpzc d(\sigma_1)]=1.
\]
Below we check that \( (D_k)_{k\in \NN_0} \)  is a martingale.

By the tower property, we have for each $k\in \NN_0$, 
\begin{align*}
\EE_\tau[D_{k+1}\mid\sF_\tau(k)]&=\EE_\tau\big[\EE_\sigma[\one_{A_{k+1}}\zd(Y_{k+1})\mid\sF_\tau(k+1)] \,\big|\, \sF_\tau(k)\big]\\
&=\EE[\one_{A_{k+1}}\zd(Y_{k+1})\mid\sF_\tau(k)] \\
& =  \EE\left[ \one_{A_k} \one_{ \{\tau_{k+1} \notin \sigma \} }\zd(Y_{k+1})   \, \middle | \, \mathscr{F}_\tau(k) \right].
\end{align*}
Using \eqref{eq:sigma-overshoot-x-killed-pmf;2}--\eqref{eq:fundamental-solution-property}   and $Y_k\ge 1$,  we obtain  that 
\begin{align}
    \EE\left[ \one_{A_k} \one_{ \{\tau_{k+1} \notin \sigma \} }\zd(Y_{k+1})   \, \middle | \, \mathscr{F}_\tau(k) \right]
    = &
\sum_{x=1}^\infty
p_\tau(x)\,
\EE \left[ \one_{A_k} \big(\MM_x\mathpzc d \big)(Y_k)
  \,\middle|\,\mathscr F_\tau(k)
\right] \label{eq:proof_D_k_martingale;1} \\ 
= & 
\EE \left[ \one_{A_k} \sum_{x=1}^\infty
p_\tau(x)\, \big(\MM_x\mathpzc d \big)(Y_k)
  \,\middle|\,\mathscr F_\tau(k)
\right] \label{eq:proof_D_k_martingale;2} \\ 
= & 
\EE \left[ \one_{A_k} \big(\MM\mathpzc d \big)(Y_k)
  \,\middle|\,\mathscr F_\tau(k)
\right]=  \EE \left[ \one_{A_k}  \mathpzc d(Y_k)
  \,\middle|\,\mathscr F_\tau(k)
\right]    \label{eq:proof_D_k_martingale;3}
\end{align}
Therefore,  $\EE_\tau[D_{k+1}\mid\sF_\tau(k)] = D_k$ for each $k\in \NN_0$, which is a martingale with unit mean. 
\end{proof}

There exists a more explicit operator representation of $D_k$, which brings convenience when we prove the zero-one law in Section~\ref{subsec:zero-one-law}. 
Given $x_1,\ldots,x_k\in \NN$, we first note that the composition of $(\MM_{x_1}\circ \cdots \circ \MM_{x_k})f$ has the following explicit expansion
\begin{equation}\label{def:convolution_M}
(\MM_{x_1} \circ \cdots \circ \MM_{x_k} f) (y) = \sum_{v_1 \ge 1}   Q_{x_1}(y, v_1) \cdots \sum_{v_k\ge 1} Q_{x_k} (v_{k-1},v_k) f(v_k).
\end{equation}
Thus, under the condition $\{\tau_1=x_1,\ldots, \tau_k- \tau_{k-1}=x_k\}$, it follows that 
\begin{align*}
& \EE\left( 1_{A_k} \zd(Y_k) \mid \tau_1=x_1,\ldots, \tau_k-\tau_{k-1}= x_k  \right)  \\
= & \sum_{y \ge 1}^\infty p_\sigma(y) \sum_{v_1 \ge 1}   Q_{x_1}(y, v_1) \cdots \sum_{v_k\ge 1} Q_{x_k} (v_{k-1},v_k) \zd(v_k)  \\
=& \sum_{y\ge 1}  p_\sigma(y) (\MM_{x_1} \circ \cdots \circ \MM_{x_k} \zd) (y). 
\end{align*}
To sum up, we have derived the operator representation of $D_k$ by
\begin{equation}
\label{eq:operator-structure-of-D-k}
D_k
= \sum_{y\ge1}p_\sigma(y)
\bigl[
  (\MM_{X_1}\circ\cdots\circ \MM_{X_k})\mathpzc d
\bigr](y).
\end{equation}

\begin{proof}[Proof of \eqref{eq:limit-Dnk=Dk} in Theorem~\ref{thm:auxiliary-martingale}~(i)]
For brevity we write $q_n:=\PP(\rho_1>n)$.
If $k=0$, then $D_{n,0}=1$ for all $n\in\NN$ trivially and $D_0=\EE_\sigma[\zd(\sigma_1)]=1$ by \eqref{eq:unit-mean-finite-second-mmts}. 

Next we fix $k\in \NN$ and first establish the $\liminf$-part in the $\PP_\tau$-a.s.\ convergence
\begin{equation}
\label{eq:Dnk-liminf}
\liminf_{n\to\infty}D_{n,k}
\ge D_k.
\end{equation}
Indeed, the regenerative property of $\tau$ and $\sigma$ gives 
\begin{equation}
\label{eq:Dnk-regenerative-lower-bound;0}
D_{n,k}
\ge
\EE_\sigma \left[
 \one_{A_k} \one_{ \{n>\tau_k \}}
 \frac{
   \PP\left(\mathpzc S(Y_k)>n-\tau_k\right)
 }{q_n}
 \,\middle|\,\sF_\tau(k)
\right]
\end{equation}
where $\mathpzc S(y) = \inf\{\tau\cap(y+\sigma)\}$ is defined in Proposition~\ref{prop:limit-ratio-of-tails}. Fix any realization $(\tau_0,\tau_1,\ldots,\tau_k)
= (0,t_1\ldots,t_k)$. It follows that 
\begin{equation}
  \label{eq:Dnk-regenerative-lower-bound;1}
 \lim_{n\to\infty} \one_{ \{n>t_k \}} = \lim_{n\to\infty} \frac{q_{n-t_k}}{q_n}= 1 
 \quad \text{and} \quad 
 \lim_{n\to\infty} \frac{
 \PP\left(\mathpzc S(y)>n-t_k\right)
}{
 q_{n-t_k}
}
=
\zd(y)
\end{equation}
by the finiteness of $t_k$, $(q_n)_{n\in \NN}\in \mathrm{RV}_0$ and  \eqref{eq:potential-kernel-as-ratio-limits}
 respectively. 
 In view of  \eqref{eq:Dnk-regenerative-lower-bound;1}, it suffices to apply Fatou's lemma to  \eqref{eq:Dnk-regenerative-lower-bound;0} to get \eqref{eq:Dnk-liminf}.

We can now prove the $L^1(\PP_\tau)$-convergence. Due to  $\EE D_{n,k} = \EE D_k=1$, we note that
$$
\EE |D_{n,k}-D_k| =   \EE D_{n,k} + \EE D_k - 2 \EE \min( D_{n,k},D_k)  
  =  2 - 2  \EE \min( D_{n,k},D_k).
$$
As $n\to \infty$,  $\EE \min( D_{n,k},D_k) \to \EE D_k = 1$ by \eqref{eq:Dnk-liminf} and the dominated convergence theorem. Thus we obtain
\begin{equation}
    \label{eq:Dnk-L1-convergence}
   \lim_{n\to \infty}  \EE_\tau|D_{n,k}-D_k| = 0.
\end{equation}

Finally we complete the proof of $\PP_\tau$-a.s.\ convergence.
For the realization $(\tau_0,\tau_1\ldots,\tau_k)
= (0,t_1\ldots,t_k)$, let $c:= \PP(\tau_1=t_1,\ldots,\tau_k=t_k) > 0$.
Then, conditionally on the atom $\{ \tau_1=t_1, \ldots,\tau_k=t_k\}$, 
the Markov inequality and \eqref{eq:Dnk-L1-convergence} force that
\begin{equation}
\label{eq:Dnk-lim-a.s.-convergence-atom}
    \begin{aligned}
      |D_{n,k} - D_k|  
       =    \Big| & q_n^{-1} \PP[ \rho_1>n \mid \tau_1=t_1,\ldots,\tau_k=t_k    ] \\
       & - \EE[\one_{A_k} \zd(Y_k) \mid \tau_1=t_1,\ldots,\tau_k=t_k] \Big| 
   \leq  c^{-1} \EE_\tau|D_{n,k}-D_k| \xrightarrow{n\to\infty} 0.
    \end{aligned}
\end{equation}
Because the sigma-field $\mathscr{F}_\tau(k)$ is countably atomized and \eqref{eq:Dnk-lim-a.s.-convergence-atom} holds on each atom of positive probability, we conclude that    
$\lim_{n\to \infty}D_{n,k} \xlongequal{\PP_\tau\text{-a.s.}} D_k$.
\end{proof}

\subsection{Zero--One law}
\label{subsec:zero-one-law}
In this section, we prove the zero-one law \eqref{eq:zero-one-law-D-k-limit} for $D_\infty$ via a standard argument.  First, by interchanging the limit $\lim_{k\to\infty}$ and the summation $\sum_{y\ge 1}$ in the decomposition \eqref{eq:operator-structure-of-D-k} of $D_k$, we get a mixture representation for $D_\infty$. We then introduce a suitable shift operator to reduce $\{D_\infty=0\}$ to a tail event, which implies the zero-one law. 

\subsubsection{A mixture representation}

Recall that $Y_0=\sigma_1$ and write
$X_k:=\tau_k-\tau_{k-1}$ for $k\in\NN$.
For each $k\in\NN_0$ and $y\in\NN$, define
\begin{equation}
\label{eq:definition-D-k-(y)}
    D_k^{(y)}
    := \EE\left[
        \one_{A_k}\zd(Y_k)
        \,\middle|\,\sF_\tau(k),\,\sigma_1=y
    \right]
    =
    \bigl[
        (\MM_{X_1}\circ\cdots\circ\MM_{X_k})\zd
    \bigr](y).
\end{equation}
The empty composition is understood as the identity
operator, so that $D_0^{(y)}=\zd(y)$.
We claim that $(  D_k^{(y)})_{k\in \NN_0}$ is also a martingale.
Indeed, by the operator representation \eqref{eq:definition-D-k-(y)}, \eqref{eq:weighed-averages-pmf-subMarkov} and \eqref{eq:fundamental-solution-property}, and the independence of \(X_{k+1}\)
from \(\sF_\tau(k)\), it follows that 
\begin{align*}
    \EE_\tau\left[D_{k+1}^{(y)}
       \, \middle| \, \sF_\tau(k)\right] = & \EE_\tau \Big(  \big[ \MM_{X_1}\circ\cdots\circ\MM_{X_k} (\MM\zd) \big] (y)  \, \big | \, \sF_\tau(k) \big] \Big) \\
        =& \EE_\tau \big(  [
  (\MM_{X_1}\circ\cdots\circ\MM_{X_k})\zd ](y)   \mid \sF_\tau(k) \big) = D^{(y)}_k.
\end{align*}
Since $D^{(y)}_0=\zd (y)$, 
\((D_k^{(y)})_{k\ge0}\) is therefore a non-negative martingale with mean $\zd(y)$.

\begin{proposition}[Mixture representation]
\label{prop:mixture-representation}
 Denote by $D^{(y)}_\infty$ the a.s.-limit for the martingale 
 \((D_k^{(y)})_{k\ge0}\) in 
  \eqref{eq:definition-D-k-(y)}, then
\begin{equation}
\label{eq:mixture-representation-infinite-k}
D_\infty \xlongequal{\PP_\tau\text{-a.s.}}  \sum_{y\ge1}p_\sigma(y)D_\infty^{(y)},
\end{equation}
such that the series \eqref{eq:mixture-representation-infinite-k} is $L^1(\PP_\tau)$-convergent.
\end{proposition}

\begin{proof}
Fix integers $M\ge1$ and $k\ge 1$. 
By plugging \eqref{eq:definition-D-k-(y)} into \eqref{eq:operator-structure-of-D-k}, it follows that  
\begin{align*}
%\label{eq:mixture-representation-finite-k}
& D_k \xlongequal{\PP_\tau\text{-a.s.}}  \sum_{y\ge1}p_\sigma(y)D_k^{(y)}, \quad \text{for any } k\in \NN.\\
&\implies D_k-\sum_{y=1}^{M}p_\sigma(y)D_k^{(y)}
=
\sum_{y>M}p_\sigma(y)D_k^{(y)}
\ge0.
\end{align*}
Since $y\in \NN$ is countable,  on a set with $\PP_\tau$-probability one,   we  have that  $D_k\to
D_\infty$ and $D_k^{(y)}\to D_\infty^{(y)}$ simultaneously for all
$y\ge1$. Letting $k\to\infty$ with fixed $M$ yields
\begin{equation}
    \label{eq:mixture-representation-difference-direct-bound}
    D_\infty-\sum_{y=1}^{M}p_\sigma(y)D_\infty^{(y)}
=
\lim_{k\to\infty}
\sum_{y>M}p_\sigma(y)D_k^{(y)}
\ge0.
\end{equation}
Obviously the monotone convergence theorem and \eqref{eq:mixture-representation-difference-direct-bound} imply
$$
\sum_{y=1}^{M}p_\sigma(y)D_\infty^{(y)}  \; \Big \uparrow \;     \sum_{y=1}^{\infty}p_\sigma(y)D_\infty^{(y)}\quad\text{and}\quad \sum\limits_{y=1}^\infty p_\sigma(y)D_\infty^{(y)} \le D_\infty.
$$
Recall that $\EE_\tau[D_k^{(y)}]=d(y)$  and $\sum_{y\ge 1} p_\sigma(y) \zd(y) = 1$. Thus Fatou's lemma and \eqref{eq:mixture-representation-difference-direct-bound} give 
\begin{align*}
%\label{eq:mixture-representation-difference-moment-bound}
   \EE_\tau \left[
D_\infty-\sum_{y=1}^{\infty}
 p_\sigma(y)D_\infty^{(y)}
\right]  \le   &  \EE_\tau \left[
D_\infty-\sum_{y=1}^{M}
 p_\sigma(y)D_\infty^{(y)}
\right] \\
\le &
\liminf_{k\to\infty}
\EE_\tau\!\left[
 \sum_{y>M}p_\sigma(y)D_k^{(y)}
\right]   
= 
\sum_{y>M}p_\sigma(y)\zd(y) \xlongrightarrow{M \uparrow \infty} 0.
\end{align*}
Hence, both  
\eqref{eq:mixture-representation-infinite-k} and $L^1(\PP_\tau)$-convergence follow from above.
\end{proof}

\subsubsection{Proof of Theorem~\ref{thm:auxiliary-martingale}~(ii)}

Let $\theta$ be the shift operator on the \(\tau\)-trajectories, namely, 
\begin{equation}
    \label{eq:theta-left-shift}
    \theta\tau
:=\{\tau_{j+1}-\tau_1\}_{j\geq0}=\{0,\tau_2-\tau_1,\tau_3-\tau_1,\ldots\}.
\end{equation}
Since the increments $\tau_j-\tau_{j-1}, j\in \NN$ are i.i.d.\ and the shift operator $\theta$ is $\PP_\tau$-preserving, $\theta$ is ergodic by \cite[Example 6.1.5]{Durrett:PTE5:2019}. Hence, all $\theta$-invariant sets satisfy the zero-one law. Below we show that $\{D_\infty=0\}$ is $\theta$-invariant up to a modification of a $\PP_\tau$-null set.

\begin{proof}[Proof of Theorem~\ref{thm:auxiliary-martingale}~(ii)]

We define the set 
\begin{equation}
    \label{eq:calZ=intersections-of-vanishing-set}
    \mathcal Z:=\bigcap_{y\ge1}\{D_\infty^{(y)}=0\}.
\end{equation}
Note that $p_\sigma(y)>0$ for all $y \ge 1$, and by \eqref{eq:mixture-representation-infinite-k}, it follows that $\{D_\infty=0\}=\mathcal{Z}$ modulo a  $\PP_\tau$-null set. It then suffices to show that $\mathcal{Z}$ is a $\theta$-invariant set modulo a $\PP_\tau$-null set. 

Because $\theta$ is $\PP_\tau$-preserving, we further reduce the $\theta$-invariance of $\mathcal{Z}$ to 
\begin{equation}
\label{eq:calZ-is-shift-invariant}
\mathcal{Z} \subset \theta^{-1} \mathcal{Z} ~\text{modulo a $\PP_\tau$-null set.}
\end{equation}

On the event $\{\tau_1=x\}$,
\eqref{eq:sigma-overshoot-x-killed-pmf;2} gives
$Q_x(x+y,v)=\one_{\{v=y\}}$.
Hence, by \eqref{eq:definition-D-k-(y)},
$$
D_{k+1}^{(x+y)}(\tau)
=D_k^{(y)}(\theta\tau),
\quad \text{for all } k\ge0 \text{ and } y\ge1.
$$
Since there are countably many pairs $x,y\in \NN$, letting $k\to\infty$ yields  $D_\infty^{(\tau_1+y)} \xlongequal{\PP_\tau\text{-a.s.}} D_\infty^{(y)}(\theta\tau)$ for all $y\in \NN$.
Therefore,  up to a modification of a $\PP_\tau$-null set, $D_\infty^{(y)}(\theta\tau)=0$  on $\mathcal{Z}$ for all $y\in \NN$. Equivalently,   $\tau\in\theta^{-1}\mathcal{Z}$ for $\PP_\tau$-a.s. $\tau\in\mathcal{Z}$, which is \eqref{eq:calZ-is-shift-invariant}. 
\end{proof}

\subsection{Bounded square integrability}
\label{subsec:bounded-square-integrability}
In this section, we prove Theorem~\ref{thm:auxiliary-martingale}~(iii). We split the intricate proof into several intermediate steps. The key idea is to bound the second moment by a non-negative supermartingale. To find the supermartingale, note that we have two copies of $\sigma$ in the computation of the second moment. Hence, we introduce a joint killed transition operation $\mathbb{M}^{\circledast}$ in \eqref{eq:joint-killed-sub-Markov-operator}, which is comparable to $\MM$ in \eqref{eq:weighed-averages-pmf-subMarkov} for a single $\sigma$. Finally, the crucial and the most technical step is to find a suitable superharmonic function $H$ (see \eqref{eq:superharmonic-majorant-definition}) with respect to $\mathbb{M}^{\circledast}$, which is then used to control the second moment of $D_k$.

\subsubsection{Superharmonic function}
\label{subsubsec:superharmonic-function}
We first introduce the following notation, which naturally arise in the computation of $\EE_\tau[D_k^2]$. Let $\sigma^{(1)}$, $\sigma^{(2)}$ be two i.i.d.\ copies of $\sigma$, independent of $\tau$. For $i\in\{1,2\}$, and
$y,k\in\NN_0$, set 
\begin{equation}
\label{eq:A_k-i;O_k-i;Y_k-i}
\begin{aligned}
A_k^{(i)}
&:=\{\sigma^{(i)}\cap \{\tau_1,\ldots,\tau_k\} =\varnothing\},\\
\overshoot_y^{(i)}
&:=\min\{s\in\sigma^{(i)}:s>y\}-y,
\quad
Y_k^{(i)}:=  \overshoot_{\tau_k}^{(i)}.
\end{aligned}
\end{equation}
Define
\begin{equation}
\label{eq:two-copy-product}
\Upsilon_k:=   \one_{A_k^{(1)} \cap  A_k^{(2 )}}\zd\big(Y_k^{(1)}\big)\zd\big(Y_k^{(2)}\big).
\end{equation}
The independence between $\sigma^{(1)}$ and $\sigma^{(2)}$ automatically gives $D_k^2=\EE [  \Upsilon_k \mid \sF_\tau(k) ]$.

We then introduce a joint operator $\mathbb{M}^{\circledast}:L^0_+(\NN^2) \to L^0_+(\NN^2)$ where
$$
f \in L^0_+(\NN^2) \quad \text{iff} \quad f: \NN^2 \to [0,\infty].
$$ 
For each $x\in \NN_0$, we recall the overshoot probability $Q_x(\cdot,\cdot)$ in  \eqref{eq:sigma-overshoot-x-killed-pmf;2} and its sub-Markov operator $\MM_x$ in \eqref{eq:sub-Markov-operator-M-x}. Define the operator $ \mathbb{M}^{\circledast}: L_+^0(\NN^2) \to L_+^0(\NN^2)$ by
\begin{equation}
     \label{eq:joint-killed-sub-Markov-operator}
     \begin{aligned}
        &  \jointMM :=
\sum_{x\ge1}p_\tau(x)(\MM_x\otimes\MM_x), \\
& \left(\jointMM f \right)(y,z)
:=
\sum_{x\ge1}p_\tau(x)
\sum_{u,v\ge1}
Q_x(y,u)Q_x(z,v)f(u,v), \quad \text{for any } f\in L_+^0(\NN^2).
     \end{aligned}
\end{equation}
Note that by the definition of $Q_x(\cdot,\cdot)$, when either copy of $\sigma$ is killed, the joint process is killed. 
Let $\sigma_0^{(1)}=y$ and $\sigma_0^{(2)}=z$, the construction \eqref{eq:joint-killed-sub-Markov-operator} gives that 
\begin{equation}\label{eq:link_calM_expectation}
\begin{split}
\EE\Big[\one_{ \left\{\tau_1\notin \sigma^{(1)} \cup \sigma^{(2)} \right\}}f\big(Y_1^{(1)},Y_1^{(2)}\big)\Big]=&\sum\limits_{x\geq1}p_\tau(x)\EE\Big[ \one_{ \left\{x \notin \sigma^{(1)} \cup \sigma^{(2)} \right\}} f\big(\overshoot_x^{(1)},\overshoot_x^{(2)}\big)\Big]\\
=&\sum\limits_{x\geq 1}p_\tau(x)\sum\limits_{u,v\geq1}Q_x(y,u)Q_x(z,v)f(u,v) \\
=&(\mathbb{M}^{\circledast} f)(y,z).
\end{split}
\end{equation}
Hence, $\mathbb{M}^{\circledast}$ is the (killed) transition operator for the joint overshoot pair $\left( Y^{(1)}_k, Y^{(2)}_k \right)$. It is also sub-Markov because \eqref{eq:link_calM_expectation}
 obviously implies $\jointMM \one \le \one$ and $\Vert \jointMM f \Vert_\infty \le \Vert f \Vert_\infty$.

Below we introduce the central ingredient to prove Theorem~\ref{thm:auxiliary-martingale}~(iii): an $\mathbb{M}^{\circledast}$-superharmonic function $H(\cdot,\cdot): \NN^2\to\mathbb{R}$. Besides its superharmonicity (see \eqref{eq:H-is-superharmonic}), the function $H$ is also well-bounded (see \eqref{eq:superharmonic-majorant}) such that we can directly control $\EE_\tau[D_k^2]$ by the naturally induced supermartingale. We defer the proof of Theorem \ref{thm:superharmonic-function} to Section \ref{subsubsec:proof_thm_superharmonic} with preliminaries results shown beforehand.  

\begin{theorem}[Superharmonic function]
\label{thm:superharmonic-function}
Assume Condition~\ref{cond:growth-of-renewal-functions} holds with
the concave function $\psi$. For $c_1,c_2>0$, define
\begin{equation}
\label{eq:superharmonic-majorant-definition}
H(y,z)
:=
\zd(y)\zd(z)
+\min\{\zd(y),\zd(z)\}
 \left[
    c_1+c_2\psi\bigl(\max\{\zd(y),\zd(z)\}\bigr)
 \right].
\end{equation}
Then for all large enough $c_2$, $c_1=c_1(c_2)$ and $C=C(c_1,c_2)>0$, $H$ is $\mathbb{M}^{\circledast}$-superharmonic and well-bounded on $\NN^2$, i.e.,
\begin{align}
    &\mathbb{M}^{\circledast} H\le H,
\label{eq:H-is-superharmonic} \\ 
    &\zd(y)\zd(z)\le H(y,z)\le C\zd(y)\zd(z), \quad \text{for all } y,z\in \NN. \label{eq:superharmonic-majorant}
\end{align}
 \end{theorem}

\begin{remark}
\label{rmk:H}
\normalfont

\begin{itemize}\itemsep -2pt
    \item[(i)] In view of \eqref{eq:superharmonic-majorant}, it is natural to expect that the product term $\zd(y)\zd(z)$ appears in the definition of $H$.
On one hand, the potential kernel product $\zd(y)\zd(z)$ is generally not $\jointMM$-superharmonic; see the part~(ii) below. On the other hand, the product should not be too far from being $\jointMM$-superharmonic, because each individual potential kernel $\zd$ is $\MM$-harmonic on $\NN$; see Theorem~\ref{thm:fundamental-solution}.
Hence, motivated by the identity 
$$
\zd(y) \zd (z) = \min \{  \zd(y), \zd (z)\} \max \{  \zd(y), \zd (z)\}
$$
we intentionally create a  defective term  $\min \{  \zd(y), \zd (z)\} \psi( \max \{  \zd(y), \zd (z)\})$ with $\psi$ sub-linear and concave. The strategy is to force the $\jointMM$-superharmonicity \eqref{eq:H-is-superharmonic} by taking $c_1, c_2$ large enough; 
see Propositions~\ref{lem:deficit-V-upper-bound}--\ref{lem:deficit-Psi-lower-bound} in Section~\ref{subsubsec:proof_thm_superharmonic}.
    \item[(ii)] In general, the product $V(y,z):=\zd(y)\zd(z)$ is  not $\jointMM$-superharmonic along the diagonal $\{(m,m):m\in \NN\}$.   To see it, write
$W_m:=(\MM_{\tau_1}\zd)(m)$. The definition \eqref{eq:joint-killed-sub-Markov-operator} of
$\jointMM$ and the $\MM$-harmonicity \eqref{eq:fundamental-solution-property} of $\zd$ give
$$
(\jointMM V)(m,m)=\EE_\tau ( W_m^2 ) 
\quad \text{and} \quad 
\EE_\tau[W_m]=\zd(m).
$$
By \eqref{eq:operator-reciprocity;2}, $W_m=0$ on $\{\tau_1=m\}$.
Consequently, the Cauchy--Schwarz inequality yields
\begin{align*}
    V(m,m) = [\zd(m)]^2 = & \left(\EE_\tau[W_m\one_{\{\tau_1\ne m\}}]\right)^2 \\
    \le & [1-p_\tau(m)]\EE_\tau[W_m^2]<\EE_\tau (W_m^2 ) \\
    =& (\jointMM V)(m,m), \quad \text{for all } m \in \NN.
\end{align*}
\end{itemize}

\end{remark}

\subsubsection{Proof of Theorem~\ref{thm:auxiliary-martingale}~(iii)}

Theorem \ref{thm:auxiliary-martingale}~(iii)  is now an immediate consequence of Theorem \ref{thm:superharmonic-function}.

\begin{proof}[Proof of Theorem~\ref{thm:auxiliary-martingale}~(iii)]
 Let us extend the domain of $H$ to $\NN^2_0$ by setting $H(0,\cdot)=H(\cdot,0)=0$. We claim that 
 $$
  \left( \EE\left[ \one_{A_k^{(1)}\cap A_k^{(2)}}  H\left( Y_k^{(1)},Y_k^{(2)}\right)  \, \middle| \, \sF_\tau(k) \right] \right)_{k\in \NN_0} \text{ is a supermartingale}. 
 $$
Indeed,  by the definition of $\mathbb{M}^{\circledast}$ in \eqref{eq:joint-killed-sub-Markov-operator} and its expectation representation \eqref{eq:link_calM_expectation} and the superharmonicity \eqref{eq:H-is-superharmonic}, a similar computation as \eqref{eq:proof_D_k_martingale;1}--\eqref{eq:proof_D_k_martingale;3} yields, for each $k\in \NN_0$, 
\[
\begin{aligned}
\EE\!\left[ \one_{A_{k+1}^{(1)}\cap A_{k+1}^{(2)}}
  H \left(Y_{k+1}^{(1)}, Y_{k+1}^{(2)} \right)
 \, \middle | \, \sF_\tau(k) \right]&=\EE\!\left[\one_{A_k^{(1)}\cap A_k^{(2)}}  
  (\mathbb{M}^{\circledast} H) \left(Y_k^{(1)},Y_k^{(2)} \right)
 \, \middle | \, \sF_\tau(k) \right] \\
&\le 
\EE\!\left[ \one_{A_k^{(1)}\cap A_k^{(2)}} 
  H \left(Y_k^{(1)},Y_k^{(2)} \right)
 \, \middle | \, \sF_\tau(k) \right]. 
\end{aligned}
\]
Hence, we conclude \eqref{eq:D-k-bounded-second-moments} by
\begin{align*} 
 \sup_{k\ge 0} \EE_\tau \left [D_k^2 \right] 
 =   \sup_{k\ge 0} \EE [  \Upsilon_k ] 
 \leq &  \sup_{k\ge 0}
    \EE \left[ \one_{A_k^{(1)}\cap A_k^{(2)}} 
  H \left(Y_k^{(1)},Y_k^{(2)} \right)
   \right] \\
   = &  \EE \left[ \one_{A_0^{(1)}\cap A_0^{(2)}} 
  H \left(Y_{0}^{(1)},Y_{0}^{(2)} \right)
   \right]\\ 
   = & \EE  \left[   
  H \left( \sigma^{(1)}_1, \sigma^{(2)}_1 \right)
   \right]  \leq  C\bigl(\EE[\zd(\sigma_1)]\bigr)^2 < \infty.
\end{align*}
Above we  use \eqref{eq:superharmonic-majorant} in the first line, the supermartingale property in the second line, and \eqref{eq:superharmonic-majorant} again and Proposition \ref{prop:first_second_moments} in the last line.
\end{proof}

\subsubsection{Proof of Theorem~\ref{thm:superharmonic-function}}\label{subsubsec:proof_thm_superharmonic}

\paragraph{Well-boundedness.}
The proof of well-boundedness is immediate. 
\begin{proof}[Proof of \eqref{eq:superharmonic-majorant} in Theorem~\ref{thm:superharmonic-function}]
    Due to the positivity in  Lemma~\ref{lem:potential-kernel-strict-positive} and the unboundedness in  \eqref{eq:shift-potential-growth} , we have 
$$
\delta:= \inf_{ (y,z)\in \NN^2 } b(y,z) =   \inf_{ (y,z)\in \NN^2 } \max\{ \zd(y), \zd(z) \} \in (0,\infty).
$$
Note that $\sup_{x\ge \delta} \psi(x)/x <\infty$ because $\psi(x)=o(x)$. Hence,  \eqref{eq:superharmonic-majorant} is proved by
\begin{align*}
 1 \le   \frac{H(y,z)}{\zd(y)\zd(z)}\le &   1 + \frac{c_1}{b(y,z)} + c_2 \frac{\psi[b(y,z)]}{b(y,z)} \\
\le & 1+ \frac{c_1}{\delta} + c_2\sup_{x\geq \delta}\frac{\psi(x)}{x} <\infty, \quad \text{for all } y,z \in \NN.
\end{align*}
\end{proof}

\paragraph{Superharmonicity.}
It remains to select suitable $c_1>0$ and $c_2>0$ and establish the $\jointMM$-superharmonicity of $H$.  To this end, recall first the definition of $\overshoot_y^{(i)}$ and $Y_k^{(i)}$ for $i\in\{1,2\}$ from \eqref{eq:A_k-i;O_k-i;Y_k-i}. Without loss of generality, let $$ Y^{(1)}_0=\overshoot^{(1)}_0 = \sigma^{(1)}_0=y \in \NN  \quad \text{and} \quad Y^{(2)}_0= \overshoot^{(2)}_0= \sigma^{(2)}_0=z \in \NN, $$
so that  the initial potential values of the two copies $\sigma^{(1)}$ and $\sigma^{(2)}$ are $\zd(y)$ and $\zd(z)$ respectively. To compare the initial potential values, we set
\begin{equation}
\label{eq:indices-i-min-i-max}
i_\mathrm{min} :=  \operatorname{arg\, min}_{i=1,2}  \zd\big(Y^{(i)}_0\big) \quad 
\text{and} \quad 
i_\mathrm{max} :=  \operatorname{arg\, max}_{i=1,2}  \zd\big(Y^{(i)}_0\big).
\end{equation}
We break the tie by setting $i_\mathrm{min}=1$ and $i_\mathrm{max}=2$. For notational brevity, we further write 
  \begin{equation}
        \label{eq:superharmonic-new-notations-a-b}
        \begin{aligned}
a=a(y,z)&:=\min\{\zd(y),\zd(z)\}=\zd\big(Y^{(i_\mathrm{min})}_0\big),\\
b=b(y,z)&:=\max\{\zd(y),\zd(z)\}=\zd\big(Y^{(i_\mathrm{max})}_0\big). 
\end{aligned}
    \end{equation}    
The proof for \eqref{eq:H-is-superharmonic} largely relies on the comparison between  $\Psi  - \mathbb{M}^{\circledast}\Psi$ and 
$\mathbb{M}^{\circledast}V - V$, where 
\begin{equation}
 \label{eq:function-V-and-Psi}
V(y,z) := \zd(y) \zd(z) 
  \text{ and }   
\Psi(y,z) := a(y,z) \psi[b(y,z) ], \quad \text{for all } y,z\in \NN.
\end{equation} 
Below we establish an upper bound for $|\mathbb{M}^{\circledast}V - V|$ (see Proposition~\ref{lem:deficit-V-upper-bound}) and a lower bound for $\Psi  - \mathbb{M}^{\circledast}\Psi$ (see Proposition~\ref{lem:deficit-Psi-lower-bound}). Due to the tedious technicalities, we defer their proofs and related discussions to Section~\ref{subsec:V-Psi-bounds}.

\begin{proposition}[Upper bound]
\label{lem:deficit-V-upper-bound} 
Set $m=y \vee z$ for any $y,z\in \NN$. Then there exist $m_0\in \NN$ and $C=C(m_0)>0$ such that  
\begin{equation}
\left|(\mathbb{M}^{\circledast} V - V)(y,z) \right| \le C \frac{  m^{-\alpha} L_\tau(m)  }{ [L_\tau (m) L_\sigma(m)]^2 }, \quad \text{for all } m\ge m_0. 
\label{eq:deficit-V-upper-bound}
\end{equation}
\end{proposition}

To derive a lower bound for $\Psi  - \mathbb{M}^{\circledast}\Psi$, we will analyze a racing between $\sigma^{(i_{\mathrm{min}})}$ and $\sigma^{(i_{\mathrm{max}})}$. Let $X$ be a random variable such that it has law $p_\tau$ and it is independent of $\sigma^{(1)}$ and $\sigma^{(2)}$, then we set 
\begin{equation}
\label{eq:superharmonic-new-notations-A-B}
\begin{aligned}
A&:=\one_{\{X\notin\sigma^{(i_{\mathrm{min}})}\}}
\zd\bigl(\overshoot_X^{(i_{\mathrm{min}})}\bigr)
\quad\text{and}\quad
B:=\one_{\{X\notin\sigma^{(i_{\mathrm{max}})}\}}
\zd\bigl(\overshoot_X^{(i_{\mathrm{max}})}\bigr).
\end{aligned}
\end{equation}

\begin{lemma}\label{lem:EA=a_EB=b}
Let $a,b$ be given by \eqref{eq:superharmonic-new-notations-a-b}. Then, for $\sigma_0^{(1)}=y\in \NN$ and $\sigma_0^{(2)}=z\in \NN$,
\begin{equation}\label{eq:EA=a_EB=b}
\EE[A]=a\quad\text{and}\quad\EE[B]=b.
\end{equation}
\end{lemma}
\begin{proof}
Without loss of generality, we assume that $\zd(y)\leq\zd(z)$ so that $i_{\mathrm{min}}=1$. Hence, using the killed kernel $Q_x(y,v)$ in \eqref{eq:sigma-overshoot-x-killed-pmf;2} and the harmonicity of $\zd$, it follows that 
\begin{equation*}
\begin{split}
\EE[A]=\sum\limits_{x\geq1}p_\tau(x)\EE\Big[\one_{\{x\notin\sigma^{(1)}\}}\zd\big(O_x^{(1)}\big)\Big]= &\sum\limits_{x\geq1}p_\tau(x)\sum\limits_{v\geq1}Q_x(y,v)\zd (v)\\
=&(\MM\zd)(y)=\zd(y)=a.
\end{split}
\end{equation*}
The proof of $\EE[B]=b$ is similar. 
\end{proof}

\begin{proposition}[Lower bound]
\label{lem:deficit-Psi-lower-bound}   
Under the assumption \eqref{def:psi},  we have that for any $y,z\in \NN$,
\begin{equation}
(  \Psi - \mathbb{M}^{\circledast} \Psi ) (y,z)
\geq 
-\psi'_+(b)[\mathbb{M}^{\circledast} V - V](y,z)
+\EE\bigl[\Lambda(B)(A-B)_+\bigr].
\label{eq:superharmonic-proof-deficit-lower}
\end{equation}
Moreover, under Condition~\ref{cond:growth-of-renewal-functions}, there exist $m_0\in \NN$ and a constant $c=c(m_0)>0$  such that 
\begin{equation}
\EE\bigl[\Lambda(B)(A-B)_+\bigr]
\geq   c\frac{ m^{-\alpha}}{L_\sigma(m)}
\Lambda\bigl( U_\rho(m)\bigr), \quad \text{for all } m:=y\vee z\ge m_0. 
\label{eq:superharmonic-proof-switching-bound}
\end{equation}
\end{proposition}

\begin{proof}[Proof of \eqref{eq:H-is-superharmonic} in Theorem~\ref{thm:superharmonic-function}]
 We begin by deriving a closed formula for $H-\mathbb{M}^{\circledast} H$.
Choosing $\sigma_0^{(1)}=y\in \NN$ and $\sigma_0^{(2)}=z\in \NN$, we then plug  \eqref{eq:superharmonic-new-notations-a-b} and \eqref{eq:function-V-and-Psi} into \eqref{eq:superharmonic-majorant-definition} to get 
$$
(H-\mathbb{M}^{\circledast} H)(y,z)=  (V-\mathbb{M}^{\circledast} V)(y,z)+c_1(a-\mathbb{M}^{\circledast} a)(y,z)+c_2(\Psi-\mathbb{M}^{\circledast}\Psi)(y,z).
$$
Since $Q_x(y,\cdot)$ and $Q_x(z,\cdot)$ are killed kernels, 
\eqref{eq:joint-killed-sub-Markov-operator}  gives that  
$$
(\mathbb{M}^{\circledast} a)(y,z) =\sum\limits_{x\geq1}p_\tau(x)\sum\limits_{u,v\geq1}Q_x(y,u)Q_x(z,v)a(u,v)=\EE[\min\{A, B\}].
$$
Together with the observation $a-\EE[\min\{A,B\}]=\EE[(A-B)_+]$, it follows that 
\begin{equation}
\label{eq:superharmonicity-deficit-decomposition}
(H-\mathbb{M}^{\circledast} H)(y,z)
=-(\mathbb{M}^{\circledast} V-V)(y,z)
+c_1\EE[(A-B)_+]
+c_2(\Psi-\mathbb{M}^{\circledast}\Psi)(y,z).
\end{equation}
Below we consider the cases of large and small $m:=\max\{y,z\}$ separately.

\textit{Case of large $m$}. By
\eqref{eq:local_limit_rho} and
\eqref{eq:growth-condition-of-renewal-functions}, we have
$$
\frac{1}{L_\tau(m)L_\sigma(m)}
\le C \Lambda(U_\rho(m)), \quad \text{for all sufficiently large } m\in \NN.
$$
Hence, by \eqref{eq:deficit-V-upper-bound} and \eqref{eq:superharmonic-proof-switching-bound}, there exist $K\ge1$ and $m_0\ge2$ such that
\begin{equation}
\label{eq:product-deficit-switching-comparison}
|(\mathbb{M}^{\circledast} V-V)(y,z)|
\le K \EE[\Lambda(B)(A-B)_+],
\quad \text{for all }m\ge m_0.
\end{equation}
By increasing $m_0$, we claim and prove later that 
\begin{equation}
\label{eq:bound_Psi-MPsi}
\begin{aligned}
(\Psi-\mathbb{M}^{\circledast}\Psi)(y,z) 
&\ge
\EE[\Lambda(B)(A-B)_+]
-\psi'_+(b)|(\mathbb{M}^{\circledast} V-V)(y,z)| \\
& \ge \tfrac12\EE[\Lambda(B)(A-B)_+], \quad \text{for all } m \ge m_0.
\end{aligned}
\end{equation}
Take $c_2 > 2K$ and any $c_1 > 0$ in \eqref{eq:superharmonicity-deficit-decomposition}.  Then, for all $m\ge m_0$, \eqref{eq:H-is-superharmonic}  holds because  
$$
\begin{aligned}
(H-\mathbb{M}^{\circledast} H)(y,z)\geq&
-K\EE[\Lambda(B)(A-B)_+]
+c_1\EE[(A-B)_+] 
+\frac{c_2}{2}\EE[\Lambda(B)(A-B)_+] \\
\geq & c_1\EE[(A-B)_+] \ge 0.
\end{aligned}
$$

It remains to prove \eqref{eq:bound_Psi-MPsi}. Recall that the concave function $\psi$ in \eqref{def:psi} has a sub-linear growth, and hence $\lim_{x\to\infty}\psi'_+(x)=0$.  As $m\to\infty$, the asymptotic \eqref{eq:shift-potential-growth} further implies 
  $$
  b = \max\{\zd(y), \zd(z) \} =\zd(m) \sim U_\rho(m)\to\infty \implies 
   \psi'_+(b) \to 0.
  $$
  Hence, with $K>0$ fixed, we can enlarge $m_0$ such that 
  $K \psi'_+(b)\in[0,\frac12]$ for all $m\ge m_0$. As an immediate consequence,   \eqref{eq:bound_Psi-MPsi}   follows from 
  \eqref{eq:superharmonic-proof-deficit-lower} and \eqref{eq:product-deficit-switching-comparison}.

\textit{Case of small $m$}. For any $y,z$ such that $m=\max\{y,z\} \leq m_0$, 
 on the event that $\sigma^{(i_{\mathrm{min}})}$ overshoots $X$ while $\sigma^{(i_{\mathrm{max}})}$ hits $X$, we have $A>0$ and $B=0$. Therefore we note that 
\begin{equation*}
\begin{split}
\EE[(A-B)_+] \geq &\EE \left[  (A-B)_+ \one_{ \left\{\overshoot^{i_{\operatorname{min}}}_X=1, 
X\notin\sigma^{(i_{\operatorname{min}})},
X\in\sigma^{(i_{\operatorname{max}})} \right\}  } \right]
  \\
=&  \EE \left[ \zd\bigl(\overshoot_X^{(i_{\mathrm{min}})}\bigr)\one_{ \left\{\overshoot^{i_{\operatorname{min}}}_X=1, 
X\notin\sigma^{(i_{\operatorname{min}})},
X\in\sigma^{(i_{\operatorname{max}})} \right\}  }\right] \\
= & \zd(1)\PP\left[ \overshoot^{i_{\min}}_X=1, X\notin\sigma^{(i_{\min})}, X\in\sigma^{(i_{\max})} \right]>0 
\end{split}
\end{equation*}
because $\zd(1)>0$ by Lemma~\ref{lem:potential-kernel-strict-positive}. Let us keep the same $c_2\geq 2K$ and increase $c_1>0$ such that 
\[
c_1\min_{\substack{y,z\in\NN\\ m<m_0}}\EE[(A-B)_+]\ge
\max_{\substack{y,z\in\NN\\ m<m_0}}
\bigl\{
 (\mathbb{M}^{\circledast} V-V)(y,z)
-c_2(\Psi-\mathbb{M}^{\circledast}\Psi)(y,z)
\bigr\};
\]
hence, \eqref{eq:superharmonicity-deficit-decomposition} is positive and we get  \eqref{eq:H-is-superharmonic}  for all $m<m_0$.
\end{proof}

\subsubsection{Proofs of Propositions~\ref{lem:deficit-V-upper-bound} and \ref{lem:deficit-Psi-lower-bound}}\label{subsec:V-Psi-bounds}

\paragraph{Upper bound.}

\begin{proof}[Proof for Proposition \ref{lem:deficit-V-upper-bound}]
Without loss of generality, we assume that $m=z\geq y$.
By \eqref{eq:joint-killed-sub-Markov-operator}, \eqref{eq:weighed-averages-pmf-subMarkov} and \eqref{eq:fundamental-solution-property}, we have that
\begin{equation}\label{eq:decompostition-deficit-of-V}
\begin{split}
& (\mathbb{M}^{\circledast} V-V)(y,z)\\
=&\EE_X\big[(\MM_X\zd)(y)(\MM_X\zd)(z)\big]-(\MM\zd)(y)(\MM\zd)(z)\\
=&\operatorname{Cov}\big((\MM_X\zd)(y),(\MM_X\zd)(z)\big)\\
=&\Bigg( \sum_{1\le x \le m/2} + \sum_{m /2 < x < 2m} + \sum_{ x \ge 2m}  \Bigg) p_\tau(x)\big[ (\MM_x \zd )(y) - \zd(m)   \big]  \big[ (\MM_x \zd )(m) - \zd(m)   \big]  \\
=& : S_1(y,m)+ S_2(y,m) + S_3(y,m).  
\end{split}
\end{equation}
To prove  \eqref{eq:deficit-V-upper-bound}, 
it suffices to bound each $S_i(y,m)$ for $i=1,2,3$ as \eqref{eq:deficit-V-upper-bound}. In the following, we fix a small exponent $\delta>0$ satisfying 
$$
0 < \delta < \min \left\{ \frac{1}{2}, \frac{1-\alpha}{2}, \frac{\alpha}{3}  \right\}.
$$

For the first term $S_1(y,m)$, it is a sum over $1\le x \le m/2$. We claim that for any fixed $\delta\in(0,\frac12)$, there exists a constant $C_1=C_1(\delta,m_0)$ such that for all $m\ge m_0$, 
\begin{align}
& p_\tau (x) \le C_1 L_\tau(m)m^\delta x^{-1-\alpha-\delta}, 
\label{eq:small-range-x;bound-of-p-tau(x)} \\ 
&  |  (\MM_x \zd )(m) - \zd(m)  | \le \frac{C_1}{L_\tau(m) L_\sigma(m)} \frac{x}{m},
\label{eq:small-range-x;bound-of-Mxd(m)-minus-d(m)} \\
& |  (\MM_x \zd )(y) - \zd(m)  | \le \frac{ C_1 }{ L_\tau(m) L_\sigma(m) } \left(  \frac{m}{1+|y-x|} \right)^\delta. 
\label{eq:small-range-x;bound-of-Mxd(y)-minus-d(m)} 
\end{align}
Immediately \eqref{eq:small-range-x;bound-of-p-tau(x)} follows from Potter's bound.  By \eqref{eq:operator-reciprocity;2}, we proceed to note  that,
$$
|  (\MM_x \zd )(y) - \zd(m)  | \le
\begin{cases}
 |\zd(y-x) - \zd(m)|,  & x < y, \\
 \zd (m), & x=y, \\
 |\zh(x-y) - \zh(m)| + |\zh(m) - \zd(m)|, & x>y,
\end{cases}
\quad \text{for all } y\le m.
$$
Taking $y=m$, it suffices to combine  \eqref{eq:shift-potential-local} and $x\leq m/2 <m$  to derive  \eqref{eq:small-range-x;bound-of-Mxd(m)-minus-d(m)}, i.e., 
$$
|  (\MM_x \zd )(m) - \zd(m)  | = |  \zd(m-x) - \zd(m)  | \le 
 \frac{C_1}{L_\tau(m) L_\sigma(m)} \frac{x}{m}.
$$
To get \eqref{eq:small-range-x;bound-of-Mxd(y)-minus-d(m)}, note that $|x-y|\leq m$ and hence: (i) if $x<y$, we directly apply \eqref{eq:shift-potential-regularity-near} to bound $|\zd(y-x) - \zd(m)|$; (ii) if $x=y$, we apply \eqref{eq:shift-potential-growth} and \eqref{eq:critical-recurrent-annealed-tail} and Karamata's theorem to bound $\zd(m)$; (iii) and if  $x>y$, we apply \eqref{eq:shift-potential-regularity-near} to bound $|\zh(x-y)-\zh(m)|$ and \eqref{eq:shift-potential-comparison} to bound $|\zh(m)-\zd(m)|$.
Thus, in view of  \eqref{eq:small-range-x;bound-of-p-tau(x)}--\eqref{eq:small-range-x;bound-of-Mxd(y)-minus-d(m)}, $| S_1(y,m)|$ is bounded as \eqref{eq:deficit-V-upper-bound}, i.e.,  
\begin{align*}
    \left| S_1(y,m) \right| \leq & \frac{C_2 L_\tau(m) m^{2\delta-1} }{[L_\tau(m) L_\sigma(m)]^2}  \sum_{1\leq x \leq m/2} x^{-\alpha-\delta}(1+|y-x|)^{-\delta}  \\
    \leq &\frac{C_3 L_\tau(m) m^{2\delta-1} }{[L_\tau(m) L_\sigma(m)]^2}\sum\limits_{1\leq x\leq m/2} \left[x^{-\alpha-2\delta}+(1+|y-x|)^{-\alpha-2\delta} \right]\\
    \leq &  \frac{C_4 L_\tau(m) m^{2\delta-1} }{[L_\tau(m) L_\sigma(m)]^2}  \sum_{1\leq x \leq m} x^{-\alpha-2\delta}
    \leq  C_5 \frac{ m^{-\alpha} L_\tau(m) }{ [L_\tau(m) L_\sigma(m)]^2 }.
\end{align*}

For the second term $S_2(y,m)$, it is a sum over $m/2<x<2m$. Enlarging the $m_0$ above if necessary, then there exists a constant $C_6=C_6(m_0)$ such that 
$$
p_\tau(x) \leq C_6 m^{-1-\alpha} L_\tau(m), \quad\text{for all }\frac{m}{2}< x < 2m \text{ and } m \ge m_0.
$$
Under the restriction $m/2<x<2m$ and $w\in\{y,m\}$, we have
$|x-w|\le 2m$. Hence, by
\eqref{eq:operator-reciprocity;2},
\eqref{eq:shift-potential-regularity-near} and
\eqref{eq:shift-potential-comparison},
\[
    |(\MM_x\zd)(w)-\zd(m)|
    \le
    \frac{C_7}{L_\tau(m)L_\sigma(m)}
    \left(\frac{m}{1+|x-w|}\right)^\delta.
\]
Since each value of $|x-w|$ occurs at most twice, we obtain
\[
    \sum_{m/2<x<2m}|(\MM_x\zd)(w)-\zd(m)|^2
    \le
    \frac{C_8}{[L_\tau(m)L_\sigma(m)]^2}
    \sum_{j=1}^{2m}
    \left(\frac mj\right)^{2\delta}
    \le
    \frac{C_9 m}{[L_\tau(m)L_\sigma(m)]^2}.
\]
The last inequality is due to the observation 
$$
 2\delta<1  \implies \frac{1}{m} \sum_{j=1}^{2m}
    \left(\frac mj\right)^{2\delta} \le \int_0^2 t^{-2\delta} \, \dd t = \frac{2^{1-2\delta}}{1-2\delta}.
$$
We therefore apply the Cauchy--Schwarz inequality
to bound $|S_2(y,m)|$ as
\eqref{eq:deficit-V-upper-bound}, i.e., 
\begin{align*}
      & \left| S_2(y,m) \right|  
    \leq  C_6 m^{-1-\alpha} L_\tau(m) \\ 
    & \phantom{blank} \cdot \left[  \sum_{m/2<x<2m}  |  (\MM_x \zd )(y) - \zd(m) \big|^2  \right]^{1/2}  \cdot  \left[  \sum_{m/2<x<2m}  |  (\MM_x \zd )(m) - \zd(m)  |^2  \right]^{1/2}  \\
    &  \phantom{\left| S_2(y,m) \right| } 
    \leq    C_6 m^{-1-\alpha} L_\tau(m)
     \cdot \frac{C_9 m}{[L_\tau(m)L_\sigma(m)]^2} = \frac{C_{10} m^{-\alpha} L_\tau(m)}{[L_\tau(m)L_\sigma(m)]^2}.
\end{align*}

For the last term $S_3(y,m)$, it is a sum over $x\geq 2m$.  Potter's bound first yields that  
\begin{equation}
\label{eq:large-range-x;bound-of-p-tau(x)}
p_\tau(x) \leq C_{11} L_\tau(m) m^{-\delta} x^{-1-\alpha+\delta}, \quad \text{for all } x\ge m \ge 1.
\end{equation}
Next, for all $m\ge m_0$ and $w\in \{y,m\}$, combining \eqref{eq:operator-reciprocity;2}, \eqref{eq:shift-potential-regularity-far}, \eqref{eq:shift-potential-growth} and \eqref{eq:critical-recurrent-annealed-tail} gives
 \begin{align*}
      | (\MM_x \zd)(w) - \zd(m)   | 
 \leq & 
     |\zh(x-w) - \zh(m)| + |\zh(m) - \zd(m)|\leq\frac{C_{12}}{L_\tau(m) L_\sigma(m)} \left( \frac{x}{m} \right)^\delta.
 \end{align*}
Since  $3\delta<\alpha$, we bound $| S_3(y,m)|$ as \eqref{eq:deficit-V-upper-bound} by
$$
|S_3(y,m)| \leq   \frac{C_{13} L_\tau(m) m^{-3\delta}}{[L_\tau(m) L_\sigma(m)]^2} \sum_{x\ge 2m} x^{-1-\alpha+3\delta} 
\leq  \frac{C_{14} L_\tau(m) m^{-\alpha}}{[L_\tau(m) L_\sigma(m)]^2} .
$$
 
\end{proof}

\begin{remark}[Diagonal tightness]
    \label{rmk:deficit-upper-bound-is-diagonal-tight}
    \normalfont
The magnitude of the bound \eqref{eq:deficit-V-upper-bound} can not be improved because of its tightness along the diagonal $y=z=m\to\infty$. 
For brevity, let $W_m=(\MM_{\tau_1}\zd)(m)$, then 
$$
(\mathbb M^{\circledast}V-V)(m,m)
=\EE_\tau[W_m^2]-(\EE_\tau W_m)^2
=\operatorname{Var}_\tau(W_m)
\quad \text{and} \quad
\EE_\tau W_m=\zd(m).
$$
On the event $E_m:=\{\lceil m/2\rceil\le \tau_1 \le\lfloor 3m/4\rfloor\}$, we note that  
$W_m=\zd(m-\tau_1)$ by \eqref{eq:operator-reciprocity;2}. Since $\zd$ is eventually increasing,
$W_m\le\zd(\lfloor m/2\rfloor)$ for all sufficiently large $m$. As $m\to \infty$,  we combine the above with \eqref{eq:renewal-pmf} and \eqref{eq:shift-potential-separation} to see the diagonal tightness, i.e.,  
\begin{align*}
 \operatorname{Var}_\tau(W_m)
\ge & 
\PP_\tau(E_m)
\left[\zd(m)-\zd(\lfloor m/2\rfloor)\right]^2 \\
\ge & \delta_1 m^{-\alpha}L_\tau(m) \cdot  \left( \frac{\delta_2}   {L_\tau(m)L_\sigma(m)} \right)^2 \ge  \delta_3 \frac{  m^{-\alpha} L_\tau(m)  }{ [L_\tau (m) L_\sigma(m)]^2 }.  
\end{align*}
\end{remark}

\paragraph{Lower bound.}
We now prove the lower bound in Proposition \ref{lem:deficit-Psi-lower-bound}. Recall the concave function $\psi$ from \eqref{def:psi}, and its right-derivative $\psi'_+$ and Legendre transform $\Lambda$ from \eqref{eq:two-built-up-functions-from-psi}. We first show a simple but effective inequality involving $\psi$ and $\Lambda$.

%The lemma below highlight a simple but effective use of concavity in the proof of Proposition~\ref{lem:deficit-Psi-lower-bound}.

\begin{lemma}[A simple concavity bound] 
\label{lem:ui-concavity-bound}
Let $\psi, \psi'_+,\Lambda$ be as above. Then for all $(u,v) \in \reals^2_+$,
\begin{equation}
\label{eq:ui-pointwise-concavity-bound}
\min\{u,v\}\psi(\max\{u,v\})
\le u\psi(v)-\Lambda(v)(u-v)_+.
\end{equation}
\end{lemma}

\begin{proof}
If $u\le v$ or $v=0$, 
then \eqref{eq:ui-pointwise-concavity-bound} holds as an equality.
If $u>v>0$, then the concavity of $\psi$ implies
\[
\psi(u)\le\psi(v)+\psi'_+(v)(u-v).
\]
Hence, \eqref{eq:ui-pointwise-concavity-bound} follows by
\begin{align*}
\min\{u,v\}\psi(\max\{u,v\})
=  v\psi(u)\le & v\psi(v)+v\psi'_+(v)(u-v)\\
= & u\psi(v)
 -\bigl[\psi(v)-v\psi'_+(v)\bigr](u-v)\\
= & u\psi(v)-\Lambda(v)(u-v).
\end{align*}
\end{proof}

\begin{proof}[Proof of \eqref{eq:superharmonic-proof-deficit-lower} in Proposition~\ref{lem:deficit-Psi-lower-bound}]
We prove it  by tedious manipulations. Recall the definitions of $a(y,z), b(y,z)$ from \eqref{eq:superharmonic-new-notations-a-b} and $A,B$ from \eqref{eq:superharmonic-new-notations-A-B} and the random variable $X\eid \tau_1$.
Then it follows that 
$$
V(y,z) = \zd(y) \zd(z) \implies (\mathbb{M}^{\circledast} V)(y,z)=\EE[AB] 
$$
and that $\Psi(y,z) = \min\{ \zd(y), \zd(z)\} \psi( \max\{ \zd(y), \zd(z)\} )$ implies 
\begin{align*}
     (\mathbb{M}^{\circledast}\Psi)(y,z)  = & \sum_{x\geq1}p_\tau(x)
\sum_{u,v\geq1}Q_x(y,u)Q_x(z,v)\Psi(u,v)  \\
= &  \sum_{x\geq1}p_\tau(x) \EE\left[  \one_{ \left\{ x \notin \sigma^{(i_\mathrm{min})} \cup \sigma^{(i_\mathrm{max})}  \right\} }\Psi \left( \overshoot^{(i_\mathrm{min})}_x, \overshoot^{(i_\mathrm{max})}_x\right) \, \middle| \, X=x \right]   \\
= & \sum_{x\ge 1} p_\tau(x) \EE\left[  \one_{ \left\{ x \notin \sigma^{(i_\mathrm{min})} \cup \sigma^{(i_\mathrm{max})}  \right\} }
\min\{ A,B\} \psi( \max\{ A,B\} )
\, \middle| \, X=x \right] \\
= & \EE[\min\{A,B\}\psi(\max\{A,B\})].
\end{align*}
Consequently, applying Lemma~\ref{lem:ui-concavity-bound} to the pair $(A,B)$ gives \eqref{eq:superharmonic-proof-deficit-lower}, i.e., 
\begin{align*}
(\mathbb{M}^{\circledast}\Psi)(y,z)
\le & \EE[A\psi(B)]
-\EE[\Lambda(B)(A-B)_+] \\
\le  & \EE\big[A\big(\psi(b) + \psi'_+(b)(B-b)\big) \big]
-\EE[\Lambda(B)(A-B)_+]\\
= &a\psi(b)+\psi'_+(b)(\mathbb{M}^{\circledast} V)(y,z)- \psi'_+(b)ab-\EE[\Lambda(B)(A-B)_+]\\
=&\Psi(y,z)+\psi'_+(b)\big[(\mathbb{M}^{\circledast} V-V)(y,z)\big]-\EE[\Lambda(B)(A-B)_+],
\end{align*}
where we applied the concavity of $\psi$ in the second line and \eqref{eq:EA=a_EB=b} in the third line.
\end{proof}

\begin{proof}[Proof of \eqref{eq:superharmonic-proof-switching-bound} in Proposition~\ref{lem:deficit-Psi-lower-bound}]
The key is to show $(A-B)_+$ is large enough on a suitable event, which happens intuitively if $\sigma^{(i_{\operatorname{min}}) }$ overshoots higher while $\sigma^{(i_{\operatorname{max}})}$ overshoots lower.  To this end,   we define an event $E_m$ for each $m\in \NN$ 
  \begin{equation*}
          E_m := \left\{  2m \le X \le 3m, X\notin\sigma^{(i_{\max})} \cup \sigma^{(i_{\min})}, \overshoot_X^{(i_{\mathrm{max}})} \in I_m^{\mathrm{low}},    \overshoot_X^{(i_{\mathrm{min}})} \in I_m^{\mathrm{high}}\right\}
\end{equation*}
where $I_m^{\mathrm{low}}:=[m,2m]\cap\NN$ and $I_m^{\mathrm{high}}:=[4m,8m]\cap\NN$.
Since $X$ and $\sigma^{(i_{\operatorname{min}}) }$ and  $\sigma^{(i_{\operatorname{max}})}$ are all independent,   Lemma~\ref{lem:overshoot-probab-uniform-lower-bound} therefore gives that   
\begin{align*}
    \PP(E_m\mid X=x)= & \PP\left(x\notin\sigma^{(i_{\max})},\overshoot_x^{(i_{\max})}\in I_m^{\mathrm{low}}\right)\PP\left(x\notin\sigma^{(i_{\min})},\overshoot_x^{(i_{\min})}\in I_m^{\mathrm{high}}\right) \\
    \geq &  \delta_1>0, \quad \text{for all } 2m \le x \le 3m \text{ and } m \ge m_0.
\end{align*}
Consequently, 
\begin{equation}
    \label{eq:superharmonic-proof-switching-bound;intermediate;1}
    \PP(E_m) \geq \delta_1 \PP( 2m \le X \le 3m ) \ge \delta_2 m^{-\alpha} L_\tau(m), \quad \text{for all } m \ge m_0.
\end{equation}

On the event $E_m$, we note that $A=\zd\left(\overshoot_X^{(i_{\min})} \right)$ and $B=\zd \left(\overshoot_X^{(i_{\max})} \right)$. Hence, by \eqref{eq:shift-potential-separation}, we can further enlarge $m_0$ such that \begin{equation}
    \label{eq:superharmonic-proof-switching-bound;intermediate;2}
      A-B\geq\min_{\substack{\ell\in[4m,8m] \\ n\in[m,2m]}}\{\zd(\ell)-\zd(n)\}\geq\frac{\delta_3}{L_\tau(m)L_\sigma(m)}, \quad \text{for all } m\ge m_0.
\end{equation}
Meanwhile, by Proposition~\ref{prop:potentials-growth-envelope-estimates} and the local uniformity of $\mathrm{RV}_0$-functions,  
\begin{equation}
    \label{eq:superharmonic-proof-switching-bound;intermediate;3}
      B\sim\zd(m)\geq \delta_4 U_\rho(m), \quad \text{for all } m\ge m_0.
\end{equation}  
Under Condition~\ref{cond:growth-of-renewal-functions}, we combine \eqref{eq:superharmonic-proof-switching-bound;intermediate;1}, \eqref{eq:superharmonic-proof-switching-bound;intermediate;2} and \eqref{eq:superharmonic-proof-switching-bound;intermediate;3} to conclude   \eqref{eq:superharmonic-proof-switching-bound}, i.e.,
\begin{align*}
    \EE[\Lambda(B)(A-B)_+] \ge &  \EE[\Lambda(B)(A-B)_+ \one_{E_m} ] \\
\ge & \Lambda\big(\delta_4 U_\rho(m)\big)\cdot \frac{\delta_3}{L_\tau(m) L_\sigma(m)}\cdot \delta_2 m^{-\alpha} L_\tau(m) 
\ge  \delta_5\frac{ m^{-\alpha}}{L_\sigma(m)}
       \Lambda\bigl( U_\rho(m)\bigr).
\end{align*}
\end{proof}

\subsection{Limits transfer estimates}
\label{subsec:limits-transfer-estimates}
We recall the notation $q_n:=\PP(\rho_1>n)$.
The proof of Proposition~\ref{prop:limit-transfer-intermediate-step}  quickly follows from the following technical bound. 

\begin{proposition}
\label{prop:growth-bound-of-B-n}
    Assume that $\rho$ is recurrent, then there exists $C>0$ such that 
    \begin{equation}
    \label{eq:calendar-martingale-upper-bound}
         B_n \le
\left[1+Cq_n n u_\rho(n)\right]Z_n, \quad 
\text{for all sufficiently large } n\in \NN.
\end{equation}
\end{proposition}

\begin{proof}[Proof of
Proposition~\ref{prop:limit-transfer-intermediate-step}]
We first note that \eqref{eq:limit-unit-mean-and-strict-positivity},  gives 
$$\EE_\tau [B_n] = \EE_\tau [Z_n] = \EE_\tau[D_\infty]=1, \quad \text{for each } n\in \NN_0.$$  
Consequently, $B_n-Z_n$ is centered and 
$$
\EE_\tau|B_n-Z_n|
=
2\EE_\tau[(B_n-Z_n)_+].
$$
Applying Proposition~\ref{prop:growth-bound-of-B-n} to the above identity, we get
$$
\EE|B_n - Z_n| 
\leq    C_1 \EE[ q_n n u_\rho(n) Z_n ] 
    =  C_1 q_n nu_\rho (n).
$$
By \eqref{eq:critical-recurrent-annealed-tail} and Condition~\ref{cond:growth-of-renewal-functions}, there exist $C_2, C_3>0$, such that
$$
q_n\le\frac{C_2}{U_\rho(n)} \quad \text{and} \quad 
n u_\rho(n)
\le
C_2\Lambda(U_\rho(n)) 
\implies 
\EE_\tau|B_n-Z_n|
\le
C_3\frac{\Lambda(U_\rho(n))}{U_\rho(n)}\xrightarrow{n\to\infty} 0.
$$
The right-hand side tends to $0$ because $U_\rho(n)\to \infty$ and $0\le\Lambda(x)\le\psi(x)=o(x)$ by \eqref{eq:two-built-up-functions-from-psi} and \eqref{def:psi}. Hence, we have concluded \eqref{eq:calendar-martingale-transfer-rate}.
\end{proof}

\begin{proof}[Proof of Proposition~\ref{prop:growth-bound-of-B-n}]

 For each $n\in\NN_0$, let us define  the exceedance time and the overshoot with threshold $n$ for the renewal process $\tau$ by 
\begin{equation}\label{eq:T_n_and_R_n}
T_n
:=\min\{k\ge1:\tau_k>n\}=
\kappa_n+1
\quad \text{and} \quad 
\mathcal R_n:=\tau_{T_n}-n.
\end{equation}
Clearly $T_n\le n+1$ is a bounded stopping time. Recall $\mathscr K_n$ and $B_n$ from \eqref{eq:transfer-sigma-algebra} and note that $\mathscr K_n\subseteq\sF_\tau(T_n)$.
Since $T_n\le n+1$, the optional sampling theorem gives
\[
    \EE_\tau[D_j\mid\sF_\tau(T_n)]
    =D_{T_n},
    \quad \text{for all } j\ge n+1.
\]
By the nonnegativity of $(D_k)_{k\in\NN_0}$ and
conditional Fatou's lemma,
\[
    \EE_\tau[D_\infty\mid\sF_\tau(T_n)]
    \le
    \liminf_{j\to\infty}
    \EE_\tau[D_j\mid\sF_\tau(T_n)]
    =D_{T_n}.
\]
Since $\mathscr K_n\subseteq\sF_\tau(T_n)$,
the tower property yields
\begin{equation}
\label{eq:stopped-martingale-at-stopping-time}
    B_n
    \le
    \EE_\tau[D_{T_n}\mid\mathscr K_n] 
    =
    \EE\!\left[
        \one_{A_{T_n}}\zd(Y_{T_n})
        \,\middle|\,\mathscr K_n
    \right].
\end{equation}

We introduce
\begin{equation}\label{eq:new_filtration}
\mathscr H_n
:=
\sigma \left(
\one_{\{j\in\tau\}},
\one_{\{j\in\sigma\}}:
0\le j\le n
\right).
\end{equation}
and claim  that 
\begin{equation}
\label{eq:stopped-martingale-bound;1}
 \EE \left[
\one_{A_{T_n}}\zd(Y_{T_n})
\,\middle|\,\mathscr H_n
\right]
\le
\one_{\{\rho_1>n\}}
\left[U_\rho(n)+Cnu_\rho(n)\right], \quad 
\text{for all sufficiently large } n.
\end{equation}
Since $\mathscr K_n\subseteq\mathscr H_n$,
another application of the tower property to \eqref{eq:stopped-martingale-at-stopping-time} and \eqref{eq:stopped-martingale-bound;1} gives
\begin{equation}
\label{eq:stopped-martingale-bound;2}
 B_n
\le
\left[U_\rho(n)+Cnu_\rho(n)\right]
\EE \left[
\one_{\{\rho_1>n\}}
\,\middle|\,\mathscr K_n
\right]
=
\left[U_\rho(n)+Cnu_\rho(n)\right]q_nZ_n.
\end{equation}
In the above identity, we have used that
\(\PP_\sigma(\rho_1>n\mid\tau)\) depends on \(\tau\) only through
\(\tau\cap[0,n]\), and hence $\EE[
\one_{\{\rho_1>n\}}
\mid\mathscr K_n
]
=
\PP_\sigma(\rho_1>n\mid\tau)
=
q_nZ_n$. Then \eqref{eq:calendar-martingale-upper-bound} follows from \eqref{eq:stopped-martingale-bound;2} and the recurrency of $\rho$ by noting that
\begin{align*}
q_n U_\rho(n)=q_n\sum\limits_{m=0}^n u_\rho(m)\leq & \sum\limits_{m=0}^n u_\rho(m)q_{n-m} \\
= &\PP(\text{there exists}~k>n,~\text{such that}~k\in\rho)=1.
\end{align*}

It remains to prove \eqref{eq:stopped-martingale-bound;1}. Let us recall $\mathcal R_n$ from \eqref{eq:T_n_and_R_n} and $\overshoot_n$ from \eqref{def:Cal-Overshoot}. Fix $\delta\in(0,\min\{\alpha,\beta\})$ and let us first  show that
\begin{equation}
\label{eq:joint-overshoot-moments}
\sup_{n\ge 1} \EE \left[
\left(\frac{\mathcal R_n}{n}\right)^\delta
+
\left(\frac{\overshoot_n}{n}\right)^\delta
\,\middle|\,\mathscr H_n
\right] < \infty.
\end{equation}
Denote by $g_\tau(n):=n-\tau_{\kappa_n}$ the gap between $n$ and the last $\tau$-renewal before or at $n$.
Conditionally on $\mathscr H_n$, the
law of the crossing inter-arrival $\tau_{T_n}-\tau_{\kappa_n}$ is the conditional law $\PP[X \in \cdot \mid X >g_\tau(n)]$, where $X$ is independent of $\tau$ with the law $p_\tau$. Therefore, on the event $\{g_\tau(n)=x\}$ for any $x\in\NN_0$, we have that
$$
\EE\left[\mathcal R_n^\delta \, \middle | \, \mathscr H_n \right]
=
\frac{\EE[(X-x)_+^\delta]}{\PP(X>x)}
\le
\frac{\EE[X^\delta\one_{\{X>x\}}]}{\PP(X>x)}.
$$
Note that the tail distribution $\overline{F}_X(x)=\PP(X>x), x\in \NN_0$ is a $\mathrm{RV}_{-\alpha}$-sequence 
and $\delta<\alpha$. Thus integration by parts and Karamata's theorem imply
\begin{align*}
& \EE \big[X^\delta  \one_{ \{ X>x\} }\big] \leq 
x^\delta\overline F_X(x)
+
\delta\int_x^\infty
t^{\delta-1}\overline F_X(t)\,\dd t
\le
C_1(1+x)^\delta\overline F_X(x) \\
& \implies \EE\big[\mathcal R_n^\delta\mid\mathscr H_n\big]
\le
C_2[1+g_\tau(n)]^\delta \le C_3 n^\delta 
\implies \sup_{n\ge 1} \EE \left[  \left( \frac{\mathcal{R}_n}{n} \right)^\delta \, \middle| \, \mathscr{H}_n \right] \le C_3.
\end{align*}
Since $\delta<\beta$, the same argument also applies to the overshoot
$\overshoot_n$, which proves \eqref{eq:joint-overshoot-moments}.

We  need one last intermediate result before proving \eqref{eq:stopped-martingale-bound;1}. Note that  
$\tau_1<\cdots<\tau_{\kappa_n}\le n <\tau_{\kappa_n+1}$,  $T_n=\kappa_n+1$ and  $\tau_{T_n}=n+\mathcal R_n$. Recall $A_k$ from \eqref{eq:A_k-Y-k} and we have
\begin{equation}
    \label{eq:decomposition-of-before-and-after-A-event}
    A_{\kappa_n}=\{\rho_1>n\}
\quad \text{and} \quad
A_{T_n} = \{\rho_1>n\}\cap
\{n+\mathcal R_n\notin\sigma\}.
\end{equation}
Choose any $x,y\in \NN$. 
Then, by the regenerative property of $\sigma$ and the definition of
the killed sub-Markov operator $\MM_x$ in \eqref{eq:sub-Markov-operator-M-x}, it follows that 
\[
\begin{aligned}
&\EE\!\left[
\one_{\{n+\mathcal R_n\notin\sigma\}}
\zd(\overshoot_{n+\mathcal R_n})
\,\middle|\,
\mathscr H_n,\mathcal R_n=x,\overshoot_n=y
\right]
=
\sum_{v\ge1}Q_x(y,v)\zd(v)
=
(\MM_x\zd)(y).
\end{aligned}
\]
By the joint harmonicity \eqref{eq:operator-reciprocity;2}, Proposition~
\ref{prop:potentials-growth-envelope-estimates}~(ii) and $\delta\in(0,1)$, we further get
\begin{equation}
    \label{eq:M_x-zd-y-bound-for-limit-transfer}
    \begin{aligned}
 (\MM_x\zd)(y) \le & \max\{ \zd(|x-y|), \zh(|x-y|)  \} \\
\le & U_\rho(n)
+
C_4 nu_\rho(n)
\left(1\vee\frac{|x-y|}{n}\right)^\delta \\
\le & U_\rho(n)
+
C_4 nu_\rho(n) 
\left[  1+
\left(\frac{x}{n}\right)^\delta
+
\left(\frac{y}{n}\right)^\delta \right] 
\text{ for all } x,y\in \NN.
\end{aligned}
\end{equation}

Finally, let us prove \eqref{eq:stopped-martingale-bound;1}.
By  \eqref{eq:decomposition-of-before-and-after-A-event} and \eqref{eq:M_x-zd-y-bound-for-limit-transfer},
\begin{align*}
\EE \left[
\one_{A_{T_n}}\zd(Y_{T_n})
\,\middle|\,\mathscr H_n
\right]= &
\one_{\{\rho_1>n\}}
\EE \left[
(\MM_{\mathcal R_n}\zd)(\overshoot_n)
\,\middle|\,\mathscr H_n
\right]\\
\le &
\one_{\{\rho_1>n\}} \\
& \cdot 
\left\{
U_\rho(n)
+
C_4nu_\rho(n)
\left(
1+
\EE \left[
\left(\frac{\mathcal R_n}{n}\right)^\delta
+
\left(\frac{\overshoot_n}{n}\right)^\delta
\,\middle|\,\mathscr H_n
\right]
\right)
\right\}.
\end{align*}
Applying \eqref{eq:joint-overshoot-moments} immediately completes the proof.
%$$
%\EE \left[
%\one_{A_{T_n}}\zd(Y_{T_n})
%\,\middle|\,\mathscr H_n
%\right]
%\le
%\one_{\{\rho_1>n\}}
%\left[U_\rho(n)+C_5nu_\rho(n)\right].
%$$
%This proves \eqref{eq:stopped-martingale-bound;1}, and hence completes
%the proof.
\end{proof}

\begin{appendix}

%\newpage

\section{Examples}

\subsection{Concave growth condition}
\label{subsec:app:supplement-to-ConditionB-B}

In Condition~\ref{cond:growth-of-renewal-functions}, a typical choice of $\psi$ is a concave $\mathrm{RV}_\gamma$-function with $0<\gamma \leq 1$.

\begin{example}
\label{eg:special-example-u-rho}
    Consider $L_\tau(n) L_\sigma (n) \sim (\log n)^\eta$ with $\eta \leq 1$. Then 
    \[
    n u_\rho (n) \sim C_{\alpha,\beta} (\log n)^{-\eta} \quad \text{and} \quad
    U_\rho(n) 
    \sim
 \begin{cases}
  \displaystyle
 C_{\alpha,\beta} (1-\eta)^{-1} (\log n)^{1-\eta} \quad & \text{if } \eta<1  \\
 C_{\alpha,\beta} \log\log n  & \text{if } \eta=1
 \end{cases}.
    \]
    It is not difficult to verify that Condition~\ref{cond:growth-of-renewal-functions} holds. Indeed,
\begin{itemize} 
    \item if $0 \leq \eta \le 1$, then we can take $\psi(x)=x^\gamma$ with any $0<\gamma<1$;
    \item if $\eta<0$, then we can take $\psi(x)=x^\gamma$ with any $-\eta/(1-\eta)<\gamma<1$.
\end{itemize}
\end{example}

\begin{example}
 \label{eg:general-example-of-u-rho}
 More generally, let $\phi:[1,\infty)\to(0,\infty)$ be a $\mathrm{RV}_{\eta}$-function with
\begin{equation*}
    %\label{eq:general-example-u_rho-divergence-condition}
   \eta\leq1 \quad \text{and} \quad 
\frac{1}{\phi}\in L^1_{\mathrm{loc}}([1,\infty)) 
\quad \text{and} \quad
\int_1^\infty\frac{dx}{\phi(x)}=\infty.
\end{equation*}
Assume that $L_\tau(n)L_\sigma(n) \sim \phi(\log n)$. Then $\rho$ is recurrent.
Since $\phi \circ \log \in\mathrm{RV}_0$, this assumption is consistent
with the slow variation of $(nu_\rho (n))_{n\in \NN}$. Condition~\ref{cond:growth-of-renewal-functions} then holds with the concave function
\begin{equation*}
   % \label{eq:general-case-concave-function}
     \psi(x):=
    \begin{cases}
        \displaystyle
        \frac34x-\frac{x^2}{4\mathrm e^2},
        \quad &\text{if } 0\leq x\leq\mathrm e^2, \\[5mm]
        \displaystyle \frac{x}{\log x},
        &\text{if } x\geq\mathrm e^2.
    \end{cases}
\end{equation*}
A direct computation yields
\begin{equation*}
    %\label{eq:general-example-Lambda}
    \Lambda(x)
    =\psi(x)-x\psi'_+(x)
    =
    \begin{cases}
        \displaystyle
        \frac{x^2}{4\mathrm e^2},
       \quad  &\text{if } 0\leq x\leq \mathrm e^2.\\[5mm]
        \displaystyle
        \frac{x}{(\log x)^2},
        &\text{if } x\geq \mathrm e^2.
    \end{cases}
\end{equation*}
Hence, $\Lambda$ is a non-decreasing $\mathrm{RV}_1$-function, with
$\lim_{x\to\infty}\Lambda(x)=\infty$, and it satisfies the doubling condition
\eqref{eq:doubling-condition-of-Lambda}. Let us define 
\begin{equation*}
    %\label{eq:example-A2-H}
    H(t):=1+\int_1^t\frac{ds}{\phi(s)},
    \quad \text{ for all }  t\geq1.
\end{equation*}
It  follows that 
\begin{equation*}
    %\label{eq:general-example-U-asymptotic}
     U_\rho(n)
    \sim C_{\alpha,\beta}
    \sum_{k=3}^n\frac{1}{k\phi(\log k)}
   \sim C_{\alpha,\beta}
       \int_{\log 3}^{\log n}\frac{dt}{\phi(t)}
    \sim C_{\alpha,\beta} H(\log n).
\end{equation*}
We claim that $n u_\rho(n) = o( \Lambda (U_\rho(n)) )$, which is stronger than \eqref{eq:growth-condition-of-renewal-functions}.
\begin{itemize} 
    \item If $\eta<1$, then Karamata's theorem and Karamata's representation give 
    $$
    H \in \mathrm{RV}_{1-\eta},\quad 
    H(x) \sim \frac{x}{(1-\eta)\phi(x)}
    \quad \text{and} \quad \log H(x) \sim (1-\eta) \log x.
    $$
  Together with properties of $\Lambda$, we obtain that as $n\to\infty$,
    \[
    \frac{n u_\rho(n)}{\Lambda(U_\rho(n))}
    \sim
    \frac{1 \big/\phi(\log n)}
         {H(\log n) \big/(\log H(\log n))^2}
     \sim
    (1-\eta)^3
    \frac{(\log \log n)^2}{\log n}
    \to 0.
    \]
    \item If $\eta=1$, then $\phi(x) \to \infty$  implies \( n u_\rho(n) \to 0 \). Note that $U_\rho(n)\to \infty$ by recurrence, and consequently
  $\Lambda(U_\rho(n)) \to \infty$. Hence,    $n u_\rho(n) = o( \Lambda (U_\rho(n)) )$.

\end{itemize}   

\end{example}

\subsection{Non-existence of exponential moments}
\label{subsec:infinite-exponential-moments}

Let $D_\infty$ be the martingale limit in Theorem~\ref{thm:auxiliary-martingale}, and recall that $Z=D_\infty$ by the proof of Theorem~\ref{thm:quenched-first-intersection-recurrent}.
Under Condition~\ref{cond:growth-of-renewal-functions}, it is possible
that
\[
\EE_\tau e^{\delta Z}  =
\EE_\tau e^{\delta D_\infty} =\infty,
\quad \text{for any}~\delta>0.
\]

\begin{example}
\label{eg:exponential-moments-may-not-exist}
For $n\in \NN$, choose interarrival probability masses
\[
p_\tau(n)= \frac{c_\alpha}{ n^{1+\alpha} }
\quad \text{and} \quad 
p_\sigma(n)=
\frac{c_\beta}{n^{1+\beta}\log(1+n)}
\]
with $\alpha+\beta=1$ and normalizing constants $c_\alpha, c_\beta>0$. 
Then \(L_\tau(n)\sim c_1\) and \(L_\sigma(n)\sim c_2/\log n\).
Consequently,
\[
n u_\rho(n)\sim c_3\log n,
\quad
U_\rho(n)\sim c_4(\log n)^2.
\]
We note that Condition~\ref{cond:growth-of-renewal-functions} is satisfied by taking \(\psi(x)=x^{3/4}\) with
\(\Lambda(x)=\tfrac14x^{3/4}\).
By \eqref{eq:operator-structure-of-D-k}, \eqref{eq:operator-reciprocity;2} and \eqref{eq:harmonic_d},
\[
D_1
=\sum_{y\ge1}p_\sigma(y)(\MM_{X_1}\zd)(y)
=\mathpzc h(X_1).
\]
By choosing a sufficiently small $c>0$, 
Proposition~\ref{prop:potentials-growth-envelope-estimates} implies that
\(\mathpzc h(n)\ge c(\log n)^2\) for all $n\in \NN$. Hence, 
\[
\EE_\tau[e^{\delta D_1}]
\geq 
 C\sum_{n\ge 1}
n^{-1-\alpha}\exp \left[c\delta(\log n)^2 \right]
=\infty, \quad\text{for any}~\delta >0.
\]
The uniform integrability in Theorem~\ref{thm:auxiliary-martingale} (iii) implies
\(D_1=\EE_\tau[D_\infty\mid\sF_\tau(1)]\). Therefore, by conditional Jensen's inequality, we have that 
\[
 \EE_\tau \big[e^{\delta D_\infty} \big] = \EE_\tau \left[  \EE_\tau \left(e^{\delta D_\infty} \, \middle | \, \sF_\tau(1) \right) \right] \ge \EE_\tau \left[    e^{\delta \EE[D_\infty \mid \sF_\tau(1)] }  \right] = \EE_\tau\big[e^{\delta D_1}\big] = \infty.
\]
\end{example}

\section{Fourier analytic methods in renewal estimates}
\label{sec:fourier-methods}

In this section, we prove
Theorems~\ref{thm:regularities-r.m.f.} and
\ref{thm:potential-kernel-unit-increment-regularity}, which are sharp estimates for differences of regularly varying functions. Both proofs
follow the same scheme: (1) derive a Fourier integral
representation for the target difference; (2) split the singularity by dyadic decompositions that shrink towards the origin to control the oscillations and blowups. In the other direction, the idea of dyadic decompositions growing to infinity, at least goes back to \cite{Babillot:1988}; see  \cite{Guibourg:Herve:2013} and \cite{Ballu:2024} for recent results. 

In Section \ref{subsec:rmf-regularity}, we prove Theorem~\ref{thm:regularities-r.m.f.}, where the corresponding Fourier integral representation and the dyadic decomposition are indexed by the roman letter (i). In Section \ref{subsec:potential-kernel-asymptotics}, we prove Theorem~\ref{thm:potential-kernel-unit-increment-regularity}, where the corresponding Fourier integral representation and the dyadic decomposition are indexed by the roman letter (ii). Most of the ideas and heuristics are explained in Section \ref{subsec:rmf-regularity}.

\subsection{Renewal mass regularities}
\label{subsec:rmf-regularity}

Throughout Section~\ref{subsec:rmf-regularity}, we only consider the single renewal process $\tau$. For brevity, let us drop the subscript $\tau$ and write 
$$
p_n := p_\tau (n), \quad u_n := u_\tau (n)  \quad \text{and} \quad L(n):=\alpha L_\tau(n). 
$$
Therefore $p_n = n^{-1-\alpha} L(n)$. By choosing a large $C>0$,  Karamata's theorem gives that 
\begin{equation}
 \label{eq:rmf-truncated-sums}
 \sum_{m\le n}mp_m\le Cn^{1-\alpha}L(n) 
 \quad \text{and} \quad
 \sum_{m>n}p_m\le Cn^{-\alpha}L(n), \quad \forall \, n\in \NN.
\end{equation}

\subsubsection{Fourier integral representation (i)}
\label{subsubsec:rmf-regularity-integral-representation}

On the open unit disk
\(\mathbb D:=\{z\in\mathbb C:|z|<1\}\), define
\begin{equation}
\label{eq:cP_cU}
\cP(z):=\sum_{m\ge1}p_mz^m,
\quad
\cU(z):=\sum_{n\ge0}u_nz^n
       =\frac{1}{1-\cP(z)}.
\end{equation}
The identity \(\cU= 1/ (1-\cP)\) is the generating-function form of the
renewal equation.

In the sequel we shall mainly consider the behavior of $\cU$ on the boundary $\partial \mathbb{D}$. To this end, set $z=e^{it}$ with $t\in \torus:=[-\pi,\pi]$. We note that $\cP(e^{it})=\EE[e^{it\tau_1}]$ is the characteristic function of $\tau_1$, i.e., 
$$
\cP(e^{it})= \sum_{m\ge 1} p_m e^{itm}, \quad  t\in \torus.
$$
Since \(\sum_{m\ge1}p_m=1\),  $\cP(e^{it})$ converges
absolutely on $\torus$. Moreover,  $|\cP(e^{it})|<1$ for all $t\neq 0$ because $p_m>0$ for every $m$. 
Hence, by the identity $\cU=1/(1-\cP)$, we can extend \(\cU\) to
\(\overline{\mathbb D}\) by
\begin{equation*}
%\label{eq:extended-definition-of-U(z)}
\cU(z):=
\begin{cases}
\displaystyle \frac{1}{1-\cP(z)},
    &\text{for}~z\in\overline{\mathbb D}\setminus\{1\},\\[1ex]
\infty,  &\text{for}~z=1.
\end{cases}
\end{equation*}
The value assigned at $z=1$ is immaterial.
Such a connection between Fourier analysis and renewal theory is classical, especially in proving renewal limit theorems; see
\cite{Feller:Orey:1961,Daley:1978,Dippon:Walk:2005} and
\cite[Chapter~10]{Breiman:1992:SIAMreprint}.

The main result of this subsection is the Fourier integral representation in Proposition \ref{prop:integrable-singularity-and-fourier-inversion}. To prove it, we shall first deal with the singularity of $\cP$.

 \begin{lemma}
\label{lem:singularity-of-P-near-one} 
For \(r>0\) and \(s\in\reals\setminus\{0\}\), define
\begin{equation}
\label{eq:function-A_r(s)}
A_r(s):=
\frac{1-\cP(e^{irs})}{r^\alpha L(1/r)}
\quad \text{and} \quad 
A_0(s):=
\frac{\Gamma(1-\alpha)}{\alpha}(-is)^\alpha,
\end{equation}
with $(-is)^\alpha
=
|s|^\alpha
e^{-i\pi\alpha\operatorname{sgn}(s)/2}$.
 Then  $A_r\xrightarrow{r\downarrow0} A_0$  locally uniformly on $\reals\setminus \{0\}$.  
\end{lemma}

\begin{remark}
\normalfont
    Due to the regular variation, we get an infinite mean
\(\sum_{m\ge1}mp_m=\infty\). Hence,  
the derivative of
\(\cP(e^{it})\) is singular at $t=0$, and thus  
$\cP(e^{it})$ is continuous but not continuously differentiable on $\torus$.  This leads to the singularity in  \eqref{eq:function-A_r(s)}.
\end{remark}

\begin{proof}
First, we take $s= 1$. Note that $\cU(z)=[1-\cP(z)]^{-1}$. Then   
 $\operatorname{Im} A_r( 1) \xrightarrow{r\downarrow 0} \operatorname{Im} A_0( 1)$ and $\operatorname{Re} A_r( 1) \xrightarrow{r\downarrow 0} \operatorname{Re} A_0( 1)$  follow respectively from
 the cosine and sine transforms of the Abelian-Tauberian Theorem (see \cite[Proposition 4.3.1a and Theorem 8.1.10]{Bingham:Goldie:Teugels:1987}) and the formula $\Gamma(\alpha)\Gamma(1-\alpha)=\pi/\sin(\pi\alpha)$ for $\alpha\in(0,1)$.
 
Next, for any $s>0$, note that 
$$
A_r(s)
=
s^\alpha A_{rs} (1)
\frac{L( 1/(rs) )}{L( 1/r)}, \quad 
A_r(-s)=\overline{A_r(s)} \quad \text{and} \quad 
A_0(-s)=\overline{A_0(s)}.
     $$
The local uniformity of $A_r \xrightarrow{r\downarrow 0} A_0$ then follows from the local uniformity of $\frac{L( 1/(rs) )}{L( 1/r)}\xrightarrow{r\downarrow 0} 1$ on $(0,\infty)$ (see \cite[Theorem 1.2.1]{Bingham:Goldie:Teugels:1987}). 
\end{proof}

\begin{proposition}
\label{prop:integrable-singularity-and-fourier-inversion}
The singularity of $\cU(e^{it})$ at $t=0$ is integrable, i.e., 
\(\cU(e^{it})\in L^1(\mathbb T)\) and
\begin{equation}
\label{eq:rmf-integral-representation}
u_n
=
\frac{1}{2\pi}
\int_{-\pi}^{\pi}
e^{-int}\cU(e^{it})\,\dd t,
\quad n\in\NN_0.
\end{equation}
 \end{proposition}

\begin{proof}
For all $0 \leq a \leq 1$ and 
$-1 \leq x \leq 1$, we have an elementary inequality $1-ax \ge \frac{1}{2}(1-x)$.
On one hand, taking $a=q^m$ with $m\ge 1, q\in (0,1)$ and applying  Lemma~\ref{lem:singularity-of-P-near-one} yield
$$
\operatorname{Re}(1-\cP(qe^{it})) =   \sum_{m\ge1}p_m \left(1-q^m\cos mt \right)  
    \geq   \frac{ \operatorname{Re}[ 1- \cP(e^{it})]}{2} 
    \ge C_1 |t|^\alpha L\left( \frac{1}{|t|} \right)  
$$
uniformly for $q\in(0,1)$ and all sufficiently
small $|t|>0$.
On the other hand, for every $\varepsilon\in(0,\pi)$,
continuity and the positivity assumption on $(p_m)_{m\ge1}$
give
\[
    \inf_{\varepsilon\le |t|\le\pi}
    \operatorname{Re}\bigl(1-\cP(e^{it})\bigr)>0.
\]
Combining these estimates with Potter's bound,
we obtain that for every $\delta\in(0,1-\alpha)$,
there exists a constant $C_2=C_2(\delta)>0$ such that
\begin{equation}
    \label{eq:singularity-bound-generating-function-U}
     \left|\cU(qe^{it})\right|\le C_2|t|^{-\alpha-\delta},\quad\text{for any $0<|t|\le\pi$ and $0<q<1$}.
\end{equation}
Letting $q\uparrow 1$, we get $\left|\cU(e^{it})\right|\le C|t|^{-\alpha-\delta}$ by continuity for $t\neq 0$, and thus $\cU(e^{it})\in L^1(\torus)$.

Now we prove \eqref{eq:rmf-integral-representation}.   For any $q\in (0,1)$, the absolute convergence  $\sum_{n\ge 0} q^n u_n < \infty$ allows us to apply the Fourier inversion to get
$$
 q^nu_n=\frac1{2\pi}\int_{-\pi}^{\pi}
           e^{-int} \cU(qe^{it})\, \dd t , \quad \text{for}~n\in \NN_0. 
$$
  In view of the uniform bound \eqref{eq:singularity-bound-generating-function-U}, the dominated convergence theorem yields
$$
u_n = \lim_{q\uparrow 1}  q^nu_n=  \lim_{q\uparrow 1}\frac1{2\pi}\int_{-\pi}^{\pi}
           e^{-int} \cU(qe^{it})\, \dd t = \frac1{2\pi} \int_{-\pi}^{\pi}
e^{-int}\cU(e^{it})\,\dd t, \quad \forall n \in \NN_0.
$$
\end{proof}

By the representation \eqref{eq:rmf-integral-representation}, a naive upper bound for $|u_{n+k}-u_n|$ is
$$
|u_{n+k}-u_n|
\leq
\frac{1}{2\pi}
\int_{-\pi}^{\pi}
|e^{-ikt}-1|\,|\cU(e^{it})|\,\dd t.
$$
This bound is too rough to be applied due to the elimination of  $n$. Sharp asymptotics for $u_{n+k}-u_n$ should be captured by the cancellation mechanism in the oscillation of $e^{-int}$, in the same spirit as the Riemann-Lebesgue lemma.
To have an upper bound depending on $n$, we therefore localize the integral on dyadic intervals
and estimate the oscillatory integral on each interval
separately.

\subsubsection{Dyadic decomposition (i)}
\label{subsubsec:rmf-regularity-smooth-dyadic-decomposition}

In this subsection, we introduce all the ingredients that we need for the dyadic decomposition. This approach splits the integral near $t=0$ into countably many controllable pieces; see \eqref{eq:rmf-exact-dyadic-decomposition}. 
\begin{description}\itemsep -2pt
    \item[\rm \emph{Bump Function.}] 
    Fix \(s_0\in(0,1/2)\) and choose a smooth function $g:\reals \to [0,1] $ such that\ $g$ is even, non-increasing in $|s|$, and 
    \begin{equation}
    \label{eq:bump-function-g}
        g(s) = 
    \begin{cases}
        1, \quad &\text{for}~|s|\leq  1+s_0,\\
        0, \quad &\text{for}~|s| \geq 2-s_0.
    \end{cases}
\end{equation} 
    \item[\rm \emph{Shell Function.}] We proceed to define another function $h$ by
 \begin{equation}
    \label{eq:shell-function-h}
    h(s) := g(s) - g(2s), \quad s\in \reals.
\end{equation}
   Note that $h$ is even, non-negative and has a symmetric support 
   \begin{equation}
    \label{eq:shell-function-h-support}
    \operatorname{supp}(h)
 \subseteq
 \left\{s:\frac{1+s_0}{2}\le|s|\le  2-s_0 \right\}
 \subsetneqq\{s:1/2<|s|<2\}.
\end{equation}
    \item[\rm \emph{Dyadic Set.}] Choose $r_0>0$ such that $(2-s_0)r_0<\pi$. Set
\begin{equation}
    \label{eq:dyadic-set}
    r_j:=2^{-j}r_0 \quad \text{and} \quad
  \dyadicset:=\{r_j:j\in \NN_0\}. 
\end{equation}
Hence, $ \operatorname{supp}(h) 
 \subseteq (-\pi/r, \pi/r)$ for all $0<r \le r_0$.  
  \item[\rm \emph{Dyadic Decomposition.}]  For any $0<r\le r_0$ and $n\ge0$, we define
\begin{equation}
     \label{eq:u-n-r-and-R}
     \begin{aligned}
         &  u_n^{(r)}
 :=\frac1{2\pi}\int_{-\pi}^{\pi}
       e^{-int} h\left( \frac{t}{r} \right) \cU(e^{it})\, \dd t, \\
         &  R_n
 :=\frac1{2\pi}\int_{-\pi}^{\pi}
       e^{-int}\left[1-g\left( \frac{t}{r_0} \right) \right] \cU(e^{it})\, \dd t .
     \end{aligned}
\end{equation}
\end{description}
  
   Under the notations above, by $\cU(e^{it})\in L^1(\mathbb{T})$ and  the telescopic sum  $ \sum_{j\ge0}h (t/r_j ) = g (t/r_0)$ for all $t\ne 0$, we get the dyadic decomposition
\begin{equation}
 u_n=R_n+\sum_{j\ge 0}u_n^{(r_j)}.
 \label{eq:rmf-exact-dyadic-decomposition}
\end{equation} 
Note that
\begin{equation}\label{eq:decompose_difference_u}
|u_{n+k}-u_n|\leq \left| R_{n+k} - R_n \right|+\sum\limits_{j\geq0}\left |u_{n+k}^{(r_j)}-u_n^{(r_j)}\right|.
\end{equation}
It suffices to bound each summand in the right-hand side of \eqref{eq:decompose_difference_u}.

\begin{theorem}[Dyadic estimates]
\label{thm:rmf-dyadic-estimates}
Fix $\eps\in (0,\alpha)$. Upon decreasing $r_0>0$ if necessary, there exists a constant $C>0$ such that for all $n\in \NN$, $k\in \NN_0$, and $r\in \dyadicset$,
\begin{align}
&|R_n| \le C n^{-1-\eps}, 
       \label{eq:estimate-of-R-n}\\
&\left|u_{n+k}^{(r)}-u_n^{(r)} \right|
 \le C\frac{r^{1-\alpha}}{L(1/r)}
       \min\{kr,1\}(1+nr)^{-1-\eps}.
       \label{eq:estimate-of-u-r-difference}
\end{align}
\end{theorem}

We prove the two estimates  \eqref{eq:estimate-of-R-n} and  \eqref{eq:estimate-of-u-r-difference} separately. The term \(R_n\) is
supported away from the singularity at the origin and can be treated
using a modified Wiener's lemma. The dyadic terms $|u_{n+k}^{(r)}-u_n^{(r)}|, r\in\dyadicset$ require a uniform Fourier estimate for the localized quotient \(h/A_r\), where $A_r$ is defined in \eqref{eq:function-A_r(s)}.

\paragraph{Away from origin.}
To prove \eqref{eq:estimate-of-R-n}, we shall adapt Wiener's lemma \cite[Lemma II(e)]{Wiener:1932a} to a power-law  decay setting. Let us first introduce the space $(\mathscr A^\gamma(\mathbb T), \|\cdot\|_{\mathscr A^\gamma(\mathbb T)})$ for $\mathbb T=[-\pi,\pi]$.
Fix \(\gamma>1\), let \(\mathscr A^\gamma(\mathbb T)\) be the space
of Fourier series $f(t)=\sum_{k\in\ZZ}a_ke^{ikt}$ with the norm
\[
\|f\|_{\mathscr A^\gamma(\mathbb T)}
:=
\sum_{k\in\ZZ}|a_k|
+
\sup_{k\in\ZZ}(1+|k|)^\gamma|a_k|
<\infty.
\]
Then $(\mathscr A^\gamma(\mathbb T), \|\cdot\|_{\mathscr A^\gamma(\mathbb T)})$ is a unital Banach algebra under pointwise multiplication. It is also inverse-closed: if \(f\in\mathscr A^\gamma(\mathbb T)\) is nowhere
zero, then \(1/f\in\mathscr A^\gamma(\mathbb T)\); see \cite[Exercise 7 for Section 5.2]{Forster:Massopust:2010:4SCHA}. As a consequence of classical Fourier analysis, e.g., \cite[Proposition 1.2.14]{Pinsky:2009:GSM102}, the restriction of any $2\pi$-periodic $C^\infty(\reals)$-function to $\torus$ belongs to $\mathscr{A}^\gamma(\mathbb{T})$ for all $\gamma>1$.

The bound \eqref{eq:estimate-of-R-n} is then an immediate consequence of the following proposition, whose proof is postponed until after the proof of \eqref{eq:estimate-of-R-n}. We recall that $\cU$ is defined in \eqref{eq:cP_cU}.

\begin{proposition}
 \label{prop:polynomial-decay-wiener}
Fix \(1<\gamma<1+\alpha\), then $\cP(e^{it})\in\mathscr A^\gamma(\mathbb T)$. 
Let a $2\pi$-periodic function
$ \Pi\in C^\infty(\mathbb T)$  vanish in a neighborhood of \(0\).
Then
\(\Pi(t)\cU(e^{it})\in\mathscr A^\gamma(\mathbb T)\) and, consequently,
\begin{equation}
\label{eq:rmf-fixed-frequency-decay}
\left|
\frac{1}{2\pi}
\int_{-\pi}^{\pi}
e^{-int}\Pi(t)\cU(e^{it})\,\dd t
\right|
\le
C(1+|n|)^{-\gamma},
\quad n\in\ZZ.
\end{equation}
\end{proposition}

\begin{proof}[Proof of \eqref{eq:estimate-of-R-n} in Theorem~\ref{thm:rmf-dyadic-estimates}]
Take $\gamma:=1+\varepsilon$ and $\Pi(t):=1-g(t/r_0)$, where $g$ is defined in \eqref{eq:bump-function-g}.
Since \((2-s_0)r_0<\pi\), the function \(\Pi\) equals \(1\) near \(\pm\pi\) and therefore has a smooth
\(2\pi\)-periodic extension on $\reals$. Note that $\Pi$ also vanishes near the origin. Applying Proposition~\ref{prop:polynomial-decay-wiener} to
\eqref{eq:u-n-r-and-R} then gives
\eqref{eq:estimate-of-R-n}.
\end{proof}

\begin{proof}[Proof of Proposition \ref{prop:polynomial-decay-wiener}]
Due to $(p_m)_{m\in \NN} \in \mathrm{RV}_{-1-\alpha}$, we have
\(
 \sup_{m\ge1}(1+m)^\gamma p_m<\infty.
\)
Hence,
\( 
 \cP(e^{it})=\sum_{m\ge1}p_m e^{imt} \in \mathscr A^\gamma(\mathbb{T}).
\)

Next, we choose any $2\pi$-periodic function $\Theta \in C^\infty(\reals)$ with $\|\Theta\|_\infty=1$ such that 
$$
\Theta = 
\begin{cases}
    0, \quad & \text{ near } 0, \\
    1, \quad & \text{ on } \operatorname{supp}(\Pi).
\end{cases}
$$
Since $\mathscr A^\gamma(\mathbb T)$ is an algebra,
we have
$$
    \mathcal D(t):=1-\Theta(t)\cP(e^{it})
    \in\mathscr A^\gamma(\mathbb T).
$$
Moreover, $\mathcal D(0)=1$ and
$$
    |\Theta(t)\cP(e^{it})|
    \le |\cP(e^{it})|<1,
    \quad \text{for all } t\in\torus\setminus\{0\}.
$$
Hence, $\mathcal D$ is nowhere vanishing on
$\torus$, and the inverse-closedness of
$\mathscr A^\gamma(\mathbb T)$ yields
$$
\frac{1}{\mathcal{D}} \in \mathscr{A}^\gamma(\torus) 
\implies \frac{\Pi}{\mathcal{D}} = \Pi \cU  \in \mathscr A^\gamma(\mathbb{T}).
$$
Thus we get \eqref{eq:rmf-fixed-frequency-decay} by definition of $\mathscr{A}^\gamma(\torus)$.
\end{proof}

\paragraph{Shrinking towards origin.}
We turn to the proof of \eqref{eq:estimate-of-u-r-difference}. For  $ f\in L^1(\reals)$, we adopt the Fourier transform notation
\begin{equation}
    \label{eq:fourier-transform-real-line-notation}
     \widehat f (\xi)
 :=\frac1{2\pi}\int_{\mathbb R}e^{-i\xi s}f(s)\,\dd s, \quad\text{for}~\xi \in \reals. 
\end{equation}
Since $\operatorname{supp}(h)\subseteq (-\pi/r, \pi/r)$ for all $r\in \dyadicset$,  the substitution $t=rs$ gives
 \begin{align}\label{eq:rmf-block-fourier-representation}
u_n^{(r)}
=
\frac{r}{2\pi}
\int_{\reals}
e^{-inrs}h(s)\cU(e^{irs})\,\dd s
=
\frac{r^{1-\alpha}}{2\pi L(1/r)}
\int_{\reals}
e^{-inrs}\frac{h(s)}{A_r(s)}\,\dd s
=
\frac{r^{1-\alpha}}{L(1/r)}
\widehat{\left(\frac{h}{A_r}\right)}(nr),
\end{align}
where $A_r(s)$ is defined in \eqref{eq:function-A_r(s)}. For brevity, we define 
\begin{equation}
    \label{eq:new-function-K-r-and-k-r-prime}
    K_r(\xi)
    :=\widehat{\left(\frac{h}{A_r}\right)}(\xi)
     \quad\text{and}\quad
    K_r'(\xi) := \frac{d K_r}{d\xi} (\xi)   
    =-i\widehat{\left(\frac{\hbar}{A_r}\right)}(\xi)\quad\text{with} \quad \hbar(s):=sh(s).
\end{equation}

The bound \eqref{eq:estimate-of-u-r-difference} is then an immediate consequence of the following proposition, whose proof is quite involved and we postpone it until after the proof of \eqref{eq:estimate-of-u-r-difference}.

\begin{proposition} 
\label{prop:estimate-of-K-r-and-K-r-prime-reciprocal}
Fix any $\gamma \in (1,1+\alpha)$. By choosing a sufficiently small $r_0 > 0$, there exists a constant $C > 0$ such that the functions $K_r$ and $K_r'$ defined in \eqref{eq:new-function-K-r-and-k-r-prime} satisfy
 \begin{equation}
    \label{eq:rmf-localized-inverse} 
    |K_r(\xi)|+|K_r'(\xi)|
    \le C(1+|\xi|)^{-\gamma}, \quad \text{for any}~0<r\leq r_0~\text{and}~\xi\in \reals. 
 \end{equation}
\end{proposition}

\begin{proof}[Proof of \eqref{eq:estimate-of-u-r-difference} in Theorem~\ref{thm:rmf-dyadic-estimates}]
Set $\gamma:=1+\eps\in(1,1+\alpha)$ and let 
 $r_0>0$ be small enough. By Proposition~\ref{prop:estimate-of-K-r-and-K-r-prime-reciprocal},
 $$
 \left|K_r((n+k)r)-K_r(nr) \right|  
\leq  C_1  (1+nr)^{-\gamma}.
 $$
Meanwhile, applying the mean-value theorem and Proposition~\ref{prop:estimate-of-K-r-and-K-r-prime-reciprocal} again gives
$$
|K_r((n+k)r)-K_r(nr)|
\le
kr\sup_{\xi\in[nr,(n+k)r]}|K_r'(\xi)|
\le
C_2kr(1+nr)^{-\gamma}.
$$
Putting together these two bounds and using the expression \eqref{eq:rmf-block-fourier-representation} gives  \eqref{eq:estimate-of-u-r-difference}.
\end{proof}

The proof of
Proposition~\ref{prop:estimate-of-K-r-and-K-r-prime-reciprocal}
requires a suitable Banach algebra to control the
reciprocal of $A_r$
 in \eqref{eq:new-function-K-r-and-k-r-prime}.
Fix $\gamma>1$ and let
$\mathscr B^\gamma(\mathbb R)$ consist of ($\mathbb C$-valued) functions of the form
\begin{equation}
\label{eq:function-space-scrB-gamma}
b(s)=c+\int_{\mathbb R}e^{is\xi}a(\xi)\,\dd\xi  \quad \text{with} \quad  c\in\mathbb C~\text{and}~a \in C(\reals),
\end{equation}
such that    
$$
\|a\|_{ \gamma,\infty } 
 :=\sup_{\xi\in\mathbb R} (1+|\xi|) ^\gamma|a(\xi)|<\infty.$$
The integral representation \eqref{eq:function-space-scrB-gamma}
 is well-defined since $a\in L^1$ automatically and the Riemann--Lebesgue lemma forces $\lim_{|s|\to \infty} \int_\reals e^{is\xi} a(\xi) \, \dd \xi \to 0$. Hence, $c = \lim_{|s|\to \infty} b(s)$ is uniquely determined by $b$. 
 With respect to the representation \eqref{eq:function-space-scrB-gamma}, we define 
  \begin{equation}
      \label{eq:mathscr-B-}
 \|b\|_{\mathscr B^\gamma(\reals)}
 :=|c| + \operatorname{cst}_\gamma  \|a\|_{\gamma,\infty} \quad 
 \text{with } \operatorname{cst}_\gamma > \frac{2^{\gamma+2}}{\gamma-1}.
   \end{equation}
It is not difficult to see that \eqref{eq:mathscr-B-} is a norm. We then show that it induces a Banach algebra.

\begin{lemma}
\label{lem:banach-algebra-B-gamma-reals}
    The space
$\left(\mathscr B^\gamma(\mathbb R), \|\cdot\|_{\mathscr B^\gamma(\reals)} \right)$ is a unital Banach algebra under pointwise multiplication.
\end{lemma}

\begin{proof}
For $j=1,2$, let $b_j \in \mathscr{B}^\gamma(\reals)$ such that
$$
 b_j(s)=c_j+\int_{\mathbb R}e^{is\xi}a_j(\xi)\,\dd\xi \quad
 \text{with } a_j \in C(\reals) \text{ and } \| a_j\|_{\gamma,\infty}<\infty.
$$
We first show that $ \|b_1b_2\|_{\mathscr B^\gamma(\mathbb R)}
 \le
 \|b_1\|_{\mathscr B^\gamma(\mathbb R)}
 \|b_2\|_{\mathscr B^\gamma(\mathbb R)}$. 

By definition of convolution, 
\begin{align*}
    & (a_1\ast a_2)(\xi)=\int_\reals a_1(\eta) a_2(\xi-\eta)\dd \eta \\
    & \implies |(a_1*a_2)(\xi)|
\le  \|a_1\|_{\gamma,\infty}\|a_2\|_{\gamma,\infty}
 \int_\reals
\frac{\dd\eta}
{(1+|\eta|)^\gamma(1+|\xi-\eta|)^\gamma}.
\end{align*}
Splitting the integral into
$\{|\eta|\ge|\xi|/2\}$
and
\(
\{|\eta|<|\xi|/2\}
\)
gives
\begin{align*}
    & \int_{ |\eta|\ge \frac{|\xi|}{2}  }
 \frac{\dd\eta}
 {(1+|\eta|)^\gamma(1+|\xi-\eta|)^\gamma}
 \le  
 \frac{2^\gamma}{(1+|\xi|)^\gamma}
 \int_{\mathbb R} \frac{\dd \eta}{  (1+|\xi-\eta|)^{\gamma} }
  =  \frac{2^{\gamma+1}}{(1+|\xi|)^\gamma (\gamma-1)}, \\
    & \int_{  |\eta| < \frac{|\xi|}{2} }
 \frac{\dd\eta}
 {(1+|\eta|)^\gamma(1+|\xi-\eta|)^\gamma} 
 \le
 \frac{2^\gamma}{(1+|\xi|)^\gamma}
 \int_{\mathbb R} \frac{\dd \eta} { (1+|\eta|)^{\gamma}} 
 =\frac{2^{\gamma+1} }{(1+|\xi|)^\gamma(\gamma-1)}.
\end{align*}
Adding the two bounds together yields  
\begin{equation}
 \|a_1*a_2\|_{\gamma,\infty}
 \le \frac{2^{\gamma+2}}{\gamma-1}
       \|a_1\|_{\gamma,\infty}\|a_2\|_{\gamma,\infty}.
 \label{eq:rmf-real-line-convolution-bound}
\end{equation}
Note that
\[
 b_1(s)b_2(s)
 =c_1c_2+
   \int_{\mathbb R}e^{is\xi}
   \bigl(c_1a_2+c_2a_1+a_1*a_2\bigr)(\xi)\,\dd\xi. 
\]
Therefore the choice of $\operatorname{cst}_\gamma$  gives
$ \|b_1b_2\|_{\mathscr B^\gamma(\mathbb R)}
 \le
 \|b_1\|_{\mathscr B^\gamma(\mathbb R)}
 \|b_2\|_{\mathscr B^\gamma(\mathbb R)}$. 

It remains to check completeness. Let the sequence of functions
\[
    b_n(s)
    =
    c_n+\int_{\reals}e^{is\xi}a_n(\xi)\,\dd\xi, \quad n \in \NN
\]
be Cauchy under the  $\Vert \cdot \Vert_{\mathscr B^\gamma(\reals)}$-norm. Then $(c_n)_{n\in \NN}$ is a Cauchy sequence in $\mathbb C$ and $c:=\lim_{n\to \infty}c_n\in \mathbb{C}$ exists. In addition, we note that the mapping 
 $$
  f \mapsto f^{(\gamma)}, \quad  f^{(\gamma)}(s):=(1+|s|)^{\gamma} f(s)
 $$
is an isometric isomorphism from
$$
\big( \left\{
f\in C(\reals):
\|f\|_{\gamma,\infty}<\infty
\right\},  \Vert\cdot\Vert_{\gamma,\infty} \big)
\quad \text{onto} \quad 
(C_b(\reals),\|\cdot\|_\infty),
$$
 where
$C_b(\reals)$ denotes the space of bounded continuous
functions on $\reals$.
Since the latter is a Banach space, there exists
$a\in C(\reals)$ with $\|a\|_{\gamma,\infty}<\infty$
such that
\[
\|a_n-a\|_{\gamma,\infty}
=
\|a_n^{(\gamma)}-a^{(\gamma)}\|_\infty
\longrightarrow 0.
\]
Consequently, setting
\[
b(s):=c+\int_{\reals}e^{is\xi}a(\xi)\,\dd\xi,
\]
we have $b\in\mathscr B^\gamma(\reals)$ and
\[
\|b_n-b\|_{\mathscr B^\gamma(\reals)}
=
|c_n-c|
+\operatorname{cst}_\gamma
\|a_n-a\|_{\gamma,\infty}
\longrightarrow0.
\]
This proves completeness.
\end{proof}

\begin{remark}\label{rmk:Banach_algebra}
\normalfont
\begin{itemize}\itemsep -2pt
    \item[(i)] For every $\gamma>1$, $ \mathscr S(\reals)\subset\mathscr B^\gamma(\reals)$, where $\mathscr S(\reals)$ is the Schwartz space of rapidly decreasing functions.
In particular, if $b\in\mathscr S(\reals)$, then Fourier inversion gives
$c=0$ and $a=\widehat b\in\mathscr S(\reals)$ (see
\cite[Proposition~2.2.10]{Pinsky:2009:GSM102}).
    \item[(ii)] More generally, if
$
b\in C_c(\reals)\cap\mathscr B^\gamma(\reals),
$
then $c=0$, $a=\widehat b$, and $$\|b\|_{\mathscr B^\gamma(\reals)}=\operatorname{cst}_\gamma\|\widehat b  \|_{\gamma,\infty} < \infty.$$
Although compact support implies
$\widehat b\in C^\infty(\reals)$, it does not guarantee the
power-law decay to be included in
$\mathscr B^\gamma(\reals)$. For example, with a parameter $\theta\in (0,1)$, let
\[
    b(s)
    :=
    s^\theta(1-s)\one_{[0,1]}(s),
    \quad 0<\theta<1.
\]
Then
\[
    \widehat{b}(\xi)
    =
    \frac{\Gamma(1+\theta)}{2\pi}
    e^{-i\pi(1+\theta)\operatorname{sgn}(\xi)/2}
    |\xi|^{-1-\theta}
    +O(|\xi|^{-2}),
    \quad |\xi|\to\infty.
\]
Consequently,  $b\notin\mathscr B^\gamma(\reals)$ if 
$\gamma > 1+\theta$. 
\item[(iii)] The remark (ii) above explains why Lemma \ref{lem:rmf-real-line-fourier-algebra} below assumes a higher order $\|\cdot\|_{\gamma_1,\infty}$-norm bound \eqref{eq:assumptions-on-qr}. We need to combine a higher order norm bound together
with uniform convergence and common compact support  to yield 
$\|\cdot\|_{\gamma,\infty}$-norm bound \eqref{eq:rmf-real-line-uniform-inverse}.
\end{itemize}
\end{remark}

In view \eqref{eq:new-function-K-r-and-k-r-prime}, to prove Proposition~\ref{prop:estimate-of-K-r-and-K-r-prime-reciprocal}, we shall control the localized singularity in the reciprocal of $A_r$. To be specific, we shall construct a suitable $C_c^\infty$-function $\chi:\reals\to[0,1]$, such that $q_r:=\chi(A_r-1) \in C_c(\reals)$ satisfies
$$
1+q_r =
\begin{cases}
A_r, \quad     & \text{on } \{\chi=1\}, \\
1, \quad      & \text{outside } \operatorname{supp}(\chi).
\end{cases}
$$
Note that 
$$\frac1{1+q_r}
=
1-\frac{q_r}{1+q_r},$$
and the constant function $\one \in \mathscr{B}^\gamma(\reals)$. Such a construction of $1+q_r$ therefore reduces the control of the reciprocal of $A_r$ to the control of $q_r$ on the numerator, which shares the same spirit of Wiener's lemma. The following lemma controls the $\|\cdot\|_{\gamma,\infty}$-norm of the Fourier transform of $q_r/(1+q_r)$.

%{
%\color{red}
%To prove Proposition~\ref{prop:estimate-of-K-r-and-K-r-prime-reciprocal},
%we need uniform Fourier decay for $h/A_r$ and $\hbar/A_r$. Since both
%numerators are supported in $\operatorname{supp}(h)$, we only need to
%invert $A_r$ there. Choose a cutoff
%$\chi\in C_c^\infty(\reals\setminus\{0\};[0,1])$ with
%$\chi=1$ on $\operatorname{supp}(h)$ and set
%\[
%    q_r:=\chi(A_r-1),\qquad 1+q_r=1-\chi+\chi A_r.
%\]
%Thus $1+q_r$ agrees with $A_r$ on $\operatorname{supp}(h)$ and equals
%the unit of $\mathscr B^\gamma(\reals)$ outside
%$\operatorname{supp}(\chi)$.

%The next lemma uses the Banach algebra of
%Lemma~\ref{lem:banach-algebra-B-gamma-reals} to invert $1+q_r$ by
%perturbing the smooth, nonvanishing limit $1+q_0$. In the application,
%Proposition~\ref{prop:estimate-of-K-r-and-K-r-prime} bounds
%$\widehat{\chi A_r}$ at an exponent $\gamma_1\in(\gamma,1+\alpha)$,
%giving the same bound for $\widehat q_r$. Together with uniform
%convergence on the common compact support, this yields
%$q_r\to q_0$ in $\mathscr B^\gamma(\reals)$. The lemma then gives
%uniform Fourier decay for the compactly supported correction
%\[
%    (1+q_r)^{-1}-1=-\frac{q_r}{1+q_r}.
%\]
%Multiplying by $h$ and $\hbar$ in the same algebra gives the desired
%bounds.
%}

\begin{lemma} 
\label{lem:rmf-real-line-fourier-algebra}
Let $q_0\in C_c^\infty(\reals)$ satisfy
\begin{equation}\label{eq:uniform_bounded_away_from_0}
\inf_{s\in\reals}|1+q_0(s)|>0.
\end{equation}
Suppose that for some constants $r_0>0$, $\gamma_1>1$, and a compact set
$K\subset\reals$, we have a family of functions $\{q_r\}_{0<r\leq r_0}\subset C_c(\reals)$ with $\operatorname{supp}(q_r)\subset K$ for all $0<r\leq r_0$, such that
\begin{equation}
\label{eq:assumptions-on-qr}
    \|q_r-q_0\|_\infty \xrightarrow{r\downarrow 0} 0    
    \quad\text{and}\quad
    \sup_{0<r\le r_0}
    \|\widehat q_r\|_{\gamma_1,\infty}<\infty.
\end{equation}
Then, for any $\gamma\in(1,\gamma_1)$,  we can decrease $r_0>0$ so that 
\begin{equation}
\label{eq:rmf-real-line-uniform-inverse}
    \inf_{0 \le r\le r_0}
    \inf_{s\in\reals}|1+q_r(s)|>0
    \quad\text{and}\quad
    \sup_{0 \le r\le r_0}
    \left\|
        \widehat{\left(\frac{q_r}{1+q_r}\right)}
    \right\|_{\gamma,\infty}<\infty.
\end{equation}
\end{lemma}

\begin{proof}
The first part of \eqref{eq:rmf-real-line-uniform-inverse} follows immediately by \eqref{eq:uniform_bounded_away_from_0} and the uniform convergence in \eqref{eq:assumptions-on-qr}, with the adjustment of $r_0$ if necessary. To be precise, we have that 
\begin{equation*}
\liminf_{r\downarrow 0} \inf_{s\in\reals}|1+q_r(s)|=\inf_{s\in\reals}|1+q_0(s)|>0.
\end{equation*}

To show the second part of \eqref{eq:rmf-real-line-uniform-inverse}, we begin by writing
\begin{equation*}
    %\label{eq:q_r-over-1+q_r-transformation}
      \frac{q_r}{1+q_r} = 1 - B_r^{-1} \quad \text{with} \quad B_r:=(1+q_0)  \left( 1 + \frac{q_r-q_0}{1+q_0}  \right) .
\end{equation*}
Note that $q_r/(1+q_r)\in C_c(\reals)$. By Remark \ref{rmk:Banach_algebra} (ii), if $q_r/(1+q_r)\in \mathscr{B}^\gamma(\reals)$, then 
$$
 \left\| 1 - B_r^{-1}  \right\|_{\mathscr{B}^\gamma(\reals)} 
 = \left\| \frac{q_r}{1+q_r}   \right\|_{\mathscr{B}^\gamma(\reals)} = 
\operatorname{cst}_\gamma \left\|\widehat{\left(\frac{q_r}{1+q_r} \right)} \right\|_{\gamma,\infty}.  
$$
Hence, to prove the second assertion of
\eqref{eq:rmf-real-line-uniform-inverse},
it suffices to show that
$$
    \sup_{0\le r\le r_0}
    \|B_r^{-1}\|_{\mathscr B^\gamma(\reals)}
    <\infty.
$$

Indeed, in view of the formal expansion
\begin{equation}
    \label{eq:neumann-series-formally}
    B_r^{-1} = \frac{1}{1+q_0} \sum_{j=0}^\infty (-1)^j \left( \frac{q_r-q_0}{1+q_0} \right)^{j},
\end{equation}
we claim that  
\begin{equation}
  \frac{1}{1+q_0} \in \mathscr{B}^\gamma(\reals) \quad \text{and} \quad 
    \| q_r- q_0 \|_{\mathscr B^\gamma(\mathbb R)}
 =\operatorname{cst}_\gamma \left \|\widehat{q_r-q_0} \right \|_{\gamma,\infty}
 \xrightarrow{r\downarrow 0} 0.
 \label{eq:rmf-real-line-algebra-convergence}
\end{equation}
By \eqref{eq:rmf-real-line-algebra-convergence}
and the Banach algebra property, we may decrease
$r_0>0$ so that
$$
    \sup_{0\le r\le r_0}
    \left\|
        \frac{q_r-q_0}{1+q_0}
    \right\|_{\mathscr B^\gamma(\reals)}
    \le \frac12.
$$
Consequently, the Neumann series
\eqref{eq:neumann-series-formally} converges in
$\mathscr B^\gamma(\reals)$ and
$$
    \sup_{0\le r\le r_0}
    \|B_r^{-1}\|_{\mathscr B^\gamma(\reals)}
    \le
    \left\|\frac{1}{1+q_0}\right\|_
    {\mathscr B^\gamma(\reals)}
    \sum_{j=0}^\infty 2^{-j} <\infty,
$$
which proves the second assertion of
\eqref{eq:rmf-real-line-uniform-inverse}.

For the first statement in  \eqref{eq:rmf-real-line-algebra-convergence}, note that by Remark \ref{rmk:Banach_algebra}~(i),
$$
\frac{1}{1+q_0} = 1 - \frac{q_0}{1+q_0} \quad \text{and} \quad 
\frac{q_0}{1+q_0} \in C_c^\infty(\reals)\subset \mathscr{S}(\reals) \subset \mathscr{B}^\gamma(\reals).
$$
Hence, $(1+q_0)^{-1}\in \mathscr{B}^\gamma(\reals)$ since $\mathscr{B}^\gamma(\reals)$ is an algebra. 

It remains to bound $\Vert q_r - q_0 \Vert_{\mathscr{B}^\gamma(\reals)}$ in \eqref{eq:rmf-real-line-algebra-convergence}.
Since $q_0\in C_c^\infty(\reals)\subset \mathscr{B}^{\gamma_1}(\reals)$, we combine it with the uniform $\|\cdot\|_{\gamma_1,\infty}$-norm bound in \eqref{eq:assumptions-on-qr} to get
\begin{equation}
    \label{eq:hat-q_r-q_0-difference-sup-bound;1}
    \sup_{ 0\le r\le r_0} \left \Vert \widehat{q_r-q_0} \right \Vert_{\gamma_1,\infty}\leq \sup_{ 0\le r\le r_0} \left \Vert \widehat q_r \right \Vert_{\gamma_1,\infty} + \left \Vert \widehat q_0 \right \Vert_{\gamma_1,\infty} < \infty.
\end{equation}
Next, we apply the uniform convergence in \eqref{eq:assumptions-on-qr} to obtain
\begin{equation}
    \label{eq:hat-q_r-q_0-difference-infinite-norm-bound;2}
    \left\Vert \widehat{q_r-q_0} \right \Vert_\infty \leq \frac{1}{2\pi} \Vert  q_r-q_0  \Vert_{1} \le \frac{ |K| }{2\pi}  \Vert  q_r-q_0  \Vert_\infty \xrightarrow{r\downarrow 0} 0.
\end{equation}
For any $c>0$, by \eqref{eq:hat-q_r-q_0-difference-sup-bound;1} and    \eqref{eq:hat-q_r-q_0-difference-infinite-norm-bound;2}, we have that
\begin{align*}
     \left \|\widehat{q_r -q_0} \right \|_{\gamma,\infty} \le & \sup_{|s|\le c} (1+|s|)^\gamma \left|\widehat{(q_r-q_0)}(s) \right| + \sup_{|s| > c} (1+|s|)^\gamma \left|\widehat{(q_r-q_0)}(s) \right| \\
     \le & (1+c)^\gamma \left \|\widehat{q_r -q_0} \right \|_\infty
      + \frac{\sup_{ 0 \le r \le r_0} \left \Vert \widehat{q_r-q_0} \right \Vert_{\gamma_1,\infty}}{(1+c)^{\gamma_1-\gamma}}=:B_{c,r}.
\end{align*}
Thus  $\lim_{r\downarrow 0}  \left \|\widehat{q_r -q_0} \right \|_{\gamma,\infty} \leq  \lim_{c\uparrow  \infty} \lim_{r\downarrow 0} B_{c,r} =0$, which completes the proof.
\end{proof}

As mentioned ahead of the statement of Lemma \ref{lem:rmf-real-line-fourier-algebra}, we shall verify conditions \eqref{eq:uniform_bounded_away_from_0} and \eqref{eq:assumptions-on-qr} for $q_r=\chi(A_r-1)$ with $\chi$ being specified later. As a preliminary, we control $A_r$ in the following proposition. 

\begin{proposition} 
\label{prop:estimate-of-K-r-and-K-r-prime}
Recall $h$ from \eqref{eq:shell-function-h}. There exists some $r_0 >0$, such that 
\begin{equation}
\label{eq:rmf-annular-estimate;1}
    \inf_{0 \le  r\le r_0}
    \inf_{s\in\operatorname{supp}(h)}
    |A_r(s)|>0.
\end{equation}
Furthermore, for any fixed $\gamma\in (1,1+\alpha)$ and $\phi\in C_c^\infty(\reals)$, there exists $C>0$ such that 
\begin{equation}
    \label{eq:rmf-annular-estimate;2}
       \left|\widehat{\phi A_r}(\xi)\right|
    \le C (1+|\xi|)^{-\gamma}, \quad \text{for any}~0<r\le r_0~\text{and}~\xi \in \reals.
\end{equation}
\end{proposition}

\begin{proof}
Note that $ \operatorname{supp}(h)  \subsetneqq\{s\in\reals:1/2<|s|<2\}$. By Lemma \ref{lem:singularity-of-P-near-one}, $A_0$ does not vanish on $\reals\setminus\{0\}$, and the locally uniform convergence $A_r\to A_0$ on $\reals\setminus\{0\}$ gives
\eqref{eq:rmf-annular-estimate;1}.  

Then we turn to the proof of \eqref{eq:rmf-annular-estimate;2}. For brevity, we set 
\[
    \ell_r:=r^\alpha L(1/r),
    \quad
    \delta:=1+\alpha-\gamma\in(0,\alpha)
    \quad\text{and}\quad
    F_\phi:=\widehat\phi.
\]
The identity $1-\cP(e^{irs})
    =
    \sum_{m\ge1}p_m(1-e^{irms})$ gives
\begin{equation}
\label{eq:rmf-general-kernel-identity}
    \widehat{\phi A_r}(\xi)
    =
    \frac1{\ell_r}
    \sum_{m\ge1}p_m
    \bigl[F_\phi(\xi)-F_\phi(\xi-rm)\bigr].
\end{equation}
Since $F_\phi,F_\phi'\in\mathscr S(\reals)$, we obtain from the mean value theorem that
\begin{equation}
\label{eq:F-phi-difference-bound}
    |F_\phi(\xi)-F_\phi(\xi-rm)|
    \le C\min\{rm,1\}.
\end{equation}

For $|\xi|\le2$, by the boundedness of $|\xi|$, and the bounds
\eqref{eq:rmf-truncated-sums} and \eqref{eq:F-phi-difference-bound}, we have that
\begin{align*}
\left|\widehat{\phi A_r}(\xi)\right|
 \le 
\frac{C_1}{\ell_r} \left( r \sum_{rm \le 1} mp_m +  \sum_{rm > 1} p_m \right) 
    \leq   C_2 (1+|\xi|)^{-\gamma}.
\end{align*}

It remains to prove \eqref{eq:rmf-annular-estimate;2} for  $|\xi| > 2$.
To this end, we write 
$$
 \left| \widehat{\phi A_r}(\xi) \right|
 \leq \frac{1}{\ell_r} \left( \sum_{rm\le |\xi|/2}  +  \sum_{rm > |\xi|/2} \right) p_m
   \left| F_\phi(\xi)-  F_\phi (\xi-rm)\right|.
$$ 
On $\{rm\le |\xi|/2\}$, $\frac12|\xi|\leq|\xi-rm|\leq\frac32|\xi|$. Hence, The mean value theorem together with $F_\phi,F'_\phi\in\mathscr S(\reals)$ implies
\[
    |F_\phi(\xi)-F_\phi(\xi-rm)|\leq rm\sup_{\frac12|\xi|\leq|\eta|\leq\frac32|\xi|} |F'_\phi(\eta)|
    \le
    C_3 rm(1+|\xi|)^{-2}.
\]
By \eqref{eq:rmf-truncated-sums} and Potter's bound, we obtain
\begin{align*}
\frac1{\ell_r}
\sum_{rm\le|\xi|/2}
p_m|F_\phi(\xi)-F_\phi(\xi-rm)|&\le 
C_3(1+|\xi|)^{-2}
\frac{r}{\ell_r}
\left(\frac{|\xi|}{2r}\right)^{1-\alpha}
L\left(\frac{|\xi|}{2r}\right)\\
& 
 \le
C_4(1+|\xi|)^{-2}
|\xi|^{1-\alpha+\delta} 
\le
C_5(1+|\xi|)^{-\gamma}.
\end{align*}
On $\{rm > |\xi|/2\}$, we write
\begin{align*}
&\frac1{\ell_r}
\sum_{rm>|\xi|/2}
p_m|F_\phi(\xi)-F_\phi(\xi-rm)|\\
& \le  
\frac{|F_\phi(\xi)|}{\ell_r}
\sum_{rm>|\xi|/2}p_m
+
\sum_{rm>|\xi|/2}
\frac{p_m}{\ell_r}|F_\phi(\xi-rm)|=:I_1+I_2.
\end{align*}
By \eqref{eq:rmf-truncated-sums}, Potter's bound and $F_\phi\in\mathscr{S}(\reals)$, we bound the term $I_1$ by
$$
I_1
\le
C_6(1+|\xi|)^{-2}
|\xi|^{-\alpha}
\frac{L(|\xi|/(2r))}{L(1/r)} 
\le
C_7(1+|\xi|)^{-2}
|\xi|^{-\alpha+\delta} 
\le
C_8(1+|\xi|)^{-\gamma}.
$$
For the term $I_2$, note that
$rm>|\xi|/2>1$. Again, by Potter's bound, we have
$$ 
\frac{p_m}{\ell_r}
=
r(rm)^{-1-\alpha}
\frac{L(m)}{L(1/r)} \le 
C_9 r(rm)^{-1-\alpha+\delta} 
\le
C_{10} r|\xi|^{-\gamma}.
$$
The proof is now completed by
\begin{align*}
     I_2 \leq &  C_{11} r |\xi|^{-\gamma} 
       \sum_{rm\ge1} (1+|\xi-rm|)^{-2}  
       \leq   C_{12}  |\xi|^{-\gamma}  \int_0^\infty \frac{r }{(1+rx)^2} \, \dd x \leq C_{13} (1+|\xi|)^{-\gamma}. 
\end{align*}
\end{proof}

Now we have all the ingredients for proving Proposition \ref{prop:estimate-of-K-r-and-K-r-prime-reciprocal}.
\begin{proof}[Proof of
Proposition~\ref{prop:estimate-of-K-r-and-K-r-prime-reciprocal}]
Recall $g,h$ from \eqref{eq:bump-function-g} and \eqref{eq:shell-function-h}. Fix $\gamma_1\in(\gamma,1+\alpha)$ and set
\[
    \chi(s)
    :=
    g(s/2)-g(4s)
    =
    h(s/2)+h(s)+h(2s).
\]
Then $\chi:\reals\to[0,1]$ is $C_c^\infty$ with  $\chi =1$ on $\{s:1/2-s_0/4\leq|s|\leq2+2s_0\}\supsetneqq\operatorname{supp}(h)$.

To apply Lemma~\ref{lem:rmf-real-line-fourier-algebra}, let us take $K:=\operatorname{supp}(\chi)$ define
$$
    q_r(s):=\chi(s)\left[A_r(s)-1\right], \quad\text{for}~0\le r\le r_0.
$$
It follows that  $\operatorname{supp}(q_r)
    \subset K$ for all $r$ and that $K$ is compact and bounded away from the origin. Thus,  
    $\|q_r-q_0\|_\infty \xrightarrow{r\downarrow 0} 0$ because of the local  uniformity of $A_r\xrightarrow{r\downarrow 0} A_0$. It remains to verify conditions \eqref{eq:uniform_bounded_away_from_0} and the second part of \eqref{eq:assumptions-on-qr}.

\begin{itemize}\itemsep -2pt
\item For \eqref{eq:uniform_bounded_away_from_0}, first note that $q_0\in C_c^\infty(\reals)$ obviously, and 
$$
m_0:= \inf_{s\in K} \operatorname{Re} A_0(s) = \inf_{s\in K}
\frac{\Gamma(1-\alpha)}{\alpha}
|s|^\alpha
\cos\left(\frac{\pi\alpha}{2}\right) >0.
$$
Write $1+q_0=1-\chi+\chi A_0$ and we obtain
$$
 \operatorname{Re}[1+q_0(s)]
=
1-\chi(s)+\chi(s)\operatorname{Re}A_0(s) 
\ge 
\min\{1,m_0\}>0, \quad \forall \, s\in \reals.
$$
Consequently, $\inf_{s\in\reals}|1+q_0(s)|\ge \inf_{s\in\reals} \operatorname{Re}[ 1+q_0(s)] >0.$
\item For the uniform $\|\cdot\|_{\gamma_1,\infty}$-norm assumption in \eqref{eq:assumptions-on-qr}, we have 
$$
    h_\lambda(s):=h(\lambda s), \quad  
     \lambda \in \Lambda:=\Big\{\frac12,1,2\Big\} 
     \implies 
      \widehat q_r
    =
    \sum_{\lambda\in\Lambda}\widehat{h_\lambda A_r}
    -
    \sum_{\lambda\in\Lambda}\widehat{h_\lambda}.
$$
Applying Proposition~\ref{prop:estimate-of-K-r-and-K-r-prime}  with
exponent $\gamma_1$ and $\phi=h_\lambda$ for $\lambda\in\Lambda$, there exists $r_0>0$, such that
    $\max_{\lambda\in\Lambda}
    \sup_{0<r\le r_0}
    \|\widehat{h_\lambda A_r}\|_{\gamma_1,\infty}<\infty$.
Since each $h_\lambda \in \mathscr S(\reals)$, it follows $\widehat{h_\lambda}  \in \mathscr S(\reals) \subset \mathscr{B}^\gamma(\reals)$, and thus
$\sup_{0<r\le r_0}
    \|\widehat q_r\|_{\gamma_1,\infty}<\infty$.
\end{itemize}
Now by Lemma~\ref{lem:rmf-real-line-fourier-algebra}, for any $\gamma\in(1,\gamma_1)$, we have
\begin{equation}
\label{eq:uniform-bound-of-quotient-fourier-transform}
\sup_{0<r\le r_0}
\left\|
    \widehat{\left(\frac{q_r}{1+q_r}\right)}
\right\|_{\gamma,\infty}<\infty. 
\end{equation}

Note that  $\chi=1$ on $\operatorname{supp}(h)$, and we have
$A_r= 1+q_r$ on $\operatorname{supp}(h)$. Hence, 
\[
 \frac{h}{A_r}
 =\frac{h}{1+q_r}
 =h\left( 1- \frac{q_r}{1+q_r} \right) 
 \quad \text{and} \quad 
 \frac{\hbar}{A_r}
 =\frac{\hbar}{1+q_r}
 =\hbar\left( 1- \frac{q_r}{1+q_r} \right).
\]
Taking Fourier transforms gives
\[
 \widehat{\left(\frac{h}{A_r}\right)}
 =\widehat h-\widehat h* \widehat{\left( \frac{q_r}{1+q_r} \right)}  \quad \text{and} \quad 
  \widehat{\left(\frac{\hbar}{A_r}\right)}
 =\widehat \hbar -\widehat\hbar * \widehat{\left( \frac{q_r}{1+q_r} \right)}.
\]
Since $\widehat h, \widehat{\hbar} \in \mathscr S(\reals)$, the convolution bound
\eqref{eq:rmf-real-line-convolution-bound} gives
\[
 \sup_{0<r<r_0}
 \left(
  \left\|\widehat{\left(\frac{h}{A_r}\right)}
        \right\|_{\gamma,\infty}
  +
  \left\|\widehat{\left(\frac{\hbar}{A_r}\right)}
        \right\|_{\gamma,\infty}
 \right)<\infty,
\]
which implies \eqref{eq:rmf-localized-inverse}.
\end{proof}

\subsubsection{Proof of Theorem~\ref{thm:regularities-r.m.f.}}
\label{subsubsec:proof-rmf-regularity}

\begin{proof}[Proof of   Theorem~\ref{thm:regularities-r.m.f.}]
Fix $\delta\in(0,\alpha)$. The case $k=0$ is trivial. Recall the asymptotics of $u_n$ from \eqref{eq:local_limit_renew}, and we deal with the cases $k>n$ and $1\le k \le n$ separately.

For $k>n$, choose $\eta_0\in(0,1-\alpha)$ such that $\alpha-1+\eta_0<0$. Potter's bound and \eqref{eq:local_limit_renew} give
\[
    \frac{u_{n+k}}{u_n}
    \le
    C_1\left(\frac{n+k}{n}\right)^{\alpha-1+\eta_0}
    \le C_1, \quad \text{for any}~1 \le n < k.
\]
Since $k/n>1$, it follows that
$$
    |u_{n+k}-u_n|
     \le u_{n+k}+u_n 
    <
    (1+C_1) u_n
    \left(\frac{k}{n}\right)^\delta.
$$

It remains to consider $1\le k\le n$. Recall the decomposition of $|u_{n+k}-u_n|$ from \eqref{eq:decompose_difference_u} and we shall apply Theorem~\ref{thm:rmf-dyadic-estimates}. Choose $\eps\in(0,\alpha)$ and decrease $r_0$ so that Theorem~\ref{thm:rmf-dyadic-estimates} applies. Since $0<\delta<1$, $\min\{kr,1\}\le(kr)^\delta$. Therefore, \eqref{eq:estimate-of-u-r-difference} yields
\begin{equation}
\label{eq:rmf-block-sum-in-regularity-proof}
\begin{aligned}
\sum_{r\in\dyadicset}
\left|u_{n+k}^{(r)}-u_n^{(r)}\right|
&\le
C_2 k^\delta
\sum_{r\in\dyadicset}
\frac{r^{1-\alpha+\delta}}
     {L(1/r)(1+nr)^{1+\eps}}.
\end{aligned}
\end{equation}
Next, we choose $ 0<\eta<
    \min\{1-\alpha+\delta,\,
          \alpha+\eps-\delta\}$.
By Potter's bound,
\[
    \frac{L(n)}{L(1/r)}
    \le
    C_3\max\{(nr)^\eta,(nr)^{-\eta}\},
    \quad\text{for any}~n\in\NN~\text{and}~r\in\dyadicset.
\]
Combining the above with \eqref{eq:local_limit_renew}, we further bound \eqref{eq:rmf-block-sum-in-regularity-proof} by
\begin{align*}
& \sum_{r\in\dyadicset}
\left|u_{n+k}^{(r)}-u_n^{(r)}\right| \\
\le &
C_4 u_n\left(\frac{k}{n}\right)^\delta
\sum_{r\in\dyadicset}
\frac{(nr)^{1-\alpha+\delta}
      \max\{(nr)^\eta,(nr)^{-\eta}\}}
     {(1+nr)^{1+\eps}}\\
\le &
C_5 u_n\left(\frac{k}{n}\right)^\delta
\left[
    \sum_{\substack{r\in\dyadicset\\nr\le1}}
        (nr)^{1-\alpha+\delta-\eta}
    +
    \sum_{\substack{r\in\dyadicset\\nr>1}}
        (nr)^{\delta-\alpha-\eps+\eta}
\right] \\
\le & C_5 u_n
 \left(\frac{k}{n}\right)^\delta
 \left[
 \sum_{j=0}^\infty \left(\frac{1}{2}\right)^{ (1-\alpha+\delta-\eta)j }   
 + \sum_{j=0}^\infty 2^{(\delta-\alpha-\eps+\eta)j} \right] < C_6 u_n\left(\frac{k}{n}\right)^\delta,
\end{align*}
where the last inequality is due to $1-\alpha+\delta-\eta>0$ and  
 $\delta-\alpha-\eps+\eta<0$.

Finally, we bound  $|R_{n}-R_{n+k}|$ with $1\le k\le n$.  Since $n+k\ge n$,
\eqref{eq:estimate-of-R-n} gives
$$
    |R_{n+k}-R_n|
    \le
    C_7 n^{-1-\eps}.
$$
Since $\alpha+\eps-\delta>0$, Potter's bound yields $L(n)\le C_8 n^{\alpha+\eps-\delta}$. Thus, by $k\ge 1$, 
$$
|R_{n+k}-R_n|\le  C_7 \frac{n^{\alpha-1-\delta}}{n^{\alpha +\eps-\delta}} \le  C_9 \frac{n^{\alpha-1-\delta}}{L(n)} k^\delta \le  C_{10} u_n
 \left(\frac{k}{n}\right)^\delta,
$$
which completes the proof of \eqref{eq:rmf-increment-estimate}.
\end{proof}

\subsection{Potential kernel asymptotics}
\label{subsec:potential-kernel-asymptotics}
For $\varrho\in\{\tau,\sigma\}$ and $z\in \mathbb{D}$, we define generating functions $$
\cP_\varrho(z):=\sum_{n=1}^\infty p_\varrho(n) z^n 
\quad \text{and} \quad 
\cU_\varrho(z):=\sum_{n\ge0}u_\varrho(n)z^n
        =\frac{1}{1-\cP_\varrho(z)}. 
$$
Since we have established various technical results in Section~\ref{subsec:rmf-regularity}, the proof of Theorem~\ref{thm:potential-kernel-unit-increment-regularity} is considerably  simpler.

\subsubsection{Fourier integral representation~(ii)}
\label{subsubsec:fourier-integral-repsentation-potential-kernel}

For \(m\in\NN_0\), the absolute convergence established in
Corollary~\ref{cor:potential-kernel-well-defined} allows us to subtract
the series for \(\mathpzc d(m)\) and
\(\mathpzc d(m+1)\) term by term. Thus,
\begin{equation}
\label{eq:shift-increment-series}
    \mathpzc d(m+1)-\mathpzc d(m)
    =
    \sum_{\ell\ge0}u_\sigma(\ell)
    \bigl[
        u_\tau(m+\ell)-u_\tau(m+\ell+1)
    \bigr],
\end{equation}
and the series on the right-hand side is absolutely convergent. 

To establish a Fourier integral representation,  
we define for each $t\in \torus \setminus \{0\}$
\begin{equation}
\label{eq:joint-characteristic-generating-function}
    \mathcal J(t)
    :=
    (1-e^{-it})
    \cU_\tau(e^{it})
    \cU_\sigma(e^{-it})
    =
    \frac{1-e^{-it}}
    {
        [1-\cP_\tau(e^{it})]
        [1-\cP_\sigma(e^{-it})]
    },
\end{equation}
and assign \(\mathcal J(0)\) arbitrarily. The factor \(1-e^{-it}\) arises due to the unit increment $\zd(m+1) - \zd(m)$, which also compensates the combined power singularity of $1-\cP_\tau$ and $1-\cP_\sigma$ near $t=0$ under the criticality restriction $\alpha+\beta=1$.

We now verify the Fourier integral representation for $\zd(m+1)-\zd(m)$ via $\mathcal{J}(t)$.

\begin{proposition}[Fourier integral representation]
\label{prop:overshoot-fourier-integral-representation}
The function  $\mathcal J \in L^1(\torus)$  and
\begin{equation}
\label{eq:shift-increment-fourier-identity}
    \mathpzc d(m+1)-\mathpzc d(m)
    =
    \frac1{2\pi}
    \int_{-\pi}^{\pi}
    e^{-imt}\mathcal J(t)\,\dd t,
    \qquad\text{for}~m\in\NN_0.
\end{equation}
\end{proposition}

\begin{proof}
For \(0<q<1\), we define
\[
    \mathcal J^{(q)}(t)
    :=
    (1-e^{-it})
    \cU_\tau(e^{it})
    \cU_\sigma(qe^{-it}).
\]
Note that 
$$
\cU_\sigma(qe^{-it})
    =
    \sum_{\ell\ge0}
    q^\ell u_\sigma(\ell)e^{-i\ell t}
    \quad \text{with} \quad 
     \sum_{\ell\ge0}q^\ell u_\sigma(\ell)
    \le
    \sum_{\ell\ge0}q^\ell
    =
    \frac1{1-q}, 
$$
and $\cU_\tau(e^{it})\in L^1(\torus)$ by Proposition~\ref{prop:integrable-singularity-and-fourier-inversion}.
Therefore, \(\mathcal J^{(q)}\in L^1(\torus)\) for each $q\in (0,1)$ and the Fourier inversion gives
\begin{equation}
\label{eq:fourier-inversion-for-Jq}
    \frac1{2\pi}
    \int_{-\pi}^{\pi}
    e^{-imt}\mathcal J^{(q)}(t)\,\dd t
    =
    \sum_{\ell\ge0}
    q^\ell u_\sigma(\ell)
    \left[
        u_\tau(m+\ell)-u_\tau(m+\ell+1)
    \right].
\end{equation}

Fix $ 0<\delta<\min\{\alpha,\beta\}$. Then, uniformly for all $0<q<1$  and  $0<|t|\le\pi$, \eqref{eq:singularity-bound-generating-function-U} yields
\[
    \left|\cU_\tau(e^{it})\right|
    \le
    C_1|t|^{-\alpha-\delta} 
    \quad \text{and} \quad 
    \left|\cU_\sigma(qe^{-it})\right|
    \le
    C_1|t|^{-\beta-\delta}.
\]
Since
\(\alpha+\beta=1\) and
\(\lvert1-e^{-it}\rvert\le |t|\), we therefore obtain
\begin{equation}
    \label{eq:singularity-bound-generating-function-J}
   \left|\mathcal J^{(q)}(t)\right|
    \le
    C_2|t|^{-2\delta},   
 \quad \text{for any}~0<|t|\le\pi~\text{and}~0<q<1.
\end{equation}
Note that $2\delta<1$ by $\alpha+\beta=1$, and the $q$-independent majorant $C_2|t|^{-2\delta}$  is integrable.
Letting $q\uparrow 1 $ in \eqref{eq:singularity-bound-generating-function-J} gives $\mathcal{J}\in L^1(\torus)$. Finally, by dominated convergence and absolute convergence respectively,  we get  \eqref{eq:shift-increment-fourier-identity}
by letting $q\uparrow 1 $ in \eqref{eq:fourier-inversion-for-Jq}, i.e., 
\begin{align*}
  \frac1{2\pi}
    \int_{-\pi}^{\pi}
    e^{-imt}\mathcal J(t)\,\dd t 
    = &  \lim_{q\uparrow1}
    \frac1{2\pi}
    \int_{-\pi}^{\pi}
    e^{-imt}\mathcal J^{(q)}(t)\,\dd t \\
    = &  \lim_{q\uparrow1}  
    \sum_{\ell\ge0}
    q^\ell u_\sigma(\ell)
    \left[
        u_\tau(m+\ell)-u_\tau(m+\ell+1)
    \right] \\
    = &  \sum_{\ell\ge0}
   u_\sigma(\ell)
    \left[
        u_\tau(m+\ell)-u_\tau(m+\ell+1)
    \right].
\end{align*}
\end{proof}

\subsubsection{Dyadic decomposition~(ii)}
\label{subsubsec:dyadic-decomposition-(ii)}

We begin by recalling the bump function \(g\), the shell function $h(s):=g(s)-g(2s)$ and the dyadic set $\dyadicset = \{r_j=2^{-j}r_0:j\in\NN_0\}$
from \eqref{eq:bump-function-g},
\eqref{eq:shell-function-h}  and \eqref{eq:dyadic-set} respectively. For
\(t\ne0\), we also recall the telescoping identities
$$
    \sum_{j=0}^{N}h(t/r_j)
    =
    g(t/r_0)-g(t/r_{N+1}) \implies  \sum_{j\ge0}h(t/r_j)=g(t/r_0), \quad \text{as } N\to\infty. 
$$

Since $\mathcal J\in L^1(\torus)$,  the dominated convergence therefore decomposes 
\eqref{eq:shift-increment-fourier-identity} 
into 
\begin{equation}
\label{eq:dyadic-decomposition-potential-kernel-increment}
    \mathpzc d(m+1)-\mathpzc d(m)
    =
    \Delta_m+\sum_{j\ge0}\Delta_m^{(r_j)},
    \qquad\text{for}~m\in\NN_0,
\end{equation}
where
\begin{equation}
\label{eq:dyadic-decomposition-potential-kernel-away-approaching}
\begin{aligned}
    \Delta_m
    &:=
    \frac1{2\pi}
    \int_{-\pi}^{\pi}
    e^{-imt}
    \left[
        1-g\left(\frac{t}{r_0}\right)
    \right]
    \mathcal J(t)\,\dd t,
    \\
    \Delta_m^{(r)}
    &:=
    \frac1{2\pi}
    \int_{-\pi}^{\pi}
    e^{-imt}
    h\left(\frac{t}{r}\right)
    \mathcal J(t)\,\dd t,
    \qquad 0<r\le r_0.
\end{aligned}
\end{equation}
We have the following bounds for \eqref{eq:dyadic-decomposition-potential-kernel-away-approaching}.

\begin{proposition} 
\label{prop:potential-kernel-dyadic-estimates}
Fix $ 0 <\eps < \min\{\alpha,\beta\}$.
Decreasing $r_0>0$ if necessary, there exists $C>0$ such that, for all $m\in \NN_0$ and  $0<r\le r_0$,
\begin{align}
    & |\Delta_m|
    \le
    C(1+m)^{-1-\eps},
    \label{eq:shift-increment-away-zero}
    \\
    & \left|\Delta_m^{(r)} \right|
    \le
    C\frac{r}{L_\rho(1/r)}
    (1+mr)^{-1-\eps}, \quad\text{where}~L_\rho(x):= L_\tau(x) L_\sigma(x).
    \label{eq:shift-increment-dyadic-approaching-zero}
\end{align}
\end{proposition}

\begin{proof}[Proof of  \eqref{eq:shift-increment-away-zero} in Proposition~\ref{prop:potential-kernel-dyadic-estimates}]  
As in the proof of \eqref{eq:estimate-of-R-n}, let us define 
$$
    \Pi(t):=1-g(t/r_0),
    \qquad\text{for}~t\in[-\pi,\pi].
$$
We shall apply Proposition~\ref{prop:polynomial-decay-wiener}. 
Note that $\Pi$ vanishes in a neighborhood of the origin. We extend $\Pi$ to a  $2\pi$-periodic function on \(\reals\). The extension is smooth because
\((2-s_0)r_0<\pi\).
Next we choose an even $2\pi$-periodic $C^\infty$-function $\Theta:\reals\to[0,1]$ such that 
$$
\Theta = 
\begin{cases}
    0, \quad & \text{ near } 0, \\
    1, \quad & \text{ on } \operatorname{supp}(\Pi).
\end{cases} 
$$
Then we have the following identity
$$
 \Pi(t)\mathcal J(t)
    =
    \Pi(t)(1-e^{-it})
    \left[
        \Theta(t)\cU_\tau(e^{it})
    \right]
    \left[
        \Theta(t)\cU_\sigma(e^{-it})
    \right].
$$
Since $1+\eps < \min\{ 1+\alpha,1+\beta\}$, applying Proposition~\ref{prop:polynomial-decay-wiener} to $\Theta$ gives 
$$
\Theta(t) \cU_\tau(e^{it})
    \in \mathscr A^{1+\eps}(\mathbb T) 
    \quad \text{and} \quad 
\Theta(t) \cU_\sigma(e^{-it})
\in \mathscr A^{1+\eps}(\mathbb T).
$$
Therefore $\Pi \mathcal{J} \in  \mathscr A^{1+\eps}(\mathbb T)$ 
since $\mathscr A^{1+\eps}(\mathbb T)$ is an algebra. 
Note that the  $m$-th Fourier coefficient of $\Pi \mathcal{J}$ is exactly  $\Delta_m$. Therefore, we get \eqref{eq:shift-increment-away-zero} from the definition of $\mathscr{A}^{1+\eps}(\torus)$. 
\end{proof}

To prove \eqref{eq:shift-increment-dyadic-approaching-zero}, we first deal with the dyadic integrals approaching the origin. For
\(r>0\) and \(s\ne0\), define
\begin{equation}
\label{eq:singularity-near-zero-A-r-tau-and-sigma}
    A_{\tau,r}(s)
    :=
    \frac{1-\cP_\tau(e^{irs})}
         {r^\alpha L_\tau(1/r)} 
    \quad \text{and} \quad 
    A_{\sigma,r}^{-}(s)
    :=
    \frac{1-\cP_\sigma(e^{-irs})}
         {r^\beta L_\sigma(1/r)}.
\end{equation}
To apply Lemma~\ref{lem:singularity-of-P-near-one}, note that the
slowly varying functions associated with \(\tau\) and \(\sigma\)
are respectively \(\alpha L_\tau\) and \(\beta L_\sigma\). Hence, as $r\downarrow 0$, we get the following local  uniform convergence on \(\reals\setminus\{0\}\):
\begin{equation}
\label{eq:shift-increment-symbol-limits}
\begin{aligned}
    A_{\tau,r}(s)
    &\longrightarrow
    A_{\tau,0}(s)
    :=
    \Gamma(1-\alpha)(-is)^\alpha,
    \\
    A_{\sigma,r}^{-}(s)
    &\longrightarrow
    A_{\sigma,0}^{-}(s)
    :=
    \Gamma(1-\beta)(is)^\beta,
\end{aligned}
\end{equation}
with $(-is)^\alpha
    =
    |s|^\alpha
    e^{-i\pi\alpha\operatorname{sign}(s)/2}$
and $(is)^\beta
    =
    |s|^\beta
    e^{i\pi\beta\operatorname{sign}(s)/2}$.

For \(0<r\le r_0\), with the shell function $h$, we define
\begin{equation}
\label{eq:M_r(s)}
    M_r(s)
    :=
    \begin{cases}
    \displaystyle
    \frac{h(s)(1-e^{-irs})}
         {rA_{\tau,r}(s)A_{\sigma,r}^{-}(s)},
    & s\in\operatorname{supp}(h),
    \\[7pt]
    0,
    & s\notin\operatorname{supp}(h).
    \end{cases}
\end{equation}
By Proposition~\ref{prop:estimate-of-K-r-and-K-r-prime}, we can choose $r_0>0$ sufficiently small so that $A_{\tau,r} A^-_{\sigma,r}$ 
 in \eqref{eq:M_r(s)} are uniformly bounded away from
zero on $\operatorname{supp}(h)$. By a change of variables $t=rs$ and noting that $\operatorname{supp}(h)\subseteq(-\pi/r,\pi/r)$, it follows that 
\begin{equation}
\label{eq:shift-increment-block}
    \Delta_m^{(r)}
    =
    \frac{r}{L_\rho(1/r)}
    \widehat{M_r}(mr),
    \qquad
    m\in\NN_0,\quad 0<r\le r_0.
\end{equation}
Then we have the following estimates for $M_r$.

\begin{proposition}
\label{prop:potential-kernel-dyadic-approaching-origin}
\begin{itemize}
\item[\rm(i)] Define
\begin{equation*}
M_0:=h\Phi\quad\text{with}\quad 
    \Phi(s)
    :=
    \frac{\one_{\reals \setminus \{0\}} (s) e^{i\pi\alpha\operatorname{sign}(s)}}
         {\Gamma(1-\alpha)\Gamma(1-\beta)}.
\end{equation*}
The following two convergences are uniform for $s\in\reals$ as $r\downarrow0$:
\begin{equation}
\label{eq:two-uniform-convergences-M_r}
M_r\to M_0\quad\text{and}\quad
\widehat{M_r}\to\widehat{M_0}.   
\end{equation}

\item[\rm(ii)]
Fix $1<\gamma<1+\min\{\alpha,\beta\}$. Decreasing \(r_0\) if necessary, there exists $C>0$ such
that
\begin{equation}
\label{eq:shift-increment-uniform-kernel}
    \left|\widehat{M_r}(\xi) \right|
    \le
    C(1+|\xi|)^{-\gamma},
    \quad\text{for all } 0 \le r\le r_0~\text{and}~\xi\in\reals.
\end{equation}
\end{itemize}
\end{proposition}

The bound \eqref{eq:shift-increment-dyadic-approaching-zero} is an immediate consequence of Proposition~\ref{prop:potential-kernel-dyadic-approaching-origin}, whose proof is postponed until after the proof of \eqref{eq:shift-increment-dyadic-approaching-zero}.

\begin{proof}[Proof of \eqref{eq:shift-increment-dyadic-approaching-zero} in Proposition~\ref{prop:potential-kernel-dyadic-estimates}]
Take $\gamma=1+\eps$ in Proposition~\ref{prop:potential-kernel-dyadic-approaching-origin}~(ii). Then by  \eqref{eq:shift-increment-block} and \eqref{eq:shift-increment-uniform-kernel}, it directly follows that
$$
    |\Delta_m^{(r)}|
    =
    \frac{r}{L_\rho(1/r)}
    \left|\widehat{M_r}(mr) \right|
    \le
    C\frac{r}{L_\rho(1/r)}
    (1+mr)^{-1-\eps}, \quad\text{for any}~m \in \NN_0~\text{and}~0<r\le r_0.
$$
\end{proof}

Now we prove Proposition~\ref{prop:potential-kernel-dyadic-approaching-origin}.
\begin{proof}[Proof of Proposition~\ref{prop:potential-kernel-dyadic-approaching-origin}]
\textit{Part (i).}
Since $\operatorname{supp}(h)$ is bounded and excludes a neighborhood of the origin, as $r\downarrow0$, we have the uniform convergence
$$
    \frac{1-e^{-irs}}{r}\longrightarrow is, \quad \text{on}~\operatorname{supp}(h). 
$$
Together with the local uniformity in \eqref{eq:shift-increment-symbol-limits} and $\alpha+\beta=1$, we obtain the uniform convergence 
$$
    M_r(s)\longrightarrow
    h(s)  
    \frac{is}
    {
        \Gamma(1-\alpha)\Gamma(1-\beta)
        (-is)^\alpha(is)^\beta
    } = h(s) \Phi(s),\quad\text{on}~\operatorname{supp}(h).
$$
Consequently, the convergence $M_r\xrightarrow{r\downarrow 0} M_0$ is uniform on $\reals$. With respect to the Fourier transform, it suffices to note that 
$$
\sup_{\xi\in\reals}
\left|
    \widehat{M_r}(\xi)-\widehat{M_0}(\xi)
\right|
\le
\frac1{2\pi}
\|M_r-M_0\|_{L^1(\reals)}
   \le
\frac{|\operatorname{supp}(h)|}{2\pi}
\|M_r-M_0\|_\infty
\xrightarrow{r\downarrow 0} 0,
$$
and we get \eqref{eq:two-uniform-convergences-M_r}.

\textit{Part(ii).}
We follow the proof strategy of
Proposition~\ref{prop:estimate-of-K-r-and-K-r-prime-reciprocal}. Recall the enlarged cutoff
\[
    \chi(s)
    :=
    g(s/2)-g(4s)
    =
    h(s/2)+h(s)+h(2s).
\]
For \(0\le r\le r_0\), we define 
 $$
    q_{\tau,r}(s)
    :=
    \chi(s)\bigl[A_{\tau,r}(s)-1\bigr] 
    \quad \text{and} \quad 
    q_{\sigma,r}^{-}(s)
    :=
    \chi(s)\bigl[A_{\sigma,r}^{-}(s)-1\bigr].
$$
By following the same proof of \eqref{eq:uniform-bound-of-quotient-fourier-transform}, we have that 
\begin{equation}
\label{eq:potential-kernel-localized-inverses}
\begin{aligned}
\sup_{0<r\le r_0}
\left[
    \left\|
        \widehat{\left(
            \frac{q_{\tau,r}}{1+q_{\tau,r}}
        \right)}
    \right\|_{\gamma,\infty}
    +
    \left\|
        \widehat{\left(
            \frac{q_{\sigma,r}^{-}}
                 {1+q_{\sigma,r}^{-}}
        \right)}
    \right\|_{\gamma,\infty}
\right]
<\infty.
\end{aligned}
\end{equation}

Note that 
\begin{equation}\label{eq:decompose_Mr}
\chi = 1 \text{ on } \operatorname{supp}(h) 
\implies
    M_r
    =
    \phi_r
    \left(
        1-\frac{q_{\tau,r}}{1+q_{\tau,r}}
    \right)
    \left(
        1-\frac{q_{\sigma,r}^{-}}
                 {1+q_{\sigma,r}^{-}}
    \right), 
\end{equation}
where
$$
    \phi_r(s)
    :=
    h(s)\frac{1-e^{-irs}}r
    =
    is\,h(s)
    \int_0^1e^{-irsv}\,\dd v=i\hbar(s)\int_0^1 e^{-irsv}\dd v. 
$$
Since $\mathscr{B}^\gamma(\reals)$ is a Banach algebra, if we can show
\begin{equation}
\label{eq:uniform-B-gamma-bound-phi-r}
    \sup_{0<r\le r_0}
    \|\phi_r\|_{\mathscr B^\gamma(\reals)}
    <\infty,
\end{equation}
then \eqref{eq:decompose_Mr}, \eqref{eq:potential-kernel-localized-inverses} and \eqref{eq:uniform-B-gamma-bound-phi-r} together imply $\sup_{0<r\le r_0}
\|M_r\|_{\mathscr B^\gamma(\reals)}<\infty$, which is equivalent to \eqref{eq:shift-increment-uniform-kernel} for $r>0$. For $r=0$, the desired result follows from the uniform convergence $\widehat{M_r} \xrightarrow{r\downarrow 0} \widehat{M_0}$ in part (i).

It remains to prove \eqref{eq:uniform-B-gamma-bound-phi-r}, which is equivalent to
\begin{equation}
\label{eq:uniform-B-gamma-bound-phi-r;equivalent}
    \sup_{0<r\le r_0}
    \|\widehat{\phi_r}\|_{\gamma,\infty}
    <\infty. 
\end{equation}
Note that $\phi_r$ has compact support. For $|\xi|\leq1$, we bound its Fourier transform by
\begin{equation*}
\big|\widehat{\phi_r}(\xi)\big|\leq\frac{1}{2\pi}\|\hbar\|_{L^1(\reals)}<\infty.
\end{equation*}
For $|\xi|\geq1$, by integration by parts twice, we have that
\begin{equation*}
\widehat{\phi_r}(\xi)
    =
    -\frac1{2\pi\xi^2}
    \int_{\reals}
    e^{-i\xi s}\phi_r''(s)\,\dd s \implies \left|\widehat{\phi_r}(\xi) \right|
    \le C_1|\xi|^{-2}.
\end{equation*}
Since $1<\gamma<1+\min\{\alpha,\beta\}<2$, \eqref{eq:uniform-B-gamma-bound-phi-r;equivalent} follows from
$$
\left| \widehat{\phi_r}(\xi) \right| \leq C_2 (1+|\xi|)^{-\gamma}, \quad\text{for any}~\xi\in \reals~\text{and}~0<r\le r_0.
$$
\end{proof}

\subsubsection{Proof of Theorem~\ref{thm:potential-kernel-unit-increment-regularity}}
\label{subsubsec:proof-of-theorem-potential-kernel-regularity}

\begin{proof}[Proof of Theorem~\ref{thm:potential-kernel-unit-increment-regularity}]
It suffices to prove the assertion for \(\mathpzc d\). The result
for \(\mathpzc h\) then follows by interchanging the roles of
\(\tau\) and \(\sigma\). For brevity, we set 
$$
 x_j:=mr_j
    \quad \text{and} \quad 
 w_{m,j}
    :=
    \frac{L_\rho(m)}{L_\rho(1/r_j)}
    =
    \frac{L_\rho(m)}{L_\rho(m/x_j)}, \quad \text{for any}~m \in \NN~\text{and}~j \in \NN_0.
$$
Then, by \eqref{eq:dyadic-decomposition-potential-kernel-increment} and
\eqref{eq:shift-increment-block}, it follows that
\begin{equation}
\label{eq:normalized-potential-kernel-dyadic-sum}
mL_\rho(m)
\left[\mathpzc d(m+1)-\mathpzc d(m)\right]
=
mL_\rho(m)\Delta_m
+
\sum_{j\ge0}
x_j w_{m,j}\widehat{M_{r_j}}(x_j)
\end{equation}
As a consequence of \eqref{eq:shift-increment-away-zero} and Potter's bound, 
$mL_\rho(m)\Delta_m \to 0$ as $m\to\infty$. 
To deal with the summation in \eqref{eq:normalized-potential-kernel-dyadic-sum},  denote by 
$$
    S_m
    :=
    \sum_{j\ge0}
    x_j w_{m,j}\widehat{M_{r_j}}(x_j) 
    \quad \text{and} \quad 
    S_m^{(0)}
    :=
    \sum_{j\ge0}
    x_j\widehat{M_0}(x_j).
$$
As $m\to \infty$, we claim that 
\begin{equation}
\label{eq:asymptotic-dyadic-sum-potential-kernel}
    \left| S_m-S_m^{(0)} \right|
    \to 0 
    \quad\text{and} \quad 
    S^{(0)}_m \to C_{\alpha,\beta},
\end{equation}
 which immediately gives \eqref{eq:potential-kernel-increment-regularity}.

Let us first prove $\left| S_m-S_m^{(0)} \right|
    \to 0 $. 
Choose
\[
    1<\gamma<1+\min\{\alpha,\beta\} 
    \quad \text{and} \quad 
    0<\delta<\min\{1,\gamma-1\}.
\]
Upon decreasing $r_0$ if necessary, Potter's bound implies that 
$$
    w_{m,j}
    \le
    C_1
    \begin{cases}
        x_j^{-\delta}  & \text{if } x_j\le1,  \\
        x_j^\delta     & \text{if } x_j>1,  
    \end{cases}
    \quad 
    \text{for all } m\in \NN \text{ and } j\in \NN_0.
$$
Combining the above with
Proposition~\ref{prop:potential-kernel-dyadic-approaching-origin}~(ii)
gives
\begin{equation}
\label{eq:potential-kernel-dyadic-summable-majorant}
   \max \left\{ \left|
        x_jw_{m,j}\widehat{M_{r_j}}(x_j)
    \right| , 
     \left|x_j\widehat{M_0}(x_j) \right|
    \right\}
    \le
    C_2
    \begin{cases}
        x_j^{1-\delta}  & \text{if } x_j\le1 \\
        x_j^{1+\delta-\gamma}  & \text{if } x_j>1 
    \end{cases}.
\end{equation}

Fix $\eta\in(0,1/2)$ and take $m$ sufficiently
large that $mr_0\ge\eta^{-1}$. Then
\begin{align*}
    \left|S_m-S_m^{(0)}\right|
    &\le
    \left(
        \sum_{x_j\le\eta}
        +\sum_{\eta<x_j<\eta^{-1}}
        +\sum_{x_j\ge\eta^{-1}}
    \right)
    \left|
        x_jw_{m,j}\widehat{M_{r_j}}(x_j)
        -x_j\widehat{M_0}(x_j)
    \right| \\
    &=:
    \mathrm{TERM}_{\mathrm{small}}
    +\mathrm{TERM}_{\mathrm{middle}}
    +\mathrm{TERM}_{\mathrm{large}}.
\end{align*}
Let $j_s$ be the first index with $x_{j_s}\le\eta$
and $j_l$ the last index with
$x_{j_l}\ge\eta^{-1}$.
Since $1-\delta>0$ and $1+\delta-\gamma<0$,
we apply
\eqref{eq:potential-kernel-dyadic-summable-majorant}
to obtain
\begin{equation}
  \label{eq:potential-kernel-small-and-large-dyadic-tail} 
\begin{split}
  \mathrm{TERM}_\mathrm{small}&\leq C_3 \sum_{x_j\leq \eta}x_j^{1-\delta}
=C_3 x_{j_s}^{1-\delta}\sum\limits_{k=0}^{\infty}2^{-k(1-\delta)}\leq C_4 \eta^{1-\delta}, \\
 \mathrm{TERM}_\mathrm{large}&\leq C_5 \sum_{x_j\geq \eta^{-1}}x_j^{1+\delta-\gamma}\leq C_6 x_{j_l}^{1+\delta-\gamma}\sum\limits_{k=0}^{\infty}2^{k(1+\delta-\gamma)}\le
C_7 \eta^{\gamma-1-\delta}.
\end{split}
\end{equation}
To  bound $\mathrm{TERM}_\mathrm{middle}$, we write
$$
\mathrm{TERM}_\mathrm{middle} \le \sum_{\eta< x_j < \eta^{-1}}
\left(
x_j \left| (w_{m,j} - 1) \widehat{M_{r_j}} (x_j) \right| + x_j \left|   \widehat{M_{r_j}} (x_j) - \widehat{M_0}(x_j) \right| \right).
$$
First, the local uniformity of slow variations \cite[Theorem 1.2.1]{Bingham:Goldie:Teugels:1987} gives  
$$\lim_{m\to \infty} \sup_{ \eta \le x_j\le \eta^{-1}} |w_{m,j}-1| = 0.$$
Next, we have the uniform convergence
$$\max_{\eta\le x_j \le \eta^{-1}} r_j \le (\eta m)^{-1} \xrightarrow{m\to\infty}0.$$
Hence, by Proposition~\ref{prop:potential-kernel-dyadic-approaching-origin}~(i),
\begin{equation*}
\lim_{m\to \infty} \sup_{ \eta \le x_j\le \eta^{-1}}  \left|   \widehat{M_{r_j}} (x_j) - \widehat{M_0}(x_j) \right| = 0.
\end{equation*}
Since there are at most
$1+2\left\lceil\log_2(\eta^{-1})\right\rceil$
dyadic indices satisfying $\eta<x_j<\eta^{-1}$, it follows that 
$
\lim_{m\to \infty} \mathrm{TERM}_{\mathrm{middle}} = 0.
$
Thus, by \eqref{eq:potential-kernel-small-and-large-dyadic-tail}, we finally obtain
\[
    \limsup_{m\to\infty} \left|S_m-S_m^{(0)} \right|
    \le
    C_8\left(
        \eta^{1-\delta}
        +
        \eta^{\gamma-1-\delta}
    \right) \xrightarrow{\eta\downarrow 0} 0.
\]

We now turn to the convergence of \(S_m^{(0)}\) in \eqref{eq:asymptotic-dyadic-sum-potential-kernel}. To this end, recall $\Phi$ from Proposition \ref{prop:potential-kernel-dyadic-approaching-origin}, and we set 
$$
    G(s):=g(s)\Phi(s) \text{ for } s\neq 0~\text{with}~G(0):=0,
    \quad \text{and} \quad 
    T(x):=x\widehat{G} (x) \text{ for } x>0.
$$
Note that
\(\Phi(2s)=\Phi(s)\) for \(s\ne0\). Therefore, we have
\begin{align*}
    M_0(s)
        &=
    h(s)\Phi(s)
 =
    G(s)- G(2s) \\
    & \implies
     \widehat{M_0}(x)
    =
    \widehat{G} (x)
    -
    \frac12\widehat G \left( \frac{x}{2} \right)
    \implies 
     x\widehat{M_0}(x)
    =
    T(x)-T\left( \frac{x}{2} \right),
\end{align*}
and then by $x_{j+1}=x_j/2$, telescoping yields
$$
    \sum_{j=0}^{N}
    x_j\widehat{M_0}(x_j)
    =
    \sum_{j=0}^{N}
    \bigl[T(x_j)-T(x_{j+1})\bigr]
    =
    T(x_0)-T(x_{N+1}), \quad \forall \, N \in \NN_0.
$$
Since \(G\in L^1(\reals)\),  $\widehat{G}$ is bounded and hence, by $T(x)=x\hat{G}(x)$,
\begin{equation}
\label{eq:limiting-dyadic-sum-telescoping}
    S_m^{(0)}= \lim_{N\to \infty}  \sum_{j=0}^{N}
    x_j\widehat{M_0}(x_j)
    = T(x_0) -  \lim_{N\to \infty}T(x_{N+1}) = T(mr_0).
\end{equation}

Finally we determine $\lim_{x\to\infty} T(x)$. 
Note that $G$ is compactly supported and smooth on each open
half axis, with one-sided limits
$$
    G(0+)
    =
    \frac{e^{i\pi\alpha}}
         {\Gamma(1-\alpha)\Gamma(1-\beta)} 
    \quad \text{and} \quad 
    G(0-)
    =
    \frac{e^{-i\pi\alpha}}
         {\Gamma(1-\alpha)\Gamma(1-\beta)}.
$$
Then integration by parts separately on $(-\infty,0)$ and $(0,\infty)$ gives
\[
    T(x)
    =
    \frac{G(0+)-G(0-)}{2\pi i}
    +
    \frac1{2\pi i}
    \int_{\reals}
    e^{-ixs} G'(s)\,\dd s.
\]
Since $G^\prime \in L^1(\reals)$, the
Riemann--Lebesgue lemma gives
$$
    \lim_{x\to\infty}T(x)
   =
    \frac{G(0+)-G(0-)}{2\pi i}
    =
    \frac{\sin(\pi\alpha)}
         {\pi\Gamma(1-\alpha)\Gamma(1-\beta)}
    =
       C_{\alpha,\beta}.
$$
Combining this with \eqref{eq:limiting-dyadic-sum-telescoping} completes the proof. 
\end{proof}

\end{appendix}

\section*{Acknowledgments}
We would like to thank Quentin Berger, Gennady Samorodnitsky and Rongfeng Sun for their helpful comments and suggestions.  Zaoli Chen was supported by the National Natural Science Foundation of China (NSFC No. 12501194) and the Fundamental Research Funds for the Central Universities (No. WK0010250101).
Ran Wei was supported by the National Natural Science Foundation of China (NSFC No. 12401170).

\section*{Statement on AI use}          
We developed the martingale approach and the potential theory of renewal processes by extensive interaction with AI tools. In particular, (i) the authors originally proposed the concavity growth Condition \ref{cond:growth-of-renewal-functions} hence we structured the framework of Section~\ref{subsec:bounded-square-integrability} and (ii) AI innovated the highly technical arguments of Fourier analysis in the Appendix~\ref{sec:fourier-methods}. The paper was primarily written by the authors and AI tools were used for proofreading and grammar checking. The authors take full responsibility for the mathematical content, references, and final text.

\bibliographystyle{alpha}
\bibliography{renewal}

\end{document}